\documentclass[11pt]{amsart}
\usepackage{amsmath,amssymb,amsthm,mathtools}
\usepackage[margin=2.9cm]{geometry}

\usepackage[T1]{fontenc}
\usepackage{lmodern,microtype,xcolor,graphicx}
\usepackage{tikz}
\usetikzlibrary{arrows.meta,patterns}
\definecolor{figblue}{RGB}{31,90,150}
\definecolor{figorange}{RGB}{196,90,17}
\definecolor{figgreen}{RGB}{38,120,95}
\tikzset{figtext/.style={font=\footnotesize},
  wall/.style={figorange,line width=1pt},
  move/.style={-{Stealth[length=5pt]},line width=.8pt}}
\usepackage{booktabs}
\usepackage{enumitem}
\usepackage[colorlinks=true,linkcolor=blue!50!black,citecolor=blue!50!black,%
urlcolor=blue!50!black]{hyperref}

\numberwithin{equation}{section}
\newtheorem{thm}{Theorem}[section]
\newtheorem{lemma}[thm]{Lemma}
\newtheorem{prop}[thm]{Proposition}

\theoremstyle{definition}

\theoremstyle{remark}
\newtheorem{remark}[thm]{Remark}
\newtheorem{example}[thm]{Example}
\theoremstyle{plain}
\newtheorem{theorem}{Theorem}

\newtheorem{corollary}[theorem]{Corollary}

\newcommand{\C}{\mathbb{C}}
\newcommand{\R}{\mathbb{R}}
\newcommand{\Z}{\mathbb{Z}}
\newcommand{\N}{\mathfrak N}
\newcommand{\CH}{\mathbf{H}^2_{\C}}
\newcommand{\bCH}{\partial\CH}
\newcommand{\PU}{\mathrm{PU}(2,1)}
\newcommand{\Gz}{\Gamma_0}
\newcommand{\Sig}{\Sigma}
\newcommand{\cW}{\mathcal W}
\newcommand{\cO}{\mathcal O}
\newcommand{\cS}{\mathcal S}
\newcommand{\cG}{\mathcal G}
\newcommand{\Uh}{\widehat U}
\newcommand{\Hp}{\mathfrak H_+}
\newcommand{\Hm}{\mathfrak H_-}
\newcommand{\eps}{\varepsilon}
\newcommand{\bfa}{\mathbf a}
\newcommand{\bfr}{\mathbf r}
\newcommand{\bfV}{\mathbf V}
\newcommand{\bfJ}{\mathbf J}
\newcommand{\bfX}{\mathbf X}
\renewcommand{\Im}{\operatorname{Im}}
\renewcommand{\Re}{\operatorname{Re}}
\DeclareMathOperator{\tr}{tr}
\title[Simple closed curves and ultra-parallel triangle groups]{Simple closed curves and discrete embeddings\\ of ultra-parallel complex hyperbolic triangle groups}
\author[K.~Gongopadhyay]{Krishnendu Gongopadhyay}
\address{Indian Institute of Science Education and Research (IISER) Mohali,
Knowledge City, S.A.S.\ Nagar, Sector 81, P.O. Manauli, 140306, India}
\email{krishnendu@iisermohali.ac.in}
\author[A.~Pratoussevitch]{Anna Pratoussevitch}
\address{Department of Mathematical Sciences, University of Liverpool, Peach
Street, Liverpool L69~7ZL, UK}
\email{annap@liverpool.ac.uk}
\hypersetup{pdftitle={Simple closed curves and discrete embeddings of ultra-parallel
complex hyperbolic triangle groups},pdfauthor={Krishnendu Gongopadhyay
and Anna Pratoussevitch}}
\date{Draft of 23 December 2026}

\begin{document}

\begin{abstract}
An ultra-parallel complex hyperbolic triangle group of type $[m_1,m_2,m_3]$ is generated by the complex reflections $I_1,I_2,I_3$ in three complex geodesics at pairwise distances $m_1,m_2,m_3$, where a zero distance means that two of the geodesics are asymptotic.
We assume that the three polar vectors are linearly independent.
For fixed distances, the groups form a one-parameter family indexed by the angular invariant~$\alpha$.
We determine which of these groups are discrete embeddings of $\mathbb{Z}/2*\mathbb{Z}/2*\mathbb{Z}/2$.
The products of two generators in the triples obtained from $(I_1,I_2,I_3)$ by elementary moves correspond to the simple closed curves of a one-holed torus, and $(I_1I_2I_3)^2$ to its boundary curve.
We prove that the group is a discrete embedding if and only if neither a simple closed curve nor the boundary curve is represented by an elliptic element.
This is the form that Schwartz's conjecture takes for ultra-parallel triangle groups.
An explicit descent algorithm reduces this criterion to finitely many words.
The group is a convex cocompact discrete embedding if and only if all these curves, including the boundary curve, are represented by loxodromic elements.
For fixed distances, the discrete embeddings form an interval of angles ending at the $\mathbb{R}$-Fuchsian group $\alpha=\pi$.

For $m_3=0$, the group is a discrete embedding if and only if $I_1I_2I_3$ and all the words $I_1(I_2I_1)^nI_3$ are non-elliptic.
The need to include these words was observed by Monaghan, Parker and Pratoussevitch.
We prove that the same statement holds for $m_3>0$ under an explicit condition on $(m_1,m_2,m_3,\alpha)$.
This condition is satisfied for all isosceles groups with $m_1=m_2\ge m_3$, for all $\alpha\ge\pi/2$, and, if $m_1\ne m_2$, for all sufficiently small $m_3$.
Without the condition, the statement is not true in general.
\end{abstract}
\maketitle

\setcounter{tocdepth}{1}
\tableofcontents

\section{Introduction}

\subsection{Triangle groups and Schwartz's conjecture}
A complex hyperbolic triangle group is a group of holomorphic isometries of
the complex hyperbolic plane $\CH$ generated by three complex reflections of
order two in complex geodesics $C_1,C_2,C_3$. Goldman and Parker~\cite{GP}
began the study of their deformation spaces with the ideal triangle groups,
where the three complex geodesics are pairwise asymptotic, and conjectured
that an ideal triangle group is a discrete embedding of $\Z/2*\Z/2*\Z/2$ if
and only if $I_1I_2I_3$ is not elliptic. Schwartz proved this~\cite{S-Ann,S-GT},
and we gave a short proof by trapping regions in~\cite{GP-trap}. For
triangle groups with angles $\pi/p,\pi/q,\pi/r$, Schwartz~\cite{S-ICM}
conjectured that the representation is a discrete embedding if and only if
one specific short word, $w_A=I_1I_3I_2I_3$ or $w_B=I_1I_2I_3$, is not
elliptic; we proved this for the $(n,\infty,\infty)$ groups
in~\cite{GoP-nii}.

If the three complex geodesics are pairwise disjoint, the triangle group is
called \emph{ultra-parallel}. Writing $m_k$ for the distance between
$C_{k-1}$ and $C_{k+1}$ (indices mod~$3$) one speaks of an
$[m_1,m_2,m_3]$ triangle group, a zero distance meaning that the two complex
geodesics are asymptotic; the ideal groups are the case $[0,0,0]$. For fixed
distances the groups are parametrised by the angular invariant~$\alpha$ of
the triangle~\cite{GP,Pra,MPP}.

In this paper we determine, for all distances, which of these groups are discrete embeddings of $\Z/2*\Z/2*\Z/2$. The group
$\Z/2*\Z/2*\Z/2$ is the orbifold group of the quotient of a one-holed torus by
the elliptic involution. Products of two generators correspond to simple
closed curves on the torus, and $w_B^2$ to the boundary curve. Our main result says that \emph{the group is a discrete embedding if and only if neither a simple closed curve nor the boundary curve is represented by an elliptic element}. This is the form that Schwartz's conjecture takes
for ultra-parallel triangle groups. The condition involves infinitely many words, but a descent reduces it to finitely many, and for $m_3=0$ it reduces to the words $w_B$ and $I_1(I_2I_1)^nI_3$ studied by Monaghan, Parker and Pratoussevitch.

\subsection{Simple closed curves and the classification}
Put $r_j=\cosh(m_j/2)\ge1$ and
\begin{equation}\label{eq:dq}
\delta=r_1^2+r_2^2+r_3^2-1-2r_1r_2r_3\cos\alpha,\qquad q=r_1r_2r_3\sin\alpha .
\end{equation}
Up to complex conjugation we may take $\alpha\in[0,\pi]$.
We consider only triangles whose polar vectors are linearly independent.
Such a triangle exists if and only if $\delta>0$ (Section~\ref{sec:setting}).
The trace of $w_B$ depends only on
$(\delta,q)$: up to a cube root of unity it is
$-1-4\delta-8iq$. Consider Goldman's discriminant
\begin{equation}\label{eq:f}
f=v^4-(4+20\tau^2-2\tau^4)v^2+\tau^2(\tau^2+4)^3,\qquad \tau^2=4\delta,\quad v=8q .
\end{equation}
Then $w_B$ is regular elliptic if $f<0$ and loxodromic if $f>0$. A \emph{discrete embedding} is a discrete and
faithful representation of $\Z/2*\Z/2*\Z/2$, and we also say that the group is
one.

We perform moves in the abstract free product $\Delta=\Z/2*\Z/2*\Z/2$
and evaluate the resulting words in the representation $x_j\mapsto I_j$.
A \emph{move} replaces one member $x$ of a generating triple by $yxy$,
where $y$ is another member. It is an involution on generating triples.
A \emph{side} is the conjugacy class in $\Delta$, up to inversion, of the
product of two distinct members of such a triple. We use the same notation
for a word and its image when the meaning is clear.

For a pair of mirrors with normalised polar vectors $c,c'$ put
$r_j=|\langle c,c'\rangle|$, where $j$ indexes the remaining mirror.
The \emph{value} of the corresponding side is $r_j^2$. It depends only on
the side, by the trace formula in Section~\ref{sec:setting}. In particular,
$r_j<1$ means that the mirrors intersect. A move preserves two sides
and replaces the third, leaving $\delta$ and $q$ unchanged
(Lemma~\ref{lem:move}).

\begin{theorem}[Classification]\label{thm:class}
Let $m_1,m_2,m_3\ge0$ and $\delta>0$. The triangle group is a discrete embedding if and only if $w_B$ and all
products $xy$ of two members of triples obtained from $(I_1,I_2,I_3)$ by moves
are non-elliptic.

This can be decided in finitely many steps. Put
$M=\max(1+2\delta,q^2/\delta)$. Start with the triple $(I_1,I_2,I_3)$; as
long as $r_j^2>M$ for all three~$j$, apply a move that changes the largest of
the~$r_j$, which is unique by Proposition~\ref{prop:descent}. Each such move strictly decreases that $r_j$, and after at most
$(r_1^2+r_2^2+r_3^2)/(8\delta(1+2\delta))$ moves one arrives at a triple for which some $r_j^2\le M$.
\begin{enumerate}[label=\textup{(\alph*)}]
\item If some $r_j<1$ for this triple, the group is not a discrete embedding.
\item Otherwise Theorem~\ref{thm:main} below applies to a side of this triple with $r_j^2\le M$ and decides whether the
group is a discrete embedding.
\end{enumerate}
\end{theorem}

In terms of the one-holed torus, Theorem~\ref{thm:class} says that \emph{the group is a
discrete embedding if and only if neither a simple closed curve nor the
boundary curve is represented by an elliptic element}
(Remark~\ref{rem:torus}). With ``loxodromic'' in place of ``non-elliptic'' one obtains exactly the convex cocompact discrete embeddings (Theorem~\ref{thm:ccmain}(c)).

\subsection{The critical angle}
For fixed distances the discrete embeddings form an interval that ends at the $\R$-Fuchsian group $\alpha=\pi$.

\begin{theorem}[Critical angle]\label{thm:crit}
Let $m_1,m_2,m_3\ge0$ be fixed, and let $\mathcal A$ be the set of all $\alpha\in[0,\pi]$ with $\delta>0$ for which the group is a discrete embedding. If $\alpha\in\mathcal A$ and $\alpha<\alpha'\le\pi$, then $\alpha'\in\mathcal A$. So either $\mathcal A=[\alpha_c,\pi]$ for some $\alpha_c\in[0,\pi)$, or $\mathcal A$ is the set of all $\alpha$ with $\delta>0$. If $m_1,m_2,m_3>0$, then the groups are convex cocompact for all $\alpha\in\mathcal A$, except possibly for the smallest element of~$\mathcal A$.
\end{theorem}

The reason is that no simple closed curve of the one-holed torus becomes shorter when $\alpha$ increases (Lemma~\ref{lem:mono}). For triangle groups with angles, Schwartz~\cite{S-mono} conjectures a similar monotonicity for all loxodromic words. To control the boundary curve we use a restriction on its trace that may be of independent interest (Theorem~\ref{thm:circle}): \emph{if no simple closed curve is represented by an elliptic element, then}, for the lift of $w_B$ to $\mathrm{SU}(2,1)$ with the trace $-1-4\delta-8iq$,
\[
|\tr w_B+9|\ge8 ,
\]
and for this lift the ideal triangle groups lie on the circle $|\tr w_B+9|=8$.

\subsection{Lattice words and a condition on one side}
We call the words $w_A^{(n)}=I_1(I_2I_1)^nI_3$, $n\in\Z$, the \emph{lattice words}. The elements $I_1(I_2I_1)^n$ are the
reflections in the infinite dihedral group $\Gz=\langle I_1,I_2\rangle$.
We shall see (Corollary~\ref{cor:zero}) that for $m_3=0$ the following natural generalisation of Schwartz's conjecture is true:
\begin{equation}\label{eq:naive}
\text{\emph{The group is a discrete embedding if and only if $w_B$ and all $w_A^{(n)}$ are non-elliptic.}}
\end{equation}

Let $m_3>0$.
Then $D:=I_1I_2$ is loxodromic.
The reflections in $\Gz$ are $I(\sigma)=I_1(I_2I_1)^n$, $n\in\Z$, where $\sigma$ runs over a set $\Sig$
described in Section~\ref{sec:setting}.
We call the mirrors $C_\sigma$ the \emph{lattice} of $\Gz$ and write
\[w_\sigma=I(\sigma) I_3\qquad(\sigma\in\Sig)\]
for the lattice words.
However, for $m_3>0$ the statement~\eqref{eq:naive} is in general \emph{not} true.
At $\alpha=0$ the three complex geodesics come from three geodesics in a real hyperbolic plane, and $C_3$ may separate two neighbouring geodesics $C_\sigma,C_{\sigma'}$ of the lattice (Figure~\ref{fig:shadow}(b)). Then $I_3C_\sigma$ can cross $C_{\sigma'}$, so that the word $I_3I(\sigma) I_3I(\sigma')$ is elliptic, although $w_B$ and all lattice words are loxodromic.
This cannot happen for $m_3=0$: there all lattice geodesics share an end point, and a geodesic separating two of them would have to end there too.
Moreover, assuming that $m_3$ is the smallest of the three distances does not help, because the same group is generated by the
triples $(I(\sigma),I(\sigma'),I_3)$ for \emph{all} pairs of neighbours in
the lattice, and the distances from $C_3$ to a far pair are large.

The reason behind this is a symmetry that~\eqref{eq:naive} breaks. The lattice
words, together with $D$, are the simple closed curves that one sees from one side of
the triangle; in general one has to look at all simple closed curves. The descent in Theorem~\ref{thm:class} stops at a side whose value is at most $M$. For such a side it is enough to look at the simple closed curves that meet the curve of this side once, and after relabelling these are the lattice words (Remark~\ref{rem:torus}). This is the content of the following theorem, on which the proof of Theorem~\ref{thm:class} rests.

\begin{theorem}\label{thm:main}
Let $m_1,m_2,m_3\ge0$ and $\delta>0$, and suppose that
\begin{equation}\label{hyp}
r_3^2\ \le\ \max\bigl(1+2\delta,\ q^2/\delta\bigr).
\end{equation}
Then the triangle group is a discrete embedding if and only if $w_B$ and all
lattice words are non-elliptic. Equivalently, the group is a discrete embedding
if and only if $f\ge0$ and all lattice words are non-elliptic. If
$r_3^2\le q^2/\delta$, then no lattice word is elliptic, and the group is a
discrete embedding if and only if $w_B$ is not elliptic.
\end{theorem}

In the triangle data, \eqref{hyp} says that at least one of the inequalities
\begin{align}
2r_1^2+2r_2^2+r_3^2-1&\ \ge\ 4r_1r_2r_3\cos\alpha,\label{hypa}\\
r_1^2r_2^2\sin^2\alpha+2r_1r_2r_3\cos\alpha&\ \ge\ r_1^2+r_2^2+r_3^2-1\label{hypb}
\end{align}
holds. The two inequalities have a geometric meaning. Let $m_3>0$, and let $L_0$ be the complex axis of $I_1I_2$. Put $z=\sqrt\delta/\sinh(m_3/2)$. We shall see in Section~\ref{ss:scale} that $L_0$ and $C_3$ have the distance $2\operatorname{arcosh}z$ if $z>1$, are asymptotic if $z=1$, and meet at the angle $\arccos z$ if $z<1$. So $r_3^2\le1+2\delta$ says that \emph{$C_3$ does not meet $L_0$ or meets it at an angle of at most $\pi/4$}. The inequality $r_3^2\le q^2/\delta$ says that the orthogonal projection of $C_3$ to $L_0$ does not meet the axis of $I_1I_2$.

For $m_3=0$, that is, $r_3=1$, the condition~\eqref{hyp} is always satisfied, because $\delta>0$. So~\eqref{eq:naive} is true for all
$[m_1,m_2,0]$ groups. This is Schwartz's conjecture, extended to include the words $w_A^{(n)}$ as proposed in~\cite{MPP}. The ideal triangle groups are included; Corollary~\ref{cor:zero} below gives
the conditions explicitly.

\begin{corollary}\label{cor:iso}
We will state the results of Theorem~\ref{thm:main} for some important special cases:
\begin{enumerate}[label=\textup{(\alph*)}]
\item
Let $m_1=m_2\ge m_3$.
For every $\alpha$ with
$r_1^2+r_2^2+r_3^2-1-2r_1r_2r_3\cos\alpha>0$
the group is a discrete embedding if and only if $w_B$ is not elliptic, that is, if
and only if $f\ge0$.
\item
If $\cos\alpha\le(r_1^2+r_2^2)/(2r_1r_2r_3)$, in particular if $\alpha\ge\pi/2$, then~\eqref{hyp} holds, and~\eqref{eq:naive} is true.
\item If $(r_1-r_2)^2\ge2r_1r_2(r_3-1)$, then~\eqref{hyp} holds for every $\alpha$, and~\eqref{eq:naive} is true.
So for fixed $m_1\ne m_2$ the statement~\eqref{eq:naive} is true for all sufficiently small $m_3$.
\end{enumerate}
\end{corollary}

For $m_3>0$ the assumption of (b) says that $C_3$ does not meet the complex axis of $I_1I_2$.

\begin{theorem}\label{thm:fail}
There is a non-empty open set of parameters $(m_1,m_2,m_3,\alpha)$
with $m_3>0$ being the smallest of~$m_1,m_2,m_3$,
for which $w_B$ and all lattice words are loxodromic, but
the group is not a discrete embedding, because $I_3I(\sigma) I_3I(\sigma')$ is regular elliptic
for two neighbours $\sigma,\sigma'\in\Sig$.
\end{theorem}

The simplest example is $r_1^2=r_2^2=\frac54$, $r_3=2$, $\alpha=0$: here $w_B$ and all lattice words are loxodromic, but $I_3I_1I_3I_2$ has order three. If the first two reflections are replaced by another pair of neighbours in the lattice, the same group has $(m_1,m_2,m_3)\approx(6.40,3.76,2.63)$, and $m_3$ is the smallest distance
(Example~\ref{ex:fail}).

\subsection{The case \texorpdfstring{$m_3=0$}{m3=0}}\label{ss:zero}
For $m_3=0$ we have $\delta=r_1^2+r_2^2-2r_1r_2\cos\alpha$, and the triangle exists for all $\alpha\in[0,\pi]$, except for $\alpha=0$ if $m_1=m_2$.
For $n\in\Z$ put
\begin{equation}\label{Dn}
D_n=(n+1)^2r_2^2+n^2r_1^2-2n(n+1)r_1r_2\cos\alpha ,
\end{equation}
so that $D_0=r_2^2$ and $D_{-1}=r_1^2$.

\begin{corollary}\label{cor:zero}
Let $m_3=0$, $m_1,m_2\ge0$ and $\delta>0$.
\begin{enumerate}[label=\textup{(\alph*)}]
\item The $[m_1,m_2,0]$ triangle group is a discrete embedding if and only if $f\ge0$ and $D_n\ge1$ for all $n\in\Z$.
\item If $m_1=m_2=m>0$ and $r=\cosh(m/2)$, the group is a discrete embedding if and only if $\alpha\ge\alpha_B(r)$, where
\begin{equation}\label{eq:alphaB}
\sin^2\frac{\alpha_B}2=\frac{2r^2-2}{r^2\bigl(64r^4-80r^2+13+(8r^2-7)^{3/2}(8r^2+1)^{1/2}\bigr)} .
\end{equation}
\item If $m_1=m_2=0$, the group is a discrete embedding if and only if $\sin^2(\alpha/2)\ge3/128$.
\end{enumerate}
\end{corollary}

\begin{figure}[htbp]
\centering
\includegraphics[width=0.98\textwidth]{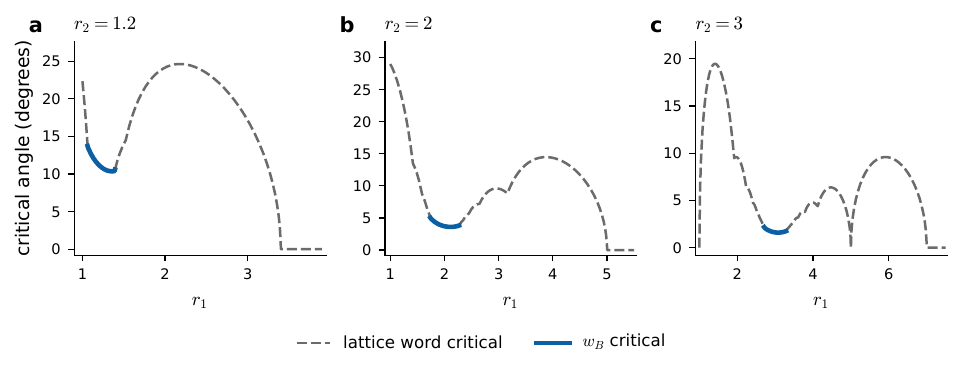}
\caption{The case $m_3=0$: the critical angle $\alpha_c$, below which the
$[m_1,m_2,0]$ group is not a discrete embedding, as a function of $r_1$ for
three values of $r_2$. Solid: $w_B$ is parabolic at the critical angle;
dashed: a lattice word is parabolic there. Where the curve is zero, all
angles give discrete embeddings; this happens for $r_1\ge2r_2+1$, and in
panel (c) also at the single values $r_1=1$ and $r_1=5r_2/3$. Computed numerically from
Corollary~\ref{cor:zero}(a), for illustration only.}
\label{fig:critical}
\end{figure}

Part (c) is the Goldman--Parker conjecture. In (a) only finitely many $n$ matter, because $D_n>1$ if $|n|\sqrt\delta>1+r_2$. For $n\ne0,-1$ the condition $D_n\ge1$ is an upper
bound for $\cos\alpha$. So for given $r_1,r_2$ the conditions on the lattice words together say that $\alpha\ge\alpha_A$ for an explicit angle $\alpha_A=\alpha_A(r_1,r_2)\in[0,\pi)$. If $r_1\ne r_2$, then
$\alpha_A=0$ if and only if $|r_2-k(r_1-r_2)|\ge1$ and $|r_1-k(r_2-r_1)|\ge1$ for all $k\ge1$; these are the cases in which
discreteness was proved for all $\alpha$ in~\cite[Prop.~3]{MPP}, if $m_1,m_2>0$. By Theorem~\ref{thm:crit}, there is a \emph{critical angle} $\alpha_c=\alpha_c(r_1,r_2)$ such that the group is
a discrete embedding for $\alpha\ge\alpha_c$ and not for $\alpha<\alpha_c$ (Figure~\ref{fig:critical}). If $r_1=r_2$, it is given by~(b) and~(c). If $r_1\ne r_2$, it is equal to $\alpha_A$ unless $w_B$ is elliptic at $\alpha_A$; in our computations this happens only if the ratio of the larger to the smaller of $r_1,r_2$ is less than~$1.17$.

\subsection{The finite test}
If $f<0$, the group is not a discrete embedding. Otherwise apply
Theorem~\ref{thm:class}. When $r_3^2$ is largest, the move replaces it by
$1+2\delta+(2r_1^2-1)(2r_2^2-1)-r_3^2$ by~\eqref{vieta}, and similarly
for the other indices. Reject the triple in case~(a). In case~(b),
relabel so that $r_3^2\le M$ and recover $\alpha$ from~\eqref{eq:dq}.
For this final triple it remains only to exclude elliptic lattice words,
even when $f=0$.

\smallskip
\noindent\emph{If $m_3=0$,} the squared modulus $D_n$ in~\eqref{Dn}
is a quadratic in $n$ with leading coefficient $\delta>0$ and vertex at
\[
 n_* = \frac{r_1r_2\cos\alpha-r_2^2}{\delta}.
\]
Thus the group is a discrete embedding precisely when $D_n\ge1$ for
$n=\lfloor n_*\rfloor$ and $n=\lceil n_*\rceil$
(Corollary~\ref{cor:zero}(a) and Lemma~\ref{lem:lattice}).

\smallskip
\noindent\emph{If $m_3>0$,} put $s=\sinh(m_3/2)$, $z=\sqrt\delta/s$
and $t=2q/(sr_3)$. If $t\ge2z$, no lattice word is elliptic.
Otherwise put
\[
 x_\pm=1+z^2\pm\sqrt{4z^2-t^2},\qquad
 u_k=R^{-2}e^{(k-1/2)m_3}\quad(k\in\Z),
\]
where $R^2=s^2/(e^{m_3/2}r_1^2+e^{-m_3/2}r_2^2-2r_1r_2\cos\alpha)$
(Proposition~\ref{prop:normal}). By Sections~\ref{ss:scale} and~\ref{ss:shadow}, an elliptic lattice word
exists precisely when some $u_k$ lies in $(x_-,x_+)$.
If $x_-=0$, this always happens since $u_k\to0$ as $k\to-\infty$.
Otherwise take
\[
 k=1+\left\lfloor\tfrac12+\frac{\log(R^2x_-)}{m_3}\right\rfloor .
\]
Then $u_k$ is the first term strictly greater than $x_-$, so the group
is a discrete embedding precisely when $u_k\ge x_+$. Equality at either
endpoint of the interval is allowed.

Example~\ref{ex:fail} and Remark~\ref{rem:worked} illustrate how a change
of side exposes an elliptic word. Keep $\delta,q$ fixed throughout to avoid cancellation for large $r_j$. If several sides of the final triple have values at most $M$, any of them may be used. In floating point it is safest to take the one with the smallest value, or to use exact arithmetic, because a side of value exactly $1$ is a parabolic lattice word for the others and places $u_k$ exactly at an endpoint of $(x_-,x_+)$.

\subsection{Convex cocompactness}
Our regions also give the finer geometry. We say that a discrete embedding is
\emph{convex cocompact} if its image is a convex cocompact subgroup of $\PU$.

\begin{theorem}[Convex cocompactness]\label{thm:ccmain}
Let $m_1,m_2,m_3\ge0$ and $\delta>0$.
\begin{enumerate}[label=\textup{(\alph*)}]
\item If $m_3>0$ and~\eqref{hyp} holds, then the triangle group is a convex cocompact
discrete embedding if and only if $w_B$ and all lattice words are loxodromic.
\item If $m_1=m_2\ge m_3>0$, then the group is a convex cocompact discrete embedding
if and only if $w_B$ is loxodromic, that is, if and only if $f>0$.
\item In general, the group is a convex cocompact discrete embedding if and only if
$w_B$ and all products $xy$ of two members of triples obtained from
$(I_1,I_2,I_3)$ by moves are loxodromic.
\end{enumerate}
\end{theorem}

In terms of the one-holed torus, (c) says that the group is a convex cocompact discrete embedding if and only if all simple closed curves and the boundary curve are represented by loxodromic
elements.

\subsection{Strategy}
We use the method of trapping regions of~\cite{GP-trap}, which we applied to the $(n,\infty,\infty)$ groups
in~\cite{GoP-nii}.
The main part of the proof concerns the case $m_3>0$.
By a ping-pong argument (Theorem~\ref{thm:disc}) it is
enough to find a set $U\subset\bCH$ with non-empty interior such that $U\cap I_3U=\varnothing$ and
$I_3hU\subset U$ for all $h\in\Gz\setminus\{1\}$.
As in the earlier papers, the \emph{wedge} $\cW$ between the bisector of the two fixed points of $w_B$ and its translate takes care of the powers of $D$.
The reflections in $\Gz$ need a second ingredient, a \emph{wall}, and this is where the geometry of ultra-parallel groups is different.

\begin{figure}[htbp]
\centering
\includegraphics[width=0.94\textwidth]{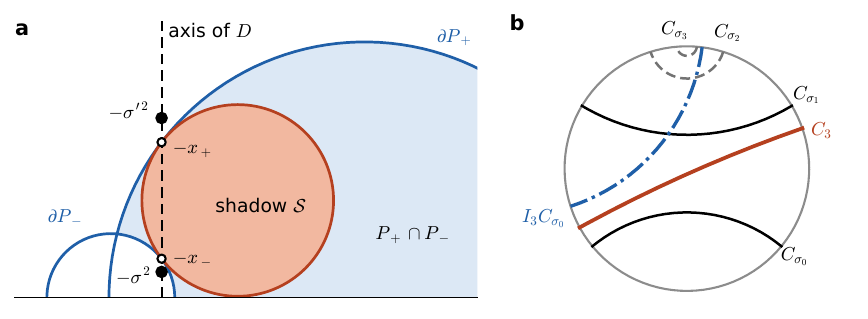}
\caption{(a) The complex axis $L_0$ of $D$ as a half-plane, for $R=1$, $\zeta_3=0.85$, $t_3=1.35$. The
reflections $I(\sigma)$, $I(\sigma')$ act as half-turns about the black points
$-\sigma^2$, $-\sigma'^2$ on the axis of $D$ (dashed). The shadow $\cS$ of
$C_3$ meets the axis between $-x_-$ and $-x_+$ (white points), and no lattice
word is elliptic, because the black points lie outside $\cS$. The wall
consists of the two geodesics $\partial P_\pm$ tangent to $\cS$ at the white
points; $P_+\cap P_-$ is shaded. (b)~The failure of~\eqref{eq:naive}, in the real hyperbolic plane
of Example~\ref{ex:fail}. The geodesic $C_3$ separates the neighbours
$C_{\sigma_0}$ and $C_{\sigma_1}$ of the lattice, and $I_3C_{\sigma_0}$
crosses $C_{\sigma_1}$. The two triangles of the example are
$(C_{\sigma_0},C_{\sigma_1},C_3)$ and $(C_{\sigma_2},C_{\sigma_3},C_3)$.}
\label{fig:shadow}
\end{figure}

\emph{Shadows and walls.} We project orthogonally to the complex axis $L_0$ of
$D$. The reflection $I(\sigma)$ acts on $L_0$ as a half-turn about a point of the axis of $D$, and
$C_3$ casts a \emph{shadow}, a round disc $\cS\subset L_0$. This picture is due to
Liao and Xie~\cite{LX}. The word $w_\sigma$ is elliptic exactly when the
centre of the half-turn lies in the shadow, and the half-turn about
a point outside a convex set moves the convex set off itself. So walls that are preimages of convex sets in $L_0$
make all reflections harmless at once, exactly when all lattice words are
non-elliptic. We use the preimage of the axis of $D$ itself if the
shadow does not meet the axis, which is the case~\eqref{hypb}, and the
preimages of two geodesics tangent to the shadow if it does
(Figure~\ref{fig:shadow}(a)). The condition~\eqref{hypa} is exactly what is
needed for the walls to be compatible with $I_3$ in the second case.

\emph{What has to be checked.} There remain three conditions: the
monotonicity (A) along $D$, the containment (B) of $I_3\cO$ in $\cW$, where
$\cO$ is the union of the two outer sides of the wedge, and the containment (C) of the
$I_3$-image of the complement of $\cW$ in the good side of the wall. In suitable parameters, (A) and (B) are
short. Condition (C) is a statement about $3\times3$ Hermitian forms, which
we reduce to a scalar inequality with one free parameter~$y$. We take
$y=2/5$ in the separated case and $y=2/3$ in the crossing case. In the crossing case, when~\eqref{hypa} holds,
\eqref{hypb} fails and $\hat\tau^2=4\delta>4/9$, we can dispense with
the wedge. We use a single ball, the set of points closer
to $I_3L_0$ than to $L_0$.

\emph{The shortest side.} In the rest of the crossing case we use the freedom to choose the generators. Suppose that~\eqref{hypa} holds and that $C_3$ is closer to some mirror of the lattice than $C_1$ is to~$C_2$. Then we take the pair of $C_3$ and the closest mirror $C_\sigma$ as the first two mirrors of a new triple. The group, $\delta$ and $q$ do not change, and after this single change the new $r_3^2$ is the smallest of all values of its lattice words (Lemma~\ref{lem:side}). For such a side there is a dichotomy (Lemma~\ref{lem:short}): \emph{either the shadow does not meet the axis of $D$, or $r_3^2-1<\delta/3$.} In the second case $r_3$ is so close to $1$ that the estimates for (C) are short.

\emph{The case $m_3=0$.} A group with $m_3=0$, $f>0$ and $D_n>1$ for all $n$ is a limit of groups with $m_3>0$, the same $m_1,m_2,\alpha$ and $m_3\to0$. As $1+2\delta>1$, the
hypothesis~\eqref{hyp} holds for small $m_3$, and only finitely many lattice words have to be controlled. So these groups are limits of discrete embeddings, and the remaining ones,
with parabolic words, are in turn limits of groups of this kind (Section~\ref{ss:proofzero}).

\emph{The two walls of the wedge.} The Hermitian form that defines the bisector has rank two. Its kernel is the polar vector of the complex axis of $w_B$, and this vector is an eigenvector of $w_B$ for the eigenvalue of modulus one. So it has simple coordinates, and it determines the form up to a factor (Lemma~\ref{lem:N}). Condition (B) says that the distance between the projections to $C_3$ of the two fixed points of $w_B$ is less than the translation length of $w_B$ (Proposition~\ref{prop:B}). The $(n,\infty,\infty)$ groups in~\cite{GoP-nii} can be treated in the same way.

\emph{Descent.} A move replaces $r_3^2$ by the other root of a quadratic polynomial, and the sum of the two roots is $1+2\delta+\cosh m_1\cosh m_2$. If~\eqref{hyp} fails for all three sides, the middle side lies strictly between the two roots that belong to the largest side. So the move at the largest side makes the triangle smaller
(Section~\ref{sec:descent}). This is a reduction of the kind known from
two-generator Fuchsian groups, see Gilman and Maskit~\cite{GiM}, and from Markoff-type equations.

\emph{Convex cocompactness.} The wedge $\cW$ and $D\cW$ have a common wall, and the closures of a trapping region and of its image under $D$ may touch.
If $w_B$ and the lattice words are loxodromic, all containments are strict, and we can make the wedge slightly narrower. The closures of the images of
the new region under $\Gz$ are pairwise disjoint, and a standard argument shows that all limit points are conical (Section~\ref{sec:cc}).

\subsection{Relation to other work}
\emph{Earlier work on ultra-parallel groups.} Wyss-Gallifent~\cite{WG} studied the types $[m,m,0]$ and $[m,m,2m]$.
Monaghan, Parker and Pratoussevitch~\cite{MPP} and Monaghan~\cite{Mo}
studied $[m_1,m_2,0]$. They showed that some of the words
$w_A^{(n)}=I_1(I_2I_1)^nI_3$ with $n\ge2$ can be elliptic while $w_B$ and
$w_A^{(1)}=I_1I_2I_1I_3$, which plays the role of $w_A$ in~\cite{MPP}, are
not~\cite[Prop.~7]{MPP}, so that for ultra-parallel groups the
conjecture has to include these words. Povall and
Pratoussevitch~\cite{PoP,Po} treated groups of type $[m,m,0;n_1,n_2,2]$.
Liao and Xie~\cite{LX} proved a discreteness criterion for $m_3>0$, and found
families of $[m_1,m_2,m_3]$ groups, both with $m_3>0$ and with $m_3=0$, in
which discreteness is equivalent to non-ellipticity of a single word
$w_A^{(n)}$.
For triangle groups with angles, Schwartz's conjecture is also known for
the $(3,3,n)$ groups~\cite{PWX}, the $(3,n,\infty)$
groups~\cite{PW,Han,XWX} and the $(4,4,\infty)$ groups~\cite{JWX}.

\begin{figure}[htbp]
\centering
\includegraphics[width=0.98\textwidth]{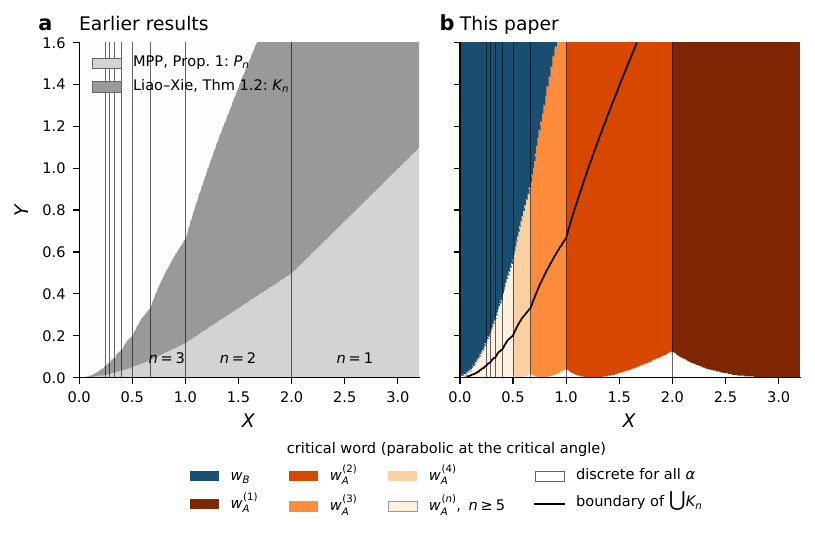}
\caption{The case $m_3=0$, $m_1\ge m_2>0$ in the coordinates
$X=(r_1^2-1)/(r_2^2-1)-1$, $Y=1/(r_2^2-1)$ of~\cite{LX}; each point
$(X,Y)$ is a pair $(m_1,m_2)$, and $\alpha$ varies. The vertical lines are
$X=2/n$. (a) Regions in which discreteness was known to be equivalent to
non-ellipticity of the single word $w_A^{(n)}$, in the strip
$2/n\le X\le2/(n-1)$: by~\cite[Prop.~1]{MPP} (light) and
by~\cite[Thm.~1.2]{LX} (light and dark together). (b) Theorem~\ref{thm:main}
covers every point. The colour shows which word is parabolic at the
critical angle, computed numerically from Corollary~\ref{cor:zero}(a); in white regions every $\alpha$ gives a discrete
embedding. Inside $\bigcup K_n$ (below the black curve) the critical word
is $w_A^{(n)}$, in agreement with~\cite{LX}. Above it the critical word is
still $w_A^{(n)}$ in the strip for larger $X$, but $w_B$ takes over near the
isosceles line $X=0$. The words $w_A^{(n)}$ with $n<0$ are never critical
when $r_1\ge r_2$, since $D_{-n-1}-D_n=(2n+1)(r_1^2-r_2^2)$.}
\label{fig:xy}
\end{figure}

\emph{Liao and Xie.} Besides the shadow, \cite{LX} contains a sufficient condition for $m_3>0$
\cite[Prop.~4.6]{LX}: two explicit inequalities, the first of which is $\cos\alpha<(r_1^2+r_2^2)/(2r_1r_2r_3)$, together
with non-ellipticity of the lattice words. Their first main theorem~\cite[Thm.~1.1]{LX} gives sets $K_n$
of parameters on which discreteness is equivalent to
non-ellipticity of one lattice word. By Corollary~\ref{cor:iso}(b), their first inequality alone is enough for~\eqref{eq:naive}, that is, when also
$w_B$ is required to be non-elliptic.
For $m_2>m_3=0$ they proved~\cite[Thm.~1.2]{LX} that on certain regions $K_n$ of the
parameter space, given by $2/n\le X\le2/(n-1)$ with
$X=(r_1^2-1)/(r_2^2-1)-1$ and one further polynomial inequality, the group
is a discrete embedding if and only if the single word
$w_A^{(n)}$ is non-elliptic. Corollary~\ref{cor:zero} gives a
criterion on the whole parameter space, with all the relevant words. Together, the two results
say that on $K_n$ the conditions of Corollary~\ref{cor:zero}(a) reduce to
the single inequality $D_n\ge1$. Figure~\ref{fig:xy} compares the results in the coordinates $(X,Y)$
of~\cite{LX}, with $Y=1/(r_2^2-1)$ and $r_1\ge r_2$, in the style of~\cite[Fig.~3]{LX}.

\emph{Algorithms.} Liao and Parker~\cite{LP} bring discrete groups generated by three complex
involutions, two of whose mirrors intersect, into a normal form by an algorithm based on traces of
short words. Our descent is of the same nature, but it treats groups in which no two mirrors need
to intersect, and it ends with a proof of discreteness.

\emph{The one-holed torus.} For representations of the free group of rank two into $\mathrm{PSL}(2,\C)$,
conditions on the simple closed curves of the one-holed torus go back to Bowditch's work on Markoff triples~\cite{Bow}.
Real characters are studied in~\cite{Go-torus,GMST}, where similar descent arguments occur. Fl\'echelles~\cite{Fl} treats
representations into the isometry groups of real hyperbolic spaces, in particular those that extend to $\Z/2*\Z/2*\Z/2$, and
Schlich~\cite{Sch} isometric actions on Gromov-hyperbolic spaces. For $\mathrm{SU}(2,1)$, Lawton, Maloni and
Palesi~\cite{LMP} found an open domain of discontinuity for the action of the mapping
class group on the relative character varieties of the one-holed torus. Those
conditions are in general not equivalent to discreteness; for our triangle groups non-ellipticity of
the simple closed curves and of the boundary curve is. Remfort-Aurat~\cite{RA} studies simple-stable representations
of closed surface groups in $\PU$ and shows that they form a domain of discontinuity for the outer automorphism group that is strictly larger than the set of convex cocompact representations.

\subsection{Organisation}
Section~\ref{sec:setting} recalls the normal form, the words and the ping-pong
theorem. Section~\ref{sec:shadow} introduces the shadow and the two wall
identities, and Section~\ref{sec:red} reduces Theorem~\ref{thm:main} to the
conditions (A), (B) and (C). Section~\ref{sec:par} introduces the parameters.
Conditions (A) and (B) are proved in Section~\ref{sec:AB}, condition (C) in
Section~\ref{sec:C}, and Section~\ref{sec:tube} treats the remaining range by a
single ball. Section~\ref{sec:proofs} contains the proofs of
Theorem~\ref{thm:main}, for $m_3>0$ and for $m_3=0$, and of Corollaries~\ref{cor:iso} and~\ref{cor:zero}, Section~\ref{sec:fail}
that of Theorem~\ref{thm:fail}, and Section~\ref{sec:descent} that of
Theorem~\ref{thm:class}. In Section~\ref{sec:cc} we modify the trapping regions slightly and prove Theorem~\ref{thm:ccmain}. Section~\ref{sec:crit} contains the restriction on the trace of $w_B$ and the proof of Theorem~\ref{thm:crit}.

\section{Setting}\label{sec:setting}

\subsection{Reflections and the normal form}
The Hermitian form on $\C^3$ is $\langle z,w\rangle=z_1\bar w_3+z_2\bar w_2+z_3\bar w_1$.
The boundary $\bCH$ consists of the null lines. It is the union of the point $\infty$, represented by $e_1$, and the
Heisenberg group $\N=\C\times\R$, the point $(\zeta,t)$ having the standard lift
$(-|\zeta|^2+it,\sqrt2\,\zeta,1)$; the origin $o=(0,0)$ is represented by $e_3$. The complex reflection in the complex
geodesic with polar vector $c$, $\langle c,c\rangle>0$, is
\begin{equation}\label{refl}
I_c(z)=-z+\frac{2\langle z,c\rangle}{\langle c,c\rangle}\,c ,
\end{equation}
a matrix of determinant one. For two polar vectors
$\tr(I_cI_{c'})=-1+4|\langle c,c'\rangle|^2/(\langle c,c\rangle\langle c',c'\rangle)$. So
$I_cI_{c'}$ is elliptic, parabolic or loxodromic according as the
mirrors intersect, are asymptotic or are ultra-parallel, that is, according as
$|\langle c,c'\rangle|^2/(\langle c,c\rangle\langle c',c'\rangle)$ is $<1$, $=1$ or $>1$ (for different
mirrors), and in the last case this number is $\cosh^2(d/2)$, where $d$ is the distance of the mirrors.

For an $[m_1,m_2,m_3]$ group we normalise $\langle c_j,c_j\rangle=1$; then
$\langle c_1,c_2\rangle=r_3$, $\langle c_2,c_3\rangle=r_1$ and
$\langle c_3,c_1\rangle=r_2e^{i\alpha}$ after multiplying the $c_j$ by unit complex
numbers, where $\alpha$ is the angular invariant. Replacing
$\alpha$ by $2\pi-\alpha$ amounts to complex conjugation, so we assume $\alpha\in[0,\pi]$. The Gram matrix $G$ of
$(c_1,c_2,c_3)$ has determinant $-\delta$, with $\delta$ as in~\eqref{eq:dq}. As $r_j\ge1$, it has
signature $(2,1)$ if and only if $\delta>0$; then the configuration exists and is unique up to isometry, and the three
mirrors are pairwise different.

\begin{prop}[Normal form]\label{prop:normal}
Let $m_3>0$, $m_1,m_2\ge0$ and $\delta>0$. Put
$\rho_1=e^{-m_3/4}$, $\rho_2=e^{m_3/4}$ and
\begin{align*}
\tau_3&=2\sqrt{e^{m_3/2}r_1^2+e^{-m_3/2}r_2^2-2r_1r_2\cos\alpha},\qquad
R=\frac{2\sinh(m_3/2)}{\tau_3},\\
X&=\frac{8\sinh(m_3/2)}{\tau_3^2}\bigl(e^{m_3/2}r_1^2-r_1r_2\cos\alpha\bigr),\qquad
t_3=\frac{8\sinh(m_3/2)}{\tau_3^2}\,r_1r_2\sin\alpha,\\
\zeta_3&=\sqrt{R^2+e^{m_3/2}-X}.
\end{align*}
Up to isometry, $\partial C_1$ and $\partial C_2$ are the horizontal chains
$\{|\zeta|=\rho_j,\ t=0\}$ with polar vectors $(\rho_j^2,0,1)$, and
$\partial C_3$ is the chain with centre $(\zeta_3,t_3)$ and radius $R$,
with polar vector $(R^2-\zeta_3^2+it_3,\sqrt2\,\zeta_3,1)$. Here $\zeta_3>0$ and $t_3\ge0$.
\end{prop}

\begin{proof}
The fixed points of $D=I_1I_2$ may be taken to be $o$ and $\infty$. As
$I_jDI_j=D^{-1}$ for $j=1,2$, the reflection $I_j$ maps the attracting fixed point of $D$ to that of
$D^{-1}$, so it interchanges $o$ and $\infty$. If $c$ is a polar vector of $C_j$, then $I_je_1$ is a multiple of $e_3$, and~\eqref{refl} shows that $c$
is a multiple of a vector $(u,0,1)$ with $u$ real; $u>0$ as $\langle c,c\rangle>0$. So $C_j$ is orthogonal to $L_0=\{z_2=0\}$ and has the
chain $\{|\zeta|^2=u,\,t=0\}$. Let the polar vectors of $C_1,C_2$ be $(\rho_j^2,0,1)$. Then
$r_3^2=(\rho_1^2+\rho_2^2)^2/(4\rho_1^2\rho_2^2)$
gives $\rho_2/\rho_1=e^{\pm m_3/2}$. We choose which fixed point is $o$ so that the sign is $+$, and normalise $\rho_1\rho_2=1$ by a dilation. A
rotation puts the centre of $\partial C_3$ at $(\zeta_3,t_3)$ with
$\zeta_3\ge0$. With $u=R^2-\zeta_3^2$ the complex numbers
$\rho_2^2+u-it_3$ and $\rho_1^2+u+it_3$ have moduli $2\rho_2Rr_1$ and $2\rho_1Rr_2$, and the argument of their product is $\alpha$. The difference of the first and
the conjugate of the second is $\rho_2^2-\rho_1^2=2\sinh(m_3/2)$; this determines $R$, and then
$u$ and $t_3$, and gives the
displayed formulas. By Lemma~\ref{lem:trace} below, whose proof uses only $\zeta_3^2$, we have $4\sinh^2(m_3/2)\,\zeta_3^2/R^2=4\delta>0$; as $\zeta_3\ge0$, this gives $\zeta_3>0$.
\end{proof}

\subsection{The dihedral group and the words}
For $\sigma>0$ let $C_\sigma$ be the complex geodesic with polar vector $(\sigma^2,0,1)$ and $I(\sigma)$ the
reflection in it. By~\eqref{refl},
\begin{equation}\label{Isig}
I(\sigma)(u_1,u_2,u_3)=(\sigma^2u_3,\,-u_2,\,\sigma^{-2}u_1).
\end{equation}
Hence $D=I(\rho_1)I(\rho_2)$ is the dilation
$(\zeta,t)\mapsto(\lambda\zeta,\lambda^2t)$ with $\lambda=e^{-m_3}$, and $DI(\sigma)=I(\sqrt\lambda\,\sigma)$. So
\[
\Gz=\{D^n:n\in\Z\}\sqcup\{I(\sigma):\sigma\in\Sig\},\qquad
\Sig=\{e^{(2k-1)m_3/4}:k\in\Z\}.
\]
Here $I_1=I(\rho_1)$, $I_2=I(\rho_2)$, and the $I(\sigma)$ are the elements $I_1(I_2I_1)^n$, $n\in\Z$. The
squares $\sigma^2$, $\sigma\in\Sig$, form a geometric progression with ratio $e^{m_3}$.

\begin{lemma}\label{lem:trace}
Let $g_D=\operatorname{diag}(\lambda,1,\lambda^{-1})\in\mathrm{SU}(2,1)$ be the matrix of $D$. Then $g=g_DI_3$ represents $w_B$ and
\[
\tr g=-1-\hat\tau^2-i\hat v,\qquad
\hat\tau=\frac{2\sinh(m_3/2)\,\zeta_3}{R},\qquad
\hat v=\frac{2\sinh(m_3)\,t_3}{R^2},
\]
and $\hat\tau^2=4\delta$, $\hat v=8q$. So $w_B$ is regular elliptic if $f<0$ and loxodromic if $f>0$, with $f$ as in~\eqref{eq:f}.
\end{lemma}

\begin{proof}
As $I_3=-1+\langle\cdot,c_3\rangle c_3/R^2$ for the polar vector $c_3$ of Proposition~\ref{prop:normal},
$\tr g=-(\lambda+1+\lambda^{-1})+\langle g_Dc_3,c_3\rangle/R^2$, and with $a=R^2-\zeta_3^2+it_3$ we have
$\langle g_Dc_3,c_3\rangle=\lambda a+2\zeta_3^2+\lambda^{-1}\bar a$. This gives the first formula. The
expressions in terms of $\delta$ and $q$ follow from Proposition~\ref{prop:normal}. The last statement is Goldman's
classification~\cite[Section~6.2]{G}: $f$ is his discriminant $|\theta|^4-8\Re(\theta^3)+18|\theta|^2-27$ evaluated at $\theta=\tr g$.
\end{proof}

\subsection{Ping-pong}
The group $\Gz$ acts on $\bCH$ but not on $\N$, because the $I(\sigma)$ interchange $o$ and~$\infty$. So we formulate the
ping-pong argument on $\bCH$.

\begin{thm}\label{thm:disc}
Let $U\subset\bCH$ contain a non-empty open set, and suppose that
\[
\textup{(T1)}\ \ U\cap I_3U=\varnothing,\qquad
\textup{(T2)}\ \ I_3hU\subset U\quad\text{for all }h\in\Gz\setminus\{1\}.
\]
Then the triangle group is a discrete embedding of $\Z/2*\Z/2*\Z/2$.
\end{thm}

\begin{proof}
Let $U_0\subset U$ be open and non-empty, and put $V=I_3U$. Then $U\cap V=\varnothing$, $hU\subset V$ for
$h\in\Gz\setminus\{1\}$, and $I_3V=U$. As $\Gz\cong\Z/2*\Z/2$, it is enough to show that no sequence of
elements $g_k\ne1$ of the abstract free product $\Gz*\langle I_3\rangle$ converges to $1$ in $\PU$; constant sequences give faithfulness. Write
$g\ne1$ as a reduced word, alternating between letters $h\in\Gz\setminus\{1\}$ and $I_3$. By induction on the length, $gU\subset
V$ if $g$ begins and ends with letters of $\Gz$; $gV\subset U$ if $g$
begins and ends with $I_3$; and if $g$ begins with $I_3$ and ends with a letter $h_r$ of $\Gz$,
then $g(h_0U)\subset U$ for every $h_0\in\Gz\setminus\{1,h_r^{-1}\}$. The remaining words are inverses of the
third kind. So $g$ or $g^{-1}$ maps one of the open sets $U_0\subset U$, $I_3U_0\subset V$, $h_0U_0\subset V$ into a set disjoint from it, where $h_0$ can be chosen from
two fixed elements of $\Gz\setminus\{1\}$. If $g_k\to1$, then, after passing to a subsequence and possibly to inverses, one of these finitely many open sets is mapped
by all $g_k$ into the same set disjoint from it, while $g_kx\to x$ for each of its points $x$. This is a
contradiction.
\end{proof}

\subsection{Limits}
Let $\Delta=\Z/2*\Z/2*\Z/2$, with generators $x_1,x_2,x_3$ of order two.

\begin{lemma}\label{lem:limit}
If discrete embeddings $\varrho_k\colon\Delta\to\PU$ converge pointwise to a homomorphism
$\varrho$, then $\varrho$ is a discrete embedding.
\end{lemma}

Lemma~\ref{lem:limit} is the analogue for these groups of Chuckrow's theorem for Kleinian groups~\cite{Chu}. The proof uses the Zassenhaus--Kazhdan--Margulis lemma.

\begin{proof}
\emph{For $\gamma\ne1$ in $\Delta$ the elements $\gamma$ and $x_j\gamma x_j$, $j=1,2,3$, do not generate a nilpotent group.} By the Kurosh subgroup theorem~\cite[Section~I.5.5]{Serre}, a nilpotent subgroup of $\Delta$ is of order at most two or infinite cyclic, since the infinite dihedral group is not nilpotent.
If the four elements generate a group of order two, then $\gamma$ commutes with all $x_j$, so it is central and $\gamma=1$. Suppose that they lie in an infinite cyclic group. Conjugate elements of a free product have the same cyclically reduced length, so $x_j\gamma x_j=\gamma^{\pm1}$. The centraliser
of $x_j$ is $\{1,x_j\}$, so $x_j\gamma x_j=\gamma^{-1}$ for each $j$. Then $x_1x_2$ and $x_1x_3$ commute with $\gamma$. But the centralisers of these two elements are infinite cyclic groups that intersect trivially, a contradiction.

\emph{The limit.} By the Zassenhaus--Kazhdan--Margulis lemma in the form of Zassenhaus's theorem~\cite[Thm.~8.16]{Rag}, there is an open neighbourhood $\mathcal V$ of $1$ in $\PU$ such that for every discrete subgroup $\Gamma'$ of $\PU$ the set $\Gamma'\cap\mathcal V$ is contained in a connected nilpotent Lie subgroup, and so generates a nilpotent group. If $\varrho$ is not a discrete embedding, there are $\gamma_j\ne1$ in $\Delta$ with $\varrho(\gamma_j)\to1$. We fix $j$ so large that $\gamma=\gamma_j$ and its conjugates by $x_1,x_2,x_3$ are all mapped into $\mathcal V$ by~$\varrho$. Then they are mapped into $\mathcal V$ by $\varrho_k$ for large $k$. So their images under $\varrho_k$ generate a nilpotent group, in contradiction to the first part, since $\varrho_k$ is faithful.
\end{proof}

We shall often use the following: \emph{if an element of infinite order in $\Delta$ is mapped to an elliptic
element, the group is not a discrete embedding}, since the powers of an elliptic element accumulate at the
identity or are finite in number.

\subsection{Moves}\label{ss:moves}
\begin{lemma}\label{lem:move}
Let $(c_1,c_2,c_3)$ be normalised polar vectors of a triple with the invariants $r_j$, $\delta$, $q$, and put
$\mathcal T=\Re\bigl(\langle c_1,c_2\rangle\langle c_2,c_3\rangle\langle c_3,c_1\rangle\bigr)$, so that $\mathcal T=r_1r_2r_3\cos\alpha$. If $c_1$ is replaced by $I_3c_1$, then $r_1$, $r_2$, $\delta$ and $q$ do not change, where $q$ is the absolute value of the imaginary part of the triple product, and $r_3^2$ is replaced by
\begin{equation}\label{move}
r_3'^2=r_3^2+4r_1^2r_2^2-4\mathcal T .
\end{equation}
Equivalently,
\begin{equation}\label{vieta}
r_3^2+r_3'^2=1+2\delta+(2r_1^2-1)(2r_2^2-1).
\end{equation}
The new triple of reflections is $(I_3I_1I_3,I_2,I_3)$. It generates the same image group. In $\Delta$ the corresponding
substitution $x_1\mapsto x_3x_1x_3$ fixes $x_2,x_3$ and is its own inverse,
so the new abstract triple freely generates the free product.
The product of its members in the order $I_3I_1I_3,I_3,I_2$ is conjugate to $w_B$. The same holds for all the other moves.
\end{lemma}

The imaginary part may change its sign. A complex conjugation then brings the angular invariant back to $[0,\pi]$. If $r_1,r_2\ge1$, then $2r_j^2-1=\cosh m_j$. So the right side of~\eqref{vieta} is $1+2\delta+\cosh m_1\cosh m_2$, and
\begin{equation}\label{hypmove}
r_3^2\le1+2\delta\iff r_3'^2\ge\cosh m_1\cosh m_2 .
\end{equation}

\begin{proof}
We have $I_3c_1=-c_1+2\langle c_1,c_3\rangle c_3$. So $\langle I_3c_1,c_3\rangle=\langle c_1,c_3\rangle$, and
$\langle I_3c_1,c_2\rangle=-\langle c_1,c_2\rangle+2\langle c_1,c_3\rangle\langle c_3,c_2\rangle$, whose squared modulus is~\eqref{move}. By~\eqref{eq:dq}, $2\mathcal T=r_1^2+r_2^2+r_3^2-1-\delta$, and inserting this in~\eqref{move} gives~\eqref{vieta}. The Gram matrix is changed by a base change of determinant $-1$, so $\delta=-\det G$ is unchanged. The new triple product is
\[
\bigl(-\langle c_1,c_2\rangle+2\langle c_1,c_3\rangle\langle c_3,c_2\rangle\bigr)\langle c_2,c_3\rangle\langle c_3,c_1\rangle
=-\langle c_1,c_2\rangle\langle c_2,c_3\rangle\langle c_3,c_1\rangle+2r_1^2r_2^2 ,
\]
so the absolute value $q$ of its imaginary part is unchanged. Finally $(I_3I_1I_3)I_3I_2=I_3I_1I_2$, which is conjugate to $w_B$.
\end{proof}

\subsection{Scaling}\label{ss:scale}
From now on we apply a dilation so that $R=1$, and we write $z=\zeta_3>0$, $t=t_3\ge0$,
\[
a=1-z^2+it,\qquad c_3=(a,\sqrt2z,1),\qquad \langle c_3,c_3\rangle=2 .
\]
The lattice is then $\{C_\sigma:\sigma\in R^{-1}\Sig\}$; we write $\Sig$ for $R^{-1}\Sig$ again. It is still true that the $\sigma^2$ form a
progression with ratio
\[
\ell:=e^{m_3}.
\]
We also put
\[
s=\sinh(m_3/2),\quad c=\cosh(m_3/2)=r_3,\quad e=s^2,\quad h=\cosh m_3=1+2e,
\]
so that $c^2=1+e$, $\sinh m_3=2sc$, $\ell^{1/2}=c+s$, and $g_D=\operatorname{diag}(\ell^{-1},1,\ell)$. By Lemma~\ref{lem:trace},
\begin{equation}\label{zt}
z^2=\frac{\delta}{s^2},\qquad t=\frac{2q}{sc}.
\end{equation}
Since $1+2\delta\ge r_3^2=1+s^2$ means $2z^2\ge1$, and $q^2/\delta\ge r_3^2$ means $t^2\ge4z^2$, the hypothesis~\eqref{hyp} says
\[
z\ge1/\sqrt2\quad\text{or}\quad t\ge2z .
\]
These numbers have the meaning given in the introduction. The vector $e_2$ is polar to the complex axis $L_0=\{u_2=0\}$ of $D$, with $\langle e_2,e_2\rangle=1$ and $\langle e_2,c_3\rangle=\sqrt2z$, so $z=|\langle e_2,c_3\rangle|/\sqrt{\langle e_2,e_2\rangle\langle c_3,c_3\rangle}$. Hence $L_0$ and $C_3$ are at distance $2\operatorname{arcosh}z$, asymptotic, or meet at the angle $\arccos z$, according as $z>1$, $z=1$ or $z<1$. As $\langle I_3e_2,e_2\rangle=2z^2-1$, the lines $L_0$ and $I_3L_0$ are orthogonal exactly for $z=1/\sqrt2$. The condition $2r_1r_2r_3\cos\alpha\le r_1^2+r_2^2$ of Corollary~\ref{cor:iso}(b) means $\delta\ge r_3^2-1$, that is, $z\ge1$. For $t\ge2z$ see Section~\ref{sec:shadow}.

We call the case $t\ge2z$ the \emph{separated case}, and the case $t<2z$, $z\ge1/\sqrt2$ the \emph{crossing case}.

A Hermitian form $F$ on $\C^3$ will be evaluated on null vectors only; its sign on a null vector depends only on the
point of $\bCH$, and we write $\{F<0\}\subset\bCH$ and so on. We use the forms
\[
J(u)=\langle u,u\rangle,\qquad T(u)=\Im(u_1\bar u_3).
\]
On standard lifts, $T$ is the height~$t$.

\section{The shadow of \texorpdfstring{$C_3$}{C3} and two wall identities}\label{sec:shadow}

\subsection{The shadow}\label{ss:shadow}
Let $L_0=\{u_2=0\}$ be the complex axis of $D$, and $\Pi$ the orthogonal projection of $\CH\cup\bCH$ onto the
closure of $L_0$. In the coordinate $w=u_1/u_3$ the complex geodesic $L_0$ is the half-plane $\Re w<0$, $\Pi(u)$
has the coordinate $u_1/u_3$, and $D$ acts by $w\mapsto\ell^{-2}w$, with axis the negative real half-line. The fibre over $-\sigma^2$ consists of $C_\sigma$ in $\CH$ and
$\partial C_\sigma$ in $\bCH$. We have $\Pi I(\sigma)=I(\sigma)\Pi$, where $I(\sigma)$ acts on $L_0$ as the half-turn $w\mapsto\sigma^4/w$ about
$-\sigma^2$. We write $\bar L_0$ for $L_0$ with its ideal boundary, and for $E\subset\bar L_0$ we write $\Pi^{-1}(E)$ for the set of points of $\bCH$ that
project into~$E$. An \emph{open half-plane of $\bar L_0$} is an open half-plane of $L_0$ together with the open arc of ideal points that belongs to it; it is open in~$\bar L_0$.

The point $(\zeta,s')$ of $\N$ has $w=-|\zeta|^2+is'$. On $\partial C_3$ we have $\zeta=z+e^{i\varphi}$ and
$s'=t-2z\sin\varphi$, so $w=w_0-2ze^{i\varphi}$ with $w_0=-(1+z^2)+it$. So $C_3$ is projected onto the round disc
\begin{equation}\label{shadow}
\cS=\{\,|w-w_0|<2z\,\},\qquad w_0=-(1+z^2)+it ,
\end{equation}
which lies in $L_0$, since $2z\le1+z^2$, and is convex in the hyperbolic metric of $L_0$. We call $\cS$ the \emph{shadow} of $C_3$; it was introduced, and used for the
reflections in $\Gz$, by Liao and Xie~\cite[Section~3]{LX} for $z>1$. As $C_\sigma$ and $C_3$ intersect if and only if
$-\sigma^2\in\cS$,
\begin{equation}\label{ell}
w_\sigma\ \text{is elliptic}\iff-\sigma^2\in\cS .
\end{equation}
In the separated case, $\cS$ does not meet the axis of $D$ and no lattice word is elliptic. In the crossing case
$\cS$ meets the axis in the open interval with end points $-x_-$ and $-x_+$, where
\begin{equation}\label{xpm}
x_\pm=1+z^2\pm\sqrt{4z^2-t^2},\qquad x_-x_+=(1-z^2)^2+t^2=|a|^2 .
\end{equation}
If no lattice word is elliptic, no $\sigma^2$ lies in $(x_-,x_+)$, and as
consecutive $\sigma^2$ have ratio $\ell$, $x_+/x_-\le\ell$. This is equivalent to $(x_+-x_-)/(x_++x_-)\le(\ell-1)/(\ell+1)=s/c$, that is, to
\begin{equation}\label{adm}
4z^2-t^2\ \le\ \frac{e}{1+e}\,(1+z^2)^2 .
\end{equation}

\subsection{Two identities}
The next lemma shows how $I_3$ acts on the two kinds of walls. It is the source of the condition $z\ge1/\sqrt2$: the coefficient $1-2z^2=-\langle I_3e_2,e_2\rangle$ in~\eqref{wall1} changes its sign when $L_0$ and $I_3L_0$ are orthogonal.

\begin{lemma}\label{lem:walls}
Let $H(u)=|u_1-w_0u_3|^2-4z^2|u_3|^2$, so that $\{H<0\}=\Pi^{-1}(\cS)$. Then
\begin{align}
H+H\circ I_3&=4z^2J+2(1-2z^2)\,|\langle\cdot,c_3\rangle|^2,\label{wall1}\\
H-H\circ I_3&=2\,|\langle\cdot,I_3e_2\rangle|^2-2\,|\langle\cdot,e_2\rangle|^2 .\label{wall2}
\end{align}
Hence $H+H\circ I_3\le0$ on null vectors if $z\ge1/\sqrt2$. If $t\ge2z$, then $T+T\circ I_3\ge0$ on null vectors.
\end{lemma}

\begin{proof}
Let $m=\langle u,c_3\rangle=u_1+\sqrt2zu_2+\bar au_3$ and $L=u_1-w_0u_3$. As $\bar a=-w_0-2z^2$ and $w_0+\bar w_0=-2(1+z^2)$, we have $L=m-\sqrt2zu_2+2z^2u_3$ and $J(u)=2\Re(L\bar u_3)-2(1+z^2)|u_3|^2+|u_2|^2$. Inserting the first formula in the second and in $H=|L|^2-4z^2|u_3|^2$, we find
\begin{equation}\label{Hform}
H(u)=|m|^2-2\sqrt2z\Re(m\bar u_2)+2z^2J(u).
\end{equation}
The reflection $I_3$ preserves $m$ and $J$, and replaces $u_2$ by $\sqrt2zm-u_2=\langle u,I_3e_2\rangle$. So
\[
H(I_3u)=(1-4z^2)|m|^2+2\sqrt2z\Re(m\bar u_2)+2z^2J(u).
\]
The sum of the two is~\eqref{wall1}. The difference is $4z^2|m|^2-4\sqrt2z\Re(m\bar u_2)=2|\sqrt2zm-u_2|^2-2|u_2|^2$, which is~\eqref{wall2}.

For $T$, consider the $I_3$-invariant form $T+T\circ I_3+\frac t2J$. At $c_3$ it is $2t+t\ge0$. On $c_3^\perp$, where $I_3=-1$ and $T(u)=\Im(L\bar u_3)+t|u_3|^2$, it is
\[
2\Im(L\bar u_3)+2t|u_3|^2+\frac t{4z^2}|L|^2-t|u_3|^2
=\frac t{4z^2}|L|^2+2\Im(L\bar u_3)+t|u_3|^2 ,
\]
which is positive semidefinite, since $\frac{t^2}{4z^2}\ge1$. So $T+T\circ I_3\ge0$ where $J=0$.
\end{proof}

\section{Reduction to three conditions}\label{sec:red}

\subsection{The bisector and the wedge}
\begin{figure}[htbp]
\centering
\begin{tikzpicture}[x=1.12cm,y=.56cm,figtext]
  \begin{scope}
    \fill[figblue!10] plot[smooth cycle] coordinates {
      (-1.02,-4.94) (-0.55,-4.71) (-0.18,-4.32) (0.17,-3.91) (0.54,-3.52) (0.94,-3.17)
      (1.38,-2.86) (1.78,-2.50) (2.07,-2.05) (2.28,-1.56) (2.42,-1.04) (2.53,-0.51)
      (2.60,0.02) (2.65,0.55) (2.68,1.09) (2.70,1.62) (2.69,2.16) (2.66,2.70)
      (2.61,3.23) (2.52,3.76) (2.37,4.28) (2.07,4.71) (1.56,4.71) (1.09,4.45)
      (0.60,4.23) (0.07,4.12) (-0.46,4.04) (-0.91,3.77) (-1.21,3.32) (-1.40,2.82)
      (-1.54,2.30) (-1.64,1.78) (-1.72,1.25) (-1.77,0.71) (-1.81,0.18) (-1.84,-0.36)
      (-1.86,-0.90) (-1.86,-1.43) (-1.84,-1.97) (-1.81,-2.51) (-1.77,-3.04) (-1.70,-3.57)
      (-1.59,-4.10) (-1.41,-4.60)};
    \fill[white] plot[smooth cycle] coordinates {
      (-0.60,-1.42) (-0.37,-1.39) (-0.16,-1.28) (0.04,-1.16) (0.25,-1.04) (0.46,-0.93)
      (0.68,-0.85) (0.89,-0.75) (1.09,-0.62) (1.23,-0.43) (1.33,-0.22) (1.40,0.01)
      (1.43,0.24) (1.45,0.48) (1.44,0.71) (1.40,0.94) (1.32,1.16) (1.16,1.33)
      (0.93,1.37) (0.70,1.32) (0.47,1.25) (0.24,1.21) (0.01,1.19) (-0.23,1.17)
      (-0.45,1.10) (-0.64,0.96) (-0.78,0.77) (-0.87,0.55) (-0.93,0.32) (-0.97,0.09)
      (-0.99,-0.14) (-1.00,-0.38) (-0.99,-0.61) (-0.95,-0.85) (-0.89,-1.08) (-0.79,-1.29)};
    \draw[figblue,line width=.9pt] plot[smooth cycle] coordinates {
      (-1.02,-4.94) (-0.55,-4.71) (-0.18,-4.32) (0.17,-3.91) (0.54,-3.52) (0.94,-3.17)
      (1.38,-2.86) (1.78,-2.50) (2.07,-2.05) (2.28,-1.56) (2.42,-1.04) (2.53,-0.51)
      (2.60,0.02) (2.65,0.55) (2.68,1.09) (2.70,1.62) (2.69,2.16) (2.66,2.70)
      (2.61,3.23) (2.52,3.76) (2.37,4.28) (2.07,4.71) (1.56,4.71) (1.09,4.45)
      (0.60,4.23) (0.07,4.12) (-0.46,4.04) (-0.91,3.77) (-1.21,3.32) (-1.40,2.82)
      (-1.54,2.30) (-1.64,1.78) (-1.72,1.25) (-1.77,0.71) (-1.81,0.18) (-1.84,-0.36)
      (-1.86,-0.90) (-1.86,-1.43) (-1.84,-1.97) (-1.81,-2.51) (-1.77,-3.04) (-1.70,-3.57)
      (-1.59,-4.10) (-1.41,-4.60)};
    \draw[figblue,line width=.9pt] plot[smooth cycle] coordinates {
      (-0.60,-1.42) (-0.37,-1.39) (-0.16,-1.28) (0.04,-1.16) (0.25,-1.04) (0.46,-0.93)
      (0.68,-0.85) (0.89,-0.75) (1.09,-0.62) (1.23,-0.43) (1.33,-0.22) (1.40,0.01)
      (1.43,0.24) (1.45,0.48) (1.44,0.71) (1.40,0.94) (1.32,1.16) (1.16,1.33)
      (0.93,1.37) (0.70,1.32) (0.47,1.25) (0.24,1.21) (0.01,1.19) (-0.23,1.17)
      (-0.45,1.10) (-0.64,0.96) (-0.78,0.77) (-0.87,0.55) (-0.93,0.32) (-0.97,0.09)
      (-0.99,-0.14) (-1.00,-0.38) (-0.99,-0.61) (-0.95,-0.85) (-0.89,-1.08) (-0.79,-1.29)};
    \draw[wall,dashed] (-2.35,0) -- (3.45,0);
    \filldraw[fill=figgreen!22,draw=figgreen,line width=.8pt]
      plot[smooth cycle] coordinates {
      (0.28,1.46) (0.50,1.46) (0.70,1.51) (0.91,1.56) (1.12,1.61) (1.33,1.66)
      (1.52,1.75) (1.69,1.87) (1.82,2.04) (1.91,2.23) (1.98,2.44) (2.03,2.65)
      (2.06,2.86) (2.07,3.07) (2.07,3.28) (2.04,3.50) (2.00,3.70) (1.92,3.90)
      (1.77,4.05) (1.56,4.08) (1.36,4.01) (1.17,3.91) (0.99,3.80) (0.80,3.70)
      (0.62,3.59) (0.44,3.48) (0.27,3.34) (0.14,3.17) (0.04,2.98) (-0.03,2.78)
      (-0.07,2.57) (-0.10,2.36) (-0.10,2.15) (-0.07,1.94) (-0.02,1.73) (0.10,1.55)};
    \filldraw[fill=figgreen!65,draw=figgreen!60!black] plot[smooth cycle] coordinates {
      (0.50,2.41) (0.65,2.41) (0.80,2.48) (0.93,2.56) (1.06,2.64) (1.18,2.73)
      (1.30,2.83) (1.41,2.95) (1.49,3.08) (1.55,3.22) (1.58,3.37) (1.56,3.53)
      (1.46,3.64) (1.31,3.63) (1.17,3.56) (1.03,3.49) (0.90,3.40) (0.78,3.32)
      (0.66,3.22) (0.55,3.10) (0.47,2.97) (0.41,2.82) (0.39,2.67) (0.40,2.52)};
    \filldraw[fill=figgreen!65,draw=figgreen!60!black] plot[smooth cycle] coordinates {
      (0.47,1.65) (0.36,1.71) (0.32,1.84) (0.33,1.96) (0.39,2.08) (0.47,2.18)
      (0.58,2.25) (0.70,2.31) (0.82,2.36) (0.94,2.40) (1.06,2.44) (1.19,2.48)
      (1.32,2.48) (1.42,2.41) (1.46,2.28) (1.45,2.15) (1.40,2.03) (1.32,1.93)
      (1.22,1.86) (1.10,1.80) (0.97,1.76) (0.85,1.72) (0.72,1.68) (0.60,1.65)};
    \fill (-.1,2.2) circle[radius=2pt] (1.9,2.2) circle[radius=2pt];
    \fill (0,0) circle[radius=1.6pt] node[below=1pt] {$o$};
    \node[figblue,anchor=south] at (.25,4.75) {$\{N\circ g_D=0\}$};
    \node[figblue,anchor=north] at (-.15,-1.45) {$\{N=0\}$};
    \node[figblue] at (-.95,-3) {$\cW$};
    \node[figorange,anchor=south west,inner sep=1pt] at (2.75,.1) {$T=0$};
    \draw[thin] (1.0,3.1) -- (2.75,4.6) node[right,inner sep=1pt] {$I_3\Hp$};
    \draw[thin] (1.1,2.0) -- (2.9,1.45) node[right,inner sep=1pt] {$I_3D^{-1}\Hm$};
    \draw[thin] (1.9,2.2) -- (2.95,3.0) node[right,inner sep=1pt] {$\partial C_3$};
    \draw[thin] (.05,2.95) -- (-1.75,4.3) node[above,inner sep=1pt] {$U$};
    \node[anchor=north] at (.4,-5.4) {(a)};
  \end{scope}
  \begin{scope}[shift={(5.05,0)},x=1.45cm,y=1cm]
    \fill[figblue!10] (1.5,-2.4) rectangle (3,2.4);
    \foreach \x in {0,1.5,3,4.5} {
      \fill[black!14] (\x-.09,-2.4) rectangle (\x+.09,2.4);
      \draw[figblue,line width=.9pt] (\x,-2.4) -- (\x,2.4);}
    \draw[wall,dashed] (-.25,0) -- (4.75,0);
    \node[figblue] at (.75,2.7) {$D\cW$};
    \node[figblue] at (2.25,2.7) {$\cW$};
    \node[figblue] at (3.75,2.7) {$D^{-1}\cW$};
    \filldraw[fill=figgreen!45,draw=figgreen,line width=.8pt]
      (2.25,1.25) ellipse[x radius=.52,y radius=.5] node[black] {$U$};
    \filldraw[fill=white,draw=figgreen,line width=.8pt]
      (.75,1.25) ellipse[x radius=.52,y radius=.5] node[black] {$DU$};
    \filldraw[fill=white,draw=figgreen,line width=.8pt]
      (3.75,1.25) ellipse[x radius=.54,y radius=.5] node[black] {$D^{-1}U$};
    \filldraw[fill=white,draw=figgreen,line width=.8pt]
      (1.62,-1.25) ellipse[x radius=.55,y radius=.5] node[black] {$I(\sigma)U$};
    \filldraw[fill=white,draw=figgreen,line width=.8pt]
      (3.12,-1.25) ellipse[x radius=.57,y radius=.5] node[black] {$I(\sigma')U$};
    \draw[move] (.98,1.78) to[bend left=35] node[above,pos=.22] {$I_3$} (1.98,1.78);
    \draw[move] (3.52,1.78) to[bend right=35] node[above,pos=.22] {$I_3$} (2.52,1.78);
    \draw[move] (1.78,-.72) -- node[left,inner sep=2pt,pos=.72] {$I_3$} (2.1,.7);
    \draw[move] (2.96,-.72) -- node[right,inner sep=2pt,pos=.72] {$I_3$} (2.42,.7);
    \node[figorange,anchor=west,inner sep=1pt] at (4.62,.28) {$K$};
    \node[anchor=north] at (2.25,-2.65) {(b)};
  \end{scope}
\end{tikzpicture}
\caption{The trapping region in the separated case, where the wall is $\{T=0\}$
and $K=\{T>0\}$. (a)~The slice $\{\Im\zeta=0\}$ of $\N$ for $R=1$, $r_3^2=1.1$, $\zeta_3=0.9$, $t_3=2.2$
(horizontal axis~$\zeta$, vertical axis~$t$, different scales). The
wedge~$\cW$ (shaded) lies between two nested spheres around~$o$. The two dark discs are the slices of the
two halves of $I_3\cO$; in this slice $U$ is the region bounded by the curve through the
two points of $\partial C_3$. (b)~Schematic picture of~\textup{(T2)}. The powers of~$D$ move
$U$ into other translates of~$\cW$, and the reflections $I(\sigma)$ move it across the
wall. In both cases $I_3$ maps the image back into~$U$. The grey strips
are removed in Section~\ref{sec:cc}, where the wedge is made narrower.}
\label{fig:wedge}
\end{figure}
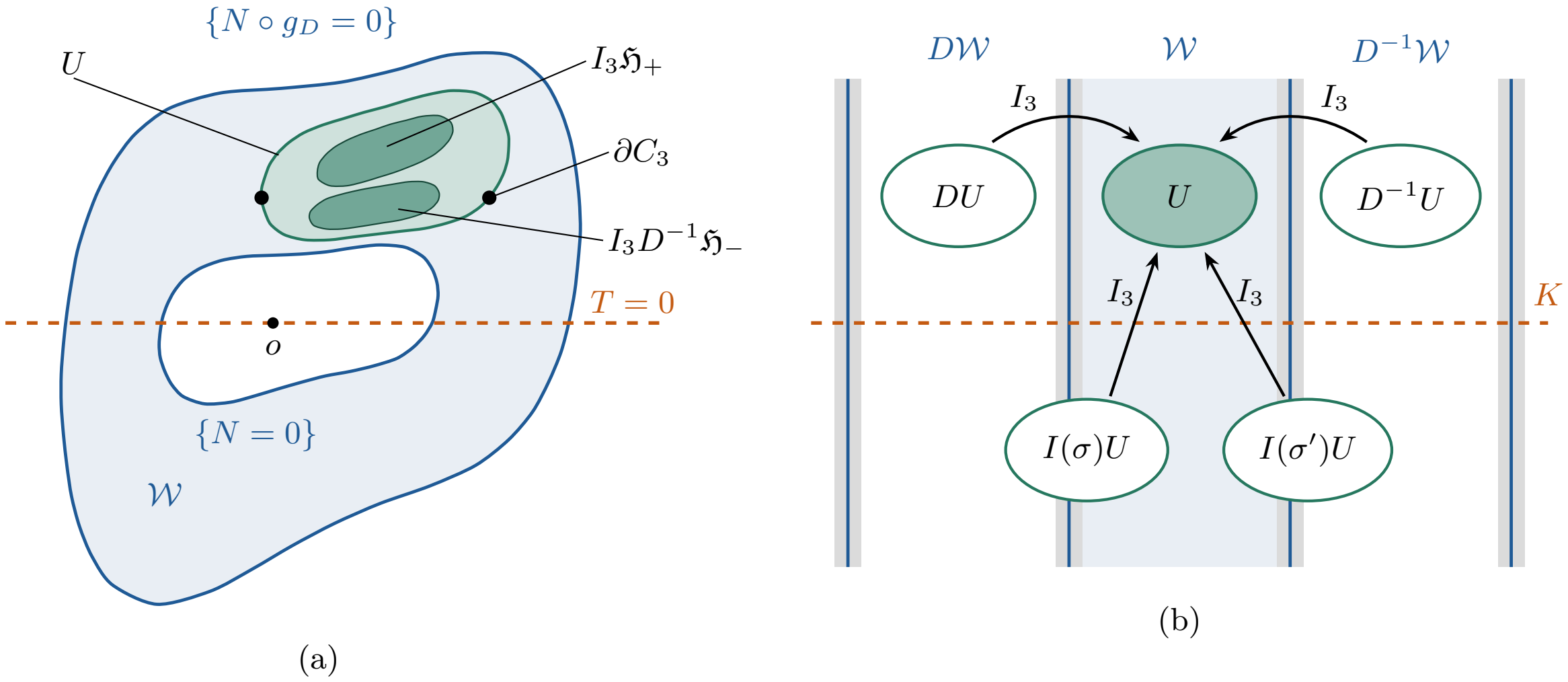

Assume that $w_B$ is loxodromic and $a\ne0$. Let $\nu$ be the eigenvalue of $g=g_DI_3$ of largest modulus, $\rho=|\nu|>1$; the other
eigenvalues are $1/\bar\nu$ and $\bar\nu/\nu$. Let $v_+$ and $v_-$ be eigenvectors for $\nu$ and $1/\bar\nu$; they represent the attracting
and the repelling fixed point of $w_B$. As $I_3v=-v+\langle v,c_3\rangle c_3$, the equation $I_3v=\nu g_D^{-1}v$ becomes $(1+\nu g_D^{-1})v=\langle v,c_3\rangle c_3$. The matrix $1+\nu g_D^{-1}$ is invertible. Otherwise its $j$-th diagonal entry vanishes for some $j$, and the $j$-th coordinate of the equation gives $\langle v,c_3\rangle=0$, since no coordinate of $c_3=(a,\sqrt2z,1)$ is zero; but then $v$ is a multiple of $e_j$, which is not orthogonal to $c_3$. The same holds for $1/\bar\nu$, and we get
\begin{equation}\label{vpm}
v_+=\Bigl(\frac a{1+\nu\ell},\ \frac{\sqrt2z}{1+\nu},\ \frac1{1+\nu/\ell}\Bigr),\qquad
v_-=\Bigl(\frac a{\bar\nu+\ell},\ \frac{\sqrt2z}{\bar\nu+1},\ \frac1{\bar\nu+1/\ell}\Bigr),
\end{equation}
where we normalised $\langle v,c_3\rangle=1$ and then divided $v_-$ by $\bar\nu$. Put
\begin{equation}\label{Ndef}
N(u)=\kappa_0\bigl(|\langle u,v_-\rangle|^2-|\langle u,v_+\rangle|^2\bigr)
\end{equation}
with a constant $\kappa_0>0$ to be chosen in Section~\ref{sec:par}. Let
\[
\Hp=\{N>0\},\quad\Hm=\{N<0\},\qquad \cW=\Hm\cap D^{-1}\Hp,\qquad\cO=\Hp\cup D^{-1}\Hm,
\]
and $\cW^c=\bCH\setminus\cW=\{N\ge0\}\cup\{N\circ g_D\le0\}$. We call $\cW$ the \emph{wedge}. Figure~\ref{fig:wedge} shows the wedge and the region~$U$ constructed below.

The antiunitary map
\begin{equation}\label{iota}
\iota(u)=(a\bar u_3,\ \bar u_2,\ \bar u_1/\bar a)
\end{equation}
satisfies $\langle\iota u,\iota u'\rangle=\overline{\langle u,u'\rangle}$ and fixes $c_3$, so it commutes with $I_3$. Moreover
$T\circ\iota=T$. Put $\iota'=\iota g_D^{-1}$, that is,
\begin{equation}\label{iotap}
\iota'(u)=(\ell^{-1}a\bar u_3,\ \bar u_2,\ \ell\bar u_1/\bar a).
\end{equation}
This is also an antiunitary involution, and by~\eqref{vpm} it exchanges $v_+$ and $v_-$. Hence
\begin{equation}\label{Niota}
N\circ\iota'=-N,\qquad\text{that is,}\qquad N\circ\iota=-N\circ g_D ,
\end{equation}
so that $\cO=\Hp\cup\iota\Hp$ and $\iota\cW=\cW$.

\subsection{The reduction}
\begin{prop}\label{prop:red}
Let $w_B$ be loxodromic and $a\ne0$, let $F$ be a Hermitian form and $K\subset\bCH$ an open set. Suppose that
\begin{itemize}[leftmargin=3.2em]
\item[\textup{(A)}] $N\circ g_D>N$ on non-zero null vectors \textup{(monotonicity)};
\item[\textup{(B)}] $N+N\circ I_3<0$ on non-zero null vectors \textup{(containment in the wedge)};
\item[\textup{(C)}] $I_3\cW^c\subset K$ \textup{(containment behind the wall)};
\item[\textup{(K1)}] $F+F\circ I_3\le0$ on null vectors, and $\{F<0\}\subset K$;
\item[\textup{(K2)}] $I(\sigma) K\cap K=\varnothing$ and $I(\sigma) K\subset\{F>0\}$ for all $\sigma\in\Sig$.
\end{itemize}
Then the group is a discrete embedding.
\end{prop}

\begin{proof}
\emph{Step 1: $I_3\cO\subset\cW$.} By (B), $I_3\Hp\subset\Hm$. Since $v_+$ and $v_-$ are eigenvectors of $g$ for eigenvalues of modulus $\rho$ and $\rho^{-1}$, and
$\langle gu,v\rangle=\langle u,g^{-1}v\rangle$,
\[
N(gu)=\kappa_0\bigl(\rho^2|\langle u,v_-\rangle|^2-\rho^{-2}|\langle u,v_+\rangle|^2\bigr)\ge\rho^{-2}N(u)+\kappa_0(\rho^2-\rho^{-2})|\langle u,v_-\rangle|^2 .
\]
So $g\Hp\subset\Hp$, that is, $I_3\Hp\subset D^{-1}\Hp$, and hence $I_3\Hp\subset\cW$. Applying $\iota$ gives $I_3\iota\Hp\subset\cW$.

\emph{Step 2: $D^n\cW\subset\cO$ for $n\ne0$.} By (A), $N$ increases along the orbits of $g_D$. If $x\in\cW$ and $n\ge1$, then $N(D^nx)\ge N(Dx)>0$; if $n\le-1$, then
$N(D\,D^nx)\le N(x)<0$.

\emph{Step 3: the region.} Let $B=\{F<F\circ I_3\}$ and
\[
U=(B\cap\cW)\cup I_3\cO ,
\]
a non-empty open set. We have $B\cap I_3B=\varnothing$, and $B\subset\{F<0\}\subset K$ by (K1). As $\cO\subset\cW^c$, Step~1 and (C) give $U\subset\cW\cap K$.

\emph{(T1).} $I_3U=I_3(B\cap\cW)\cup\cO$. Now $\cO\cap U\subset\cO\cap\cW=\varnothing$, and $I_3(B\cap\cW)$ is disjoint from $B$ and from $I_3\cO$.

\emph{(T2) for $h=D^n$.} By Step~2, $I_3D^nU\subset I_3D^n\cW\subset I_3\cO\subset U$.

\emph{(T2) for $h=I(\sigma)$.} Let $y\in I(\sigma) U\subset I(\sigma) K$. By (K2), $y\notin K$ and $F(y)>0$. By (K1), $F(I_3y)\le-F(y)<F(y)$ for a representative of $y$,
that is, $I_3y\in B$. As $y\notin K$, (C) gives $y\notin I_3\cW^c$, so $I_3y\in\cW$. Hence $I_3y\in B\cap\cW\subset U$.

Now apply Theorem~\ref{thm:disc}.
\end{proof}

\subsection{The walls}
\begin{lemma}\label{lem:K}
\textup{(K1)} and \textup{(K2)} hold in the following two cases.
\begin{enumerate}[label=\textup{(\roman*)}]
\item $t\ge2z$, $F=-T$ and $K=\{T>0\}$.
\item $t<2z$, $z\ge1/\sqrt2$, all lattice words are non-elliptic, $F=H$, and
$K=\Pi^{-1}(P_+\cap P_-)$, where $P_\pm$ is the open half-plane of $\bar L_0$ that contains $\cS$ and is bounded by the
geodesic tangent to $\cS$ at $-x_\pm$.
\end{enumerate}
\end{lemma}

\begin{proof}
(i) (K1) is Lemma~\ref{lem:walls}. By~\eqref{Isig}, $T\circ I(\sigma)=-T$, which gives (K2).

(ii) (K1) is Lemma~\ref{lem:walls} and the inclusion $\cS\subset P_+\cap P_-$. For (K2) let $\sigma\in\Sig$. As $w_\sigma$ is not elliptic, $\sigma^2\ge x_+$ or $\sigma^2\le x_-$; let
$\sigma^2\ge x_+$, the other case being the same. The boundary circle of $\cS$ crosses the axis of $D$ at $-x_+$, so $\partial P_+$ is different from the axis and meets it only at $-x_+$. Hence
$P_+$ meets the axis in $(-x_+,0)$, and $-\sigma^2\notin P_+$. So there is a geodesic
through $-\sigma^2$ that does not meet $P_+$. It bounds an open half-plane $P\supset P_+$ of $\bar L_0$, and the half-turn
$I(\sigma)$ maps $P$ onto the interior of its complement. So $I(\sigma) K\subset\Pi^{-1}(I(\sigma) P)$, where $I(\sigma) P$ is open in $\bar L_0$ and disjoint from $P_+\supset\cS$, and hence also disjoint from the closure
of $\cS$ in $\bar L_0$. So $I(\sigma) K\cap K=\varnothing$ and $H>0$ on $I(\sigma) K$.
\end{proof}

The walls depend on the lattice only through the condition that no lattice word is elliptic; all $\sigma$ are treated at
once. It remains to prove (A), (B), and (C) for these two walls, as far as they are true, and to find a
substitute for the rest of the crossing case.

\section{The parameters}\label{sec:par}
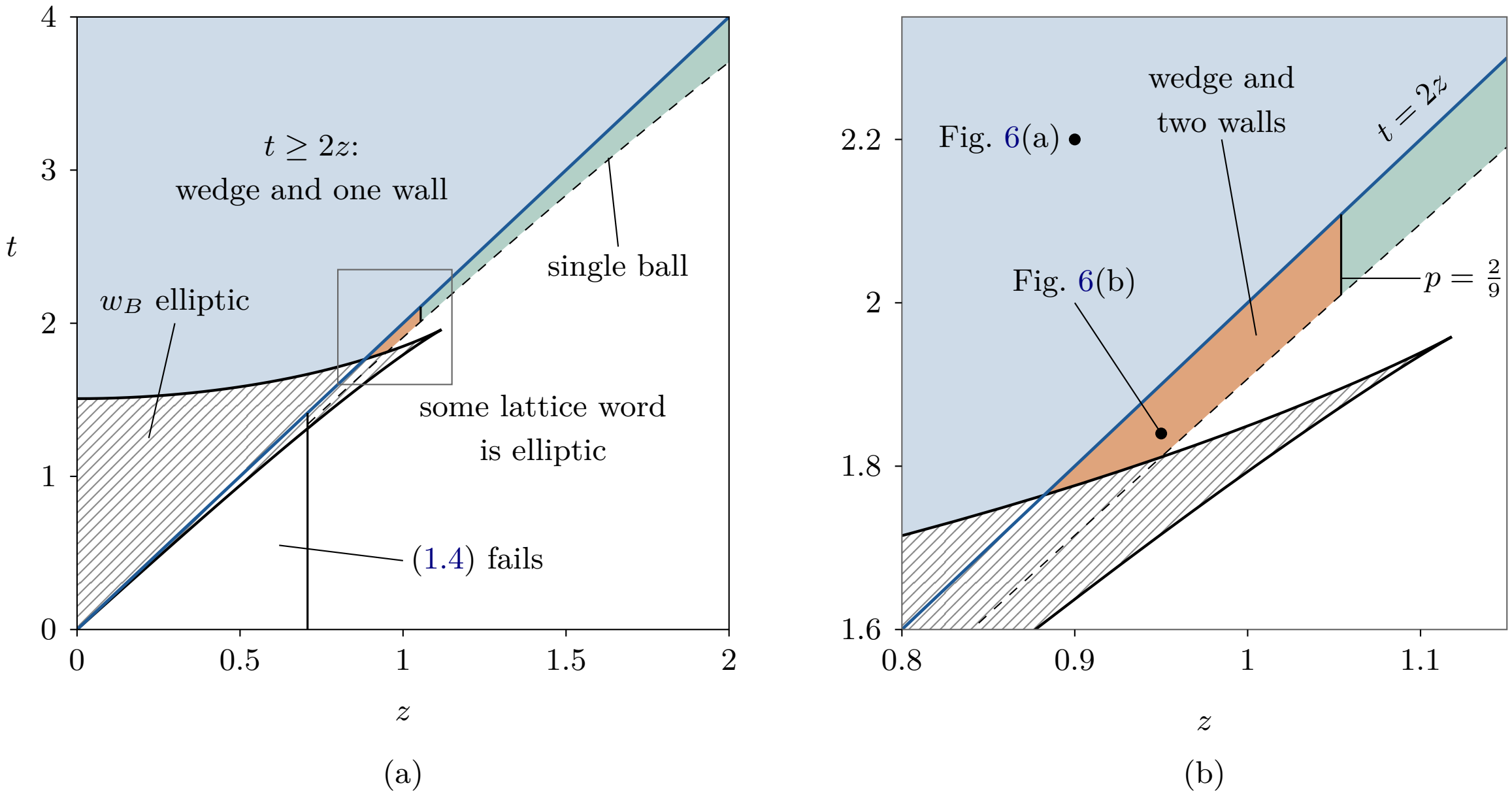
\begin{figure}[htbp]
\centering
\begin{tikzpicture}[figtext]
  \begin{scope}[x=3.3cm,y=1.55cm]
    \begin{scope}
      \clip (0,0) rectangle (2,4);
      \fill[figblue!22] (0,0) -- (2,4) -- (0,4) -- cycle;
      \fill[figgreen!35] (1.0541,2.1082) -- plot[domain=1.0541:2,samples=61,variable=\zz]
        ({\zz},{sqrt(max(0,4*\zz*\zz-(1+\zz*\zz)^2/11))}) -- (2,4) -- cycle;
      \fill[figorange!55] (.7071,1.4142) -- plot[domain=.7071:1.0541,samples=41,variable=\zz]
        ({\zz},{sqrt(max(0,4*\zz*\zz-(1+\zz*\zz)^2/11))}) -- (1.0541,2.1082) -- cycle;
      \fill[white] plot[domain=0:90,samples=91,variable=\s]
        ({sin(\s)*cos(\s)/sqrt(.2)},{(1+sin(\s)^2)*cos(\s)*sqrt((1+sin(\s)^2)/.44)}) -- cycle;
      \fill[pattern=north east lines,pattern color=black!45] plot[domain=0:90,samples=91,variable=\s]
        ({sin(\s)*cos(\s)/sqrt(.2)},{(1+sin(\s)^2)*cos(\s)*sqrt((1+sin(\s)^2)/.44)}) -- cycle;
      \draw[line width=.8pt] plot[domain=0:90,samples=91,variable=\s]
        ({sin(\s)*cos(\s)/sqrt(.2)},{(1+sin(\s)^2)*cos(\s)*sqrt((1+sin(\s)^2)/.44)});
      \draw[figblue,line width=.9pt] (0,0) -- (2,4);
      \draw[dashed] plot[domain=.7071:2,samples=61,variable=\zz]
        ({\zz},{sqrt(max(0,4*\zz*\zz-(1+\zz*\zz)^2/11))});
      \draw[line width=.6pt] (.7071,0) -- (.7071,1.4142);
      \draw[line width=.6pt] (1.0541,2.0098) -- (1.0541,2.1082);
    \end{scope}
    \draw (0,0) rectangle (2,4);
    \foreach \x/\l in {0/0,.5/0.5,1/1,1.5/1.5,2/2} \draw (\x,0) -- ++(0,-2pt) node[below] {$\l$};
    \foreach \y in {0,1,2,3,4} \draw (0,\y) -- ++(-2pt,0) node[left] {$\y$};
    \node at (1,-.55) {$z$};
    \node at (-.2,2.5) {$t$};
    \node[align=center] at (.72,3) {$t\ge2z$:\\wedge and one wall};
    \draw[thin] (1.63,3.08) -- (1.66,2.5) node[below,inner sep=2pt] {single ball};
    \node[align=center] at (1.43,1.3) {some lattice word\\is elliptic};
    \draw[thin] (.62,.55) -- (1.0,.45) node[right,inner sep=2pt] {\eqref{hyp} fails};
    \draw[thin] (.22,1.25) -- (.3,2.0) node[above,inner sep=2pt] {$w_B$ elliptic};
    \draw[black!60] (.8,1.6) rectangle (1.15,2.35);
    \node at (1,-.95) {(a)};
  \end{scope}
  \begin{scope}[shift={(8.35,0)},x=17.5cm,y=8.267cm]
    \begin{scope}[shift={(-.8,-1.6)}]
    \begin{scope}
      \clip (.8,1.6) rectangle (1.15,2.35);
      \fill[figblue!22] (0,0) -- (2,4) -- (0,4) -- cycle;
      \fill[figgreen!35] (1.0541,2.1082) -- plot[domain=1.0541:2,samples=61,variable=\zz]
        ({\zz},{sqrt(max(0,4*\zz*\zz-(1+\zz*\zz)^2/11))}) -- (2,4) -- cycle;
      \fill[figorange!55] (.7071,1.4142) -- plot[domain=.7071:1.0541,samples=41,variable=\zz]
        ({\zz},{sqrt(max(0,4*\zz*\zz-(1+\zz*\zz)^2/11))}) -- (1.0541,2.1082) -- cycle;
      \fill[white] plot[domain=0:90,samples=91,variable=\s]
        ({sin(\s)*cos(\s)/sqrt(.2)},{(1+sin(\s)^2)*cos(\s)*sqrt((1+sin(\s)^2)/.44)}) -- cycle;
      \fill[pattern=north east lines,pattern color=black!45] plot[domain=0:90,samples=91,variable=\s]
        ({sin(\s)*cos(\s)/sqrt(.2)},{(1+sin(\s)^2)*cos(\s)*sqrt((1+sin(\s)^2)/.44)}) -- cycle;
      \draw[line width=.8pt] plot[domain=0:90,samples=91,variable=\s]
        ({sin(\s)*cos(\s)/sqrt(.2)},{(1+sin(\s)^2)*cos(\s)*sqrt((1+sin(\s)^2)/.44)});
      \draw[figblue,line width=.9pt] (.8,1.6) -- (1.15,2.3);
      \draw[dashed] plot[domain=.8:1.15,samples=41,variable=\zz]
        ({\zz},{sqrt(max(0,4*\zz*\zz-(1+\zz*\zz)^2/11))});
      \draw[line width=.6pt] (1.0541,2.0098) -- (1.0541,2.1082);
    \end{scope}
    \draw[black!60] (.8,1.6) rectangle (1.15,2.35);
    \foreach \x/\l in {.8/0.8,.9/0.9,1/1,1.1/1.1} \draw (\x,1.6) -- ++(0,-2pt) node[below] {$\l$};
    \foreach \y/\l in {1.6/1.6,1.8/1.8,2/2,2.2/2.2} \draw (.8,\y) -- ++(-2pt,0) node[left] {$\l$};
    \fill (.9,2.2) circle[radius=1.7pt] node[left] {Fig.~\ref{fig:projection}(a)};
    \fill (.95,1.84) circle[radius=1.7pt];
    \draw[thin] (.95,1.84) -- (.9,2.0) node[above,inner sep=1pt] {Fig.~\ref{fig:projection}(b)};
    \draw[thin] (1.005,1.96) -- (.985,2.2) node[above,align=center,inner sep=2pt] {wedge and\\two walls};
    \node[rotate=43] at (1.095,2.24) {$t=2z$};
    \draw[thin] (1.0541,2.03) -- (1.1,2.03) node[right,inner sep=1pt] {$p=\frac29$};
    \node at (.975,1.4853) {$z$};
    \end{scope}
    \node at (.175,-.1782) {(b)};
  \end{scope}
\end{tikzpicture}
\caption{The cases of the proof in the plane of the parameters $(z,t)$, for
$r_3^2=1.1$. (b)~enlarges the rectangle in~(a). Hatched: $w_B$ is elliptic, $f<0$; on the boundary $\chi=1$. Below the dashed
curve \eqref{adm} fails, so some lattice word is elliptic. Between this curve and the line $t=2z$ the shadow meets
the axis of~$D$. There we use the wedge and two walls if $p\le2/9$ (orange) and
a single ball if $p>2/9$ (green). In the orange region the walls are used only after passing to the shortest side (Lemma~\ref{lem:side}). For that side either $t\ge2z$ or $6e<p$ by Lemma~\ref{lem:short}, so for $r_3^2=1.1$ these configurations are first moved to a side with smaller~$r_3$. To the left of the line $z=1/\sqrt2$ and below $t=2z$, the condition \eqref{hyp} fails.}
\label{fig:cases}
\end{figure}

For $m_3>0$ we shall pass between the triangle data, the normalised
coordinates of Section~\ref{ss:scale} and the eigenvalues of $g$.
The following table collects the relations used most often. In the
last two rows $\nu=\rho e^{i\psi}$ is the eigenvalue chosen below.
\begin{center}
\small
\begin{tabular}{@{}lll@{}}
\toprule
Triangle data & $e=r_3^2-1$ & $p=2\delta,\quad W=16q^2$\\
Normalised coordinates & $z^2=\delta/e$ & $t=2q/\sqrt{e(1+e)}$\\
Eigenvalue & $\chi=\cosh(\log\rho)$ & $k=-\cos\psi,\quad S=\sqrt{1-k^2}$\\
Auxiliary parameters & $P=\chi-k,\quad x=P/k$ & $p=kP,\quad W=S^2(P+2k)^2$\\
\bottomrule
\end{tabular}
\end{center}
Under~\eqref{hyp} the position of the shadow determines which trapping
region to use. In the crossing case the choice also depends on $p$, and for $p\le2/9$ we first
pass to the shortest side (Section~\ref{ss:side}).
\begin{center}
\small
\begin{tabular}{@{}lll@{}}
\toprule
Range & Construction & Sections\\
\midrule
$t\ge2z$ & Wedge and one wall & \ref{sec:AB}--\ref{ss:separated}\\
$t<2z$, $e\le p\le2/9$ & Wedge and two walls, shortest side & \ref{ss:side}--\ref{sec:C}, esp.~\ref{ss:crossing}\\
$t<2z$, $e\le p$, $p>2/9$ & Single ball & \ref{sec:tube}\\
\bottomrule
\end{tabular}
\end{center}
The wedge arguments first treat $\chi>1$. Section~\ref{ss:positive}
passes to the limit for $\chi=1$ in those two cases,
Section~\ref{ss:proofzero} treats $m_3=0$ separately, and
Section~\ref{ss:general} reduces the remaining sides to the shortest one.
Figure~\ref{fig:cases} shows these ranges for one value of~$m_3$.

\subsection{The eigenvalue as a parameter}
In this and the next two sections we assume that $g$ has the eigenvalues $\nu,1/\bar\nu,\bar\nu/\nu$ with $|\nu|\ge1$, that is, $f\ge0$. Write $\nu=\rho e^{i\psi}$ and
\[
\chi=\cosh\log\rho\ge1,\quad\varsigma=\sinh\log\rho,\quad k=-\cos\psi,\quad S=\sqrt{1-k^2},\quad P=\chi-k .
\]
The trace of $g$ is $2\chi e^{i\psi}+e^{-2i\psi}$, and by Lemma~\ref{lem:trace} it equals
$-1-\hat\tau^2-i\hat v$. The real part gives $\hat\tau^2=2k(\chi-k)$, so $k>0$; the imaginary part gives $\hat v=-2\sin\psi\,(\chi+k)$, and we have $\sin\psi=-S$, because $\hat v\ge0$. As $\hat\tau^2=4ez^2$ and
$\hat v^2=16e(1+e)t^2$,
\begin{equation}\label{par}
2ez^2=kP=:p,\qquad 4e(1+e)\,t^2=S^2(P+2k)^2=:W .
\end{equation}
So $p=\hat\tau^2/2=2\delta$ and $W=\hat v^2/4=16q^2$, and $(e,k,\chi)$ are parameters for the pairs $(D,I_3)$ with $f\ge0$. In these parameters
\begin{equation}\label{cases}
t\ge2z\iff W\ge8(1+e)p,\qquad z\ge1/\sqrt2\iff e\le p ,
\end{equation}
and, multiplying by $4e(1+e)$, one sees that the condition~\eqref{adm} becomes
\begin{equation}\label{admp}
W\ \ge\ 8(1+e)p-(p+2e)^2 .
\end{equation}
Moreover we put $x=P/k$, so that $p=k^2x$ and $W=S^2k^2(x+2)^2$.

\begin{lemma}\label{lem:x}
\begin{enumerate}[label=\textup{(\roman*)}]
\item If $t\ge2z$, then $k<1$, $x\ge2(1+k)/(1-k)$ and $x\ge1+\sqrt5$.
\item If $e\le p$, $k<1$ and~\eqref{admp} holds, then $x\ge3$.
\end{enumerate}
\end{lemma}

\begin{proof}
The condition $\chi\ge1$ means $x\ge(1-k)/k$.

(i) By~\eqref{cases}, $S^2(x+2)^2\ge8(1+e)x\ge8x$, so $k<1$. The roots of $S^2(x+2)^2-8x$ are
$2(1-k)/(1+k)$ and $2(1+k)/(1-k)$. If $x\le2(1-k)/(1+k)$, then $1/k\le2/(1+k)$, that is, $k\ge1$, which is excluded. So $x\ge2(1+k)/(1-k)$. This bound
increases in $k$, whereas $(1-k)/k$ decreases, and both are equal to $1+\sqrt5$ at $k=\sqrt5-2$.

(ii) Write $e=\eps p$ with $0\le\eps\le1$. As $(p+2e)^2-8ep=p^2(1-2\eps)^2\le p^2$, \eqref{admp} gives $W+p^2\ge8p$. Dividing by $k^2$, we get
$S^2(x+2)^2+k^2x^2\ge8x$, that is,
\[
x^2-4(1+k^2)x+4(1-k^2)\ge0 .
\]
The roots are $x_{1,2}=2(1+k^2)\mp2k\sqrt{3+k^2}$, and $x_1=2(1-k^2)/(1+k^2+k\sqrt{3+k^2})$. If $x\le x_1$, then $(1-k)/k\le x_1$, which means
$k^2+2k-1\ge k\sqrt{3+k^2}$. Squaring gives
$(4k-1)(k^2-1)\ge0$, so $k\le1/4$; but then the left side is negative, a contradiction. So $x\ge x_2$. If $k\le1/4$, then $x\ge(1-k)/k\ge3$. If $k\ge1/4$, then $x\ge x_2\ge3$, because $x_2$ increases
with $k$ and equals $3$ at $k=1/4$.
\end{proof}

If $k<1$, then $S>0$ and $t>0$ by~\eqref{par}, so $a\ne0$.

\subsection{The bisector form}
Put
\[
\cG=\frac{(\nu+\ell)(\bar\nu+1/\ell)}{|1+\nu|^2},\qquad g_*^2=P^2-4ekP+4e(e+S^2),\quad g_*\ge0 .
\]

\begin{lemma}\label{lem:ids}
We have $|1+\nu|^2=2\rho P$, $\ |\nu+\ell|^2\,|\nu+1/\ell|^2=4\rho^2g_*^2$, and
\begin{gather}
\cG=1+\frac{2s(-sk+icS)}P,\qquad P^2|\cG|^2=g_*^2,\label{G}\\
2ec\,a=P\,\bar{\cG}\,(-ck+isS),\qquad 2ec\,|a|=g_*\sqrt{e+k^2}.\label{aform}
\end{gather}
\end{lemma}

\begin{proof}
First, $|1+\nu|^2=1+\rho^2-2\rho k=2\rho(\chi-k)$. Next, $\ell+\ell^{-1}=2h$ and $\ell-\ell^{-1}=4sc$, so
\[
(\nu+\ell)(\bar\nu+1/\ell)=\rho^2+1+\nu/\ell+\bar\nu\ell=2\rho\,(\chi-hk+2iscS)=2\rho\,(P-2ek+2iscS),
\]
which gives the formula for $\cG$. Then
$P^2|\cG|^2=(P-2ek)^2+4e(1+e)S^2=g_*^2$, using $k^2+S^2=1$, and
$|\nu+\ell|^2|\nu+1/\ell|^2=|\cG|^2|1+\nu|^4=4\rho^2g_*^2$. Finally
\[
(P-2ek-2iscS)(-ck+isS)=c(2e-kP)+isS(P+2k)=2ec(1-z^2)+2ec\,it
\]
by~\eqref{par}, and $|-ck+isS|^2=c^2k^2+eS^2=e+k^2$.
\end{proof}

The form $N$ has rank two. We now find its kernel, which determines~$N$.

\begin{lemma}[the polar vector of the axis of $w_B$]\label{lem:polar}
Let $\rho>1$ and $a\ne0$, and put $\beta_0=-ck+isS$, so that $|\beta_0|^2=e+k^2$. The vector
\[
E=(E_1,E_2,E_3)=\Bigl(\frac a{\ell^{1/2}\beta_0},\ -\frac{\sqrt2z}k,\ \frac{\ell^{1/2}}{\bar\beta_0}\Bigr)
\]
is an eigenvector of $g$ for the eigenvalue $\mu=\bar\nu/\nu$ of modulus one. It is orthogonal to $v_+$ and $v_-$, so it is a polar vector of the complex geodesic that contains the axis of $w_B$.
\end{lemma}

\begin{proof}
As for~\eqref{vpm}, an eigenvector for $\mu$ is $(1+\mu g_D^{-1})^{-1}c_3$, provided that $1+\mu g_D^{-1}$ is invertible. Here $\mu=e^{-2i\psi}$, $\cos\psi=-k$ and $\sin\psi=-S$. Therefore
\begin{align*}
1+\mu&=2e^{-i\psi}\cos\psi=-2ke^{-i\psi},\\
1+\mu\ell^{\pm1}&=e^{-i\psi}\ell^{\pm1/2}\bigl(\ell^{\mp1/2}e^{i\psi}+\ell^{\pm1/2}e^{-i\psi}\bigr)
=2e^{-i\psi}\ell^{\pm1/2}(-ck\pm isS),
\end{align*}
and these numbers are not zero because $k>0$. So the eigenvector is $\frac12e^{i\psi}E$. Eigenvectors for $\mu$ are orthogonal to those for $\nu$ and $1/\bar\nu$, because $|\mu\bar\nu|\ne1$ and $|\mu/\nu|\ne1$.
\end{proof}

\begin{lemma}\label{lem:N}
Let $\rho>1$ and $a\ne0$. For a suitable constant $\kappa_0>0$ in~\eqref{Ndef},
\begin{align}
N(u)&=-2c\Bigl(\ell|u_1|^2-\frac{|a|^2|u_3|^2}\ell\Bigr)-2\sqrt2z\Re\bigl[(\ell^{1/2}\cG u_1-\ell^{-1/2}\bar a\bar{\cG}u_3)\bar u_2\bigr],\label{N}\\
N(g_Du)&=-2c\Bigl(\frac{|u_1|^2}\ell-\ell|a|^2|u_3|^2\Bigr)-2\sqrt2z\Re\bigl[(\ell^{-1/2}\cG u_1-\ell^{1/2}\bar a\bar{\cG}u_3)\bar u_2\bigr].\label{ND}
\end{align}
\end{lemma}

\begin{proof}
\emph{The symmetry.} We use $N\circ\iota'=-N$ from~\eqref{Niota}. The map $\iota'$ preserves $|u_2|^2$ and $u_1\bar u_3$, and it replaces $|u_1|^2$ by $\ell^{-2}|a|^2|u_3|^2$. So $N$ contains no terms with $|u_2|^2$ and $u_1\bar u_3$, and there are $\alpha_1\in\R$ and $\beta_1\in\C$ with
\[
N(u)=\alpha_1\Bigl(\ell|u_1|^2-\frac{|a|^2|u_3|^2}\ell\Bigr)+2\Re\bigl[(\beta_1u_1-\ell^{-1}\bar a\bar\beta_1u_3)\bar u_2\bigr].
\]

\emph{The kernel.} By Lemma~\ref{lem:polar} the vector $E$ is in the kernel of $N$. The equation $N(E,e_1)=0$ for the sesquilinear form of $N$ is
\[
\alpha_1\ell E_1+\bar\beta_1E_2=0 .
\]
So $N$ is determined up to a real factor. We have
\[
\bar\beta_1=-\alpha_1\ell\,\frac{E_1}{E_2}=\alpha_1\,\frac{\ell^{1/2}ka}{\sqrt2z\,\beta_0}
=\alpha_1\,\frac{\sqrt2z\,\ell^{1/2}}{2c}\cdot\frac{2ec\,a}{P\beta_0}=\alpha_1\,\frac{\sqrt2z\,\ell^{1/2}}{2c}\,\bar{\cG},
\]
where we used $2ez^2=kP$ and~\eqref{aform}. For $\alpha_1=-2c$ this gives~\eqref{N}.

\emph{The sign.} The coefficient of $|u_1|^2$ in $N$ is $\kappa_0(|v_{-,3}|^2-|v_{+,3}|^2)$, and by~\eqref{vpm} this is negative, because $|\nu+1/\ell|^2-|1+\nu/\ell|^2=(\rho^2-1)(1-\ell^{-2})>0$. So $\alpha_1<0$, and we can choose $\kappa_0>0$ such that $\alpha_1=-2c$. Finally, \eqref{ND} follows by substitution.
\end{proof}

The formula~\eqref{N} makes sense for $\rho=1$ too. So the bisector and the wedge have limits when
$w_B$ becomes parabolic, although the two fixed points come together. This is the reason why the estimates
below do not degenerate there.

\subsection{The shortest side}\label{ss:side}
As in the introduction, the \emph{value} of a pair of mirrors with normalised polar vectors $c,c'$ is $|\langle c,c'\rangle|^2$. For $\sigma\in\Sig$ let
\[
R(\sigma)=\frac{|a+\sigma^2|^2}{4\sigma^2}
\]
be the value of $C_\sigma$ and $C_3$. So $w_\sigma$ is elliptic if and only if $R(\sigma)<1$. We compare these numbers with $r_3^2=1+e$, the value of two neighbours in the lattice.

\begin{lemma}[Change of side]\label{lem:side}
Let $m_3>0$ and $r_3^2\le1+2\delta$, and suppose that no lattice word is elliptic and that $R(\sigma)<r_3^2$ for some $\sigma\in\Sig$. Then $R$ attains its minimum $\mathsf A$ at some $\sigma_0\in\Sig$. Let $\sigma_1\in\Sig$ be a neighbour of~$\sigma_0$. The triple $(I(\sigma_0),I_3,I(\sigma_1))$ is obtained from $(I_1,I_2,I_3)$ by moves and a permutation. Its third side has the value $\mathsf A$, with $1\le\mathsf A<r_3^2$, and all its lattice words have values at least~$\mathsf A$.
\end{lemma}

\begin{proof}
If $a=0$, then $R(\sigma)=\sigma^2/4$, and there are elliptic lattice words. So $a\ne0$, and $R(\sigma)\to\infty$ for $\sigma\to0$ and for $\sigma\to\infty$. Hence the minimum exists.

Let $\sigma_{-1}$ be the other neighbour of $\sigma_0$, and put $\mathsf B=R(\sigma_1)$, $\mathsf B'=R(\sigma_{-1})$ and $\mathsf C=r_3^2$. The triples $(I(\sigma_0),I(\sigma_{\pm1}),I_3)$ are obtained from $(I_1,I_2,I_3)$ by moves that conjugate the first two generators by each other. The third side of the new triple is the pair of $C_{\sigma_0}$ and $C_3$, with the value~$\mathsf A$. Its lattice words are the products of $I(\sigma_1)$ with the reflections in $\langle I(\sigma_0),I_3\rangle$. For $I(\sigma_0)$ and $I_3$ these products have the values $\mathsf C$ and $\mathsf B$. For $I(\sigma_0)I_3I(\sigma_0)$ the value is that of $I_3$ and $I(\sigma_0)I(\sigma_1)I(\sigma_0)=I(\sigma_{-1})$, that is,~$\mathsf B'$. So the values of the new lattice words form a sequence $(X_j)_{j\in\Z}$ with
\[
X_{-1}=\mathsf B',\qquad X_0=\mathsf C,\qquad X_1=\mathsf B,
\]
and, by~\eqref{vieta} for the triples that consist of two neighbours in the new lattice and $I(\sigma_1)$,
\begin{equation}\label{Xrec}
X_{j+1}+X_{j-1}=1+2\delta+(2\mathsf A-1)(2X_j-1).
\end{equation}
As $\mathsf A,\mathsf B\ge1$ and $\mathsf C\le1+2\delta$, the case $j=1$ gives
\[
X_2-X_1=(1+2\delta-\mathsf C)+(2\mathsf A-1)(2\mathsf B-1)-\mathsf B\ \ge\ (2\mathsf B-1)-\mathsf B=\mathsf B-1\ \ge\ 0 .
\]
If $j\ge2$ and $X_j\ge X_{j-1}$, $X_j\ge1$, then
\[
X_{j+1}-X_j=(X_j-X_{j-1})+1+2\delta+(2\mathsf A-1)(2X_j-1)-2X_j\ \ge\ (X_j-X_{j-1})+2\delta>0 .
\]
By induction $X_j\ge\mathsf B\ge\mathsf A$ for all $j\ge1$. In the same way $X_j\ge\mathsf B'\ge\mathsf A$ for all $j\le-1$. Finally $X_0=\mathsf C>\mathsf A$.
\end{proof}

By Lemma~\ref{lem:move} the new triple generates the same group, and it has the same $\delta$ and $q$ and, up to conjugation and inversion, the same~$w_B$. After relabelling, one change of side therefore leads to a triple with $r_3^2\le1+2\delta$ and
\begin{equation}\label{shortest}
R(\sigma)\ \ge\ r_3^2\qquad\text{for all }\sigma\in\Sig .
\end{equation}

\begin{lemma}[The shortest side is separated or short]\label{lem:short}
Let $m_3>0$.
\begin{enumerate}[label=\textup{(\roman*)}]
\item If~\eqref{shortest} holds, then
\begin{equation}\label{admshort}
W\ \ge\ 8(1+e)p+16e^2(1+e)-(p-2e)^2 .
\end{equation}
\item If~\eqref{admshort} holds, then~\eqref{admp} holds. If moreover $t<2z$, then $6e<p$, that is, $r_3^2-1<\delta/3$.
\end{enumerate}
\end{lemma}

\begin{proof}
(i) With $X=\sigma^2$ the condition $R(\sigma)\ge1+e$ says $|a+X|^2\ge4(1+e)X$. As $\Re a=1-z^2$, this is
\[
X^2-2(1+z^2+2e)X+|a|^2\ \ge\ 0 .
\]
As in the proof of Lemma~\ref{lem:side}, $a\ne0$. If the polynomial has two different real roots, they are positive, and no $\sigma^2$ lies strictly between them. Consecutive $\sigma^2$ have the ratio $\ell$, so the quotient of the roots is at most~$\ell$, and
\[
\frac{4(1+z^2+2e)^2}{|a|^2}=\frac{(\text{sum of the roots})^2}{\text{product of the roots}}\ \le\ \ell+\ell^{-1}+2=4c^2 .
\]
Otherwise $(1+z^2+2e)^2\le|a|^2\le c^2|a|^2$. So in both cases
\[
(1+z^2+2e)^2\ \le\ (1+e)\bigl((1-z^2)^2+t^2\bigr).
\]
We multiply by $4e^2$ and insert $2ez^2=p$ and $4e(1+e)t^2=W$ from~\eqref{par}:
\[
(p+2e+4e^2)^2\ \le\ (1+e)(p-2e)^2+eW .
\]
Since $(p+2e)^2-(p-2e)^2=8ep$, this means
\[
eW\ \ge\ 8ep+8e^2(p+2e)+16e^4-e(p-2e)^2 ,
\]
and division by $e$ gives~\eqref{admshort}.

(ii) As $(p+2e)^2=(p-2e)^2+8ep\ge(p-2e)^2$, \eqref{admshort} implies~\eqref{admp}. If $t<2z$, then $W<8(1+e)p$ by~\eqref{cases}. So $16e^2(1+e)<(p-2e)^2$, and hence $4e<|p-2e|$. If $p\le2e$, this would give $4e<2e-p$, which is impossible. So $4e<p-2e$. Finally $e=r_3^2-1$ and $p=2\delta$.
\end{proof}

\emph{Geometric meaning.} The roots in the proof of~(i) bound the interval of those points $-X$ of the axis of $D$ for which the complex geodesic orthogonal to $L_0$ at $-X$ meets $C_3$ or has a distance less than $m_3$ from it. This interval contains the intersection of the shadow with the axis. By~\eqref{shortest} it contains no point $-\sigma^2$, so it fits between two neighbours of the lattice. If the shadow meets the axis, there is room for this only if $m_3$ is small.

\section{Monotonicity and containment in the wedge}\label{sec:AB}

\begin{prop}\label{prop:A}
Let $\rho>1$ and $a\ne0$. Condition \textup{(A)} holds if $k<1$ and $x\ge2$.
\end{prop}

\begin{proof}
By~\eqref{N} and~\eqref{ND}, and since $\ell-\ell^{-1}=4sc$ and $\ell^{1/2}-\ell^{-1/2}=2s$,
\[
N(g_Du)-N(u)=4s\Bigl[2c^2\bigl(|u_1|^2+|a|^2|u_3|^2\bigr)+\sqrt2z\Re\bigl((\cG u_1+\bar a\bar{\cG}u_3)\bar u_2\bigr)\Bigr].
\]
On null vectors $|u_2|^2=-2\Re(u_1\bar u_3)\le2|u_1u_3|$. With $X_1=|u_1|$ and
$X_3=|a||u_3|$ the bracket is at least
\[
2c^2(X_1^2+X_3^2)-2z|\cG||a|^{-1/2}(X_1+X_3)\sqrt{X_1X_3},
\]
and $(X_1+X_3)\sqrt{X_1X_3}\le X_1^2+X_3^2$. A non-zero null vector has $(u_1,u_3)\ne(0,0)$. So (A) holds if $z^2|\cG|^2<c^4|a|$. By Lemma~\ref{lem:ids} and~\eqref{par} the squares of the two sides are
\[
\frac{k^2g_*^4}{4e^2P^2}\quad\text{and}\quad\frac{c^8g_*^2(e+k^2)}{4e^2c^2},
\]
and $g_*>0$ since $a\ne0$. So it suffices that $k^2g_*^2<c^6(e+k^2)P^2$. As $c^6=(1+e)^3\ge1+3e$,
\begin{align*}
c^6(e+k^2)P^2-k^2g_*^2&\ge e\bigl[P^2(1+3e+3k^2)+4k^3P-4k^2(e+S^2)\bigr]\\
&\ge4k^2e\bigl[1+3e+3k^2+2k^2-e-1+k^2\bigr]=8k^2e\,(e+3k^2)>0 ,
\end{align*}
where we used $P=kx\ge2k$.
\end{proof}

\begin{prop}\label{prop:B}
Let $\rho>1$ and $a\ne0$, and let $d_\perp$ be the distance between the orthogonal projections to $C_3$ of the two fixed points of $w_B$. Then
\begin{equation}\label{dperp}
\sinh^2\frac{d_\perp}2=\sinh^2(\log\rho)\cdot\frac{8k\,(e+k^2)}{P\,g_*^2} ,
\end{equation}
and condition \textup{(B)} holds if and only if $d_\perp$ is less than the translation length $2\log\rho$ of $w_B$, that is, if and only if
\begin{equation}\label{Bcrit}
P\,g_*^2>8k\,(e+k^2) .
\end{equation}
This is satisfied if $t\ge2z$. It is also satisfied if $e\le p\le2/9$, $k<1$ and~\eqref{admp} holds.
\end{prop}

\begin{proof}
\emph{The meaning of} (B). Let $w_+=v_+$ and $w_-=\bar\nu v_-$ be the eigenvectors with $\langle w_\pm,c_3\rangle=1$. As $\langle c_3,c_3\rangle=2$, the vectors $p_\pm=w_\pm-\frac12c_3$ are orthogonal to $c_3$, with $\langle p_\pm,p_\pm\rangle=-\frac12$. They represent the projections of the two fixed points to $C_3$. For $y\in c_3^\perp$ we have $|\langle y,v_+\rangle|=|\langle y,p_+\rangle|$ and $|\langle y,v_-\rangle|=\rho^{-1}|\langle y,p_-\rangle|$, so
\[
N(y)<0\iff|\langle y,p_-\rangle|<\rho\,|\langle y,p_+\rangle| .
\]
If $y\in c_3^\perp$ is negative, then $|\langle y,p_-\rangle|/|\langle y,p_+\rangle|$ is the quotient of $\cosh\frac12d(y,p_-)$ and $\cosh\frac12d(y,p_+)$, which is at most $e^{d_\perp/2}$ by the triangle inequality. On the closure of $C_3$ the maximum of the quotient is $e^{d_\perp/2}$. It is attained at an ideal point, the end point of the geodesic ray from $p_-$ through $p_+$ (at every point if $d_\perp=0$). Hence $N<0$ on all $y\in c_3^\perp\setminus\{0\}$ with $J(y)\le0$ if and only if this holds for the null vectors $y\in c_3^\perp$, and if and only if $d_\perp<2\log\rho$.

If (B) holds and $y\in c_3^\perp$ is a non-zero null vector, then $I_3y=-y$, and (B) says $2N(y)<0$. So $d_\perp<2\log\rho$. Conversely, let $d_\perp<2\log\rho$, let $u$ be a non-zero null vector, and write $u=\frac m2c_3+y$ with $m\in\C$ and $y\in c_3^\perp$. Then $J(y)=-\frac12|m|^2\le0$, and $y\ne0$. As $I_3u=\frac m2c_3-y$, the parallelogram law gives
\[
N(u)+N(I_3u)=\tfrac12|m|^2N(c_3)+2N(y)<0,
\]
because $N(c_3)=\kappa_0(\rho^{-2}-1)<0$. This is (B).

\emph{The distance.} Let $\mu=\bar\nu/\nu$, let $w_\mu=(1+\mu g_D^{-1})^{-1}c_3$ be the eigenvector for $\mu$ with $\langle w_\mu,c_3\rangle=1$ (see the proof of Lemma~\ref{lem:polar}), and put $\mathsf q=\langle w_+,w_-\rangle$ and $\mathsf n=\langle w_\mu,w_\mu\rangle>0$. As $w_\mu\perp w_\pm$ and $w_\pm$ are null,
\[
c_3=\frac1{\mathsf q}\,w_++\frac1{\bar{\mathsf q}}\,w_-+\frac1{\mathsf n}\,w_\mu,\qquad
2=\langle c_3,c_3\rangle=2\Re\frac1{\mathsf q}+\frac1{\mathsf n} .
\]
Since $\cosh\frac{d_\perp}2=2|\langle p_+,p_-\rangle|=2|\mathsf q-\frac12|$, we get
\[
\sinh^2\frac{d_\perp}2=4|\mathsf q|^2\Bigl(1-\Re\frac1{\mathsf q}\Bigr)=\frac{2|\mathsf q|^2}{\mathsf n} .
\]
To compute $\mathsf q$ and $\mathsf n$ let $\Pi_0(x)=\det(x+g_D)$ and $\mathcal F(x)=\langle(1+xg_D^{-1})^{-1}c_3,c_3\rangle$. As $g=-g_D+\langle\cdot,c_3\rangle g_Dc_3$, the formula for the determinant of a rank one perturbation gives
\[
\det(x-g)=\Pi_0(x)\bigl(1-\mathcal F(x)\bigr).
\]
Let $x_0$ be an eigenvalue of $g$, and $x_1,x_2$ the other two. Differentiation at $x_0$ gives $-\Pi_0(x_0)\mathcal F'(x_0)=(x_0-x_1)(x_0-x_2)$. As $g_D$ is the adjoint of $g_D^{-1}$, the product of the eigenvectors $(1+xg_D^{-1})^{-1}c_3$ for $x=x_0$ and $x=1/\bar x_0$ is
\[
x_0\langle(1+x_0g_D^{-1})^{-2}g_D^{-1}c_3,c_3\rangle=-x_0\mathcal F'(x_0).
\]
For $x_0=\nu$ and $x_0=\mu$ we obtain
\[
\mathsf q=\frac{\nu(\nu-\bar\nu^{-1})(\nu-\mu)}{\Pi_0(\nu)},\qquad
\mathsf n=\frac{\mu(\mu-\nu)(\mu-\bar\nu^{-1})}{\Pi_0(\mu)} .
\]
Here $|\nu-\bar\nu^{-1}|=2\sinh\log\rho$ and $|\mu-\bar\nu^{-1}|=\rho^{-1}|\mu-\nu|$, so the factor $|\nu-\mu|^2$ cancels, and
\[
\sinh^2\frac{d_\perp}2=8\rho^3\sinh^2(\log\rho)\,\frac{|\Pi_0(\mu)|}{|\Pi_0(\nu)|^2} .
\]
Finally $\Pi_0(\mu)=(1+\mu)(1+\mu\ell)(1+\mu\ell^{-1})$ has modulus $8k|\beta_0|^2=8k(e+k^2)$ by the proof of Lemma~\ref{lem:polar}, and $|\Pi_0(\nu)|^2=|1+\nu|^2|\nu+\ell|^2|\nu+1/\ell|^2=8\rho^3Pg_*^2$ by Lemma~\ref{lem:ids}. This proves~\eqref{dperp}, and~\eqref{Bcrit} follows.

\emph{The separated case.} We have
\[
Pg_*^2-8k(e+k^2)=P^3-8k^3-4ekP^2+4e\bigl(P(e+S^2)-2k\bigr).
\]
From $8(1+e)kP\le S^2(P+2k)^2$ and $S^2\le1$ we get $4ekP^2\le\frac12P(P+2k)^2-4kP^2$. So the first three terms are at least
\[
\tfrac12P^3+2kP^2-2k^2P-8k^3=\tfrac12k^3(x-2)(x+2)(x+4)>0,
\]
as $x>2$. By Lemma~\ref{lem:x}(i), $PS^2=kx(1-k^2)\ge2k(1+k)^2>2k$. So the last term is not negative.

\emph{The crossing case.} We have $g_*^2=(P+2k)^2-4c^2(p+k^2-e)$ and $(P+2k)^2=W+k^2(P+2k)^2$. With~\eqref{admp},
\[
g_*^2\ge8c^2p-(p+2e)^2+k^2(P^2+4p+4k^2)-4c^2(p+k^2-e)=4p(1+k^2)+4S^2(e-k^2),
\]
where we used $k^2P^2=p^2$ and $c^2=1+e$. Hence
\[
\frac{Pg_*^2-8k(e+k^2)}{4k}\ \ge\ e\,(S^2x-2)+k^2\bigl(x^2(1+k^2)-S^2x-2\bigr).
\]
By Lemma~\ref{lem:x}(ii), $x\ge3$, so, as $p\le2/9$, $k^2=p/x\le2/27$, $S^2x\ge\frac{25}9>2$ and $x^2-x-2\ge4$. So the right side is positive.
\end{proof}

\section{Containment behind the wall}\label{sec:C}
To prove (C) we must exclude a boundary point on the wrong side of
a wall whose $I_3$-image lies outside the open wedge. We express these
two conditions as inequalities for Hermitian forms on null vectors.
A positive definite linear combination, with a multiple of the ambient
form $J$ added, will rule out a common solution.

There are two multipliers to choose. We choose $d_0$ to balance the two
factors in the determinant test. This leaves a single parameter $y$,
which determines $\omega_0$. Before estimating the determinant we
factor out $\sinh^2(\log\rho)$, which tends to zero as $\rho\to1$.
The choice $y=2/5$ then works in the separated case, and $y=2/3$ in
the part of the crossing case treated here, provided that $r_3$ belongs
to the shortest side.

\subsection{The walls as Hermitian forms}
For $b\in\R$ let
\begin{equation}\label{Psib}
\Psi_b(u)=-2t\,T(u)-b^2\Bigl(\frac{|u_1|^2}{|a|^2}+|u_3|^2\Bigr)+b\,(1+z^2)\Bigl(\frac{|u_1|^2}{|a|^2}-|u_3|^2\Bigr).
\end{equation}

\begin{lemma}\label{lem:Psi}
\begin{enumerate}[label=\textup{(\roman*)}]
\item If $t>0$, then $\{\Psi_0<0\}=\{T>0\}$.
\item Let $0<t<2z$ and $b=\pm\sqrt{4z^2-t^2}$. Then $\{\Psi_b<0\}=\Pi^{-1}(P_\pm)$, with $P_\pm$ as in Lemma~\ref{lem:K}.
\item $\Psi_0\circ\iota=\Psi_0$, and $\Psi_b\circ\iota=\Psi_{-b}$ for $b$ as in \textup{(ii)}.
\end{enumerate}
\end{lemma}

\begin{proof}
(i) is clear. For (ii), put $x_*=1+z^2+b$, so that $x_*=x_\pm$, and use $|a|^2=(1+z^2)^2-b^2=x_*(1+z^2-b)$. With $w=u_1/u_3$,
\[
\Psi_b(u)=\frac b{x_*}\,|u_3|^2\Bigl(|w|^2-\frac{2tx_*}b\Im w-x_*^2\Bigr).
\]
The zero set is a geodesic of $L_0$, on the circle with centre $itx_*/b$, and passes through $-x_*$. The points $itx_*/b$, $-x_*$ and $w_0$ are on a line, because
$w_0+x_*=b+it$. So the geodesic is tangent at $-x_*$ to the boundary circle of $\cS$. Finally $\Psi_b$ is negative at $w=w_0$: the bracket is $|w_0|^2-2t^2x_*/b-x_*^2$, and inserting $|w_0|^2=(1+z^2)^2+t^2$, $t^2=4z^2-b^2$ gives
$\Psi_b=|u_3|^2\bigl(-8z^2+4z^2b/x_*\bigr)<0$, since $b<x_*$. (iii) follows from $T\circ\iota=T$ and $|(\iota u)_1|=|a||u_3|$, $|(\iota u)_3|=|u_1|/|a|$.
\end{proof}

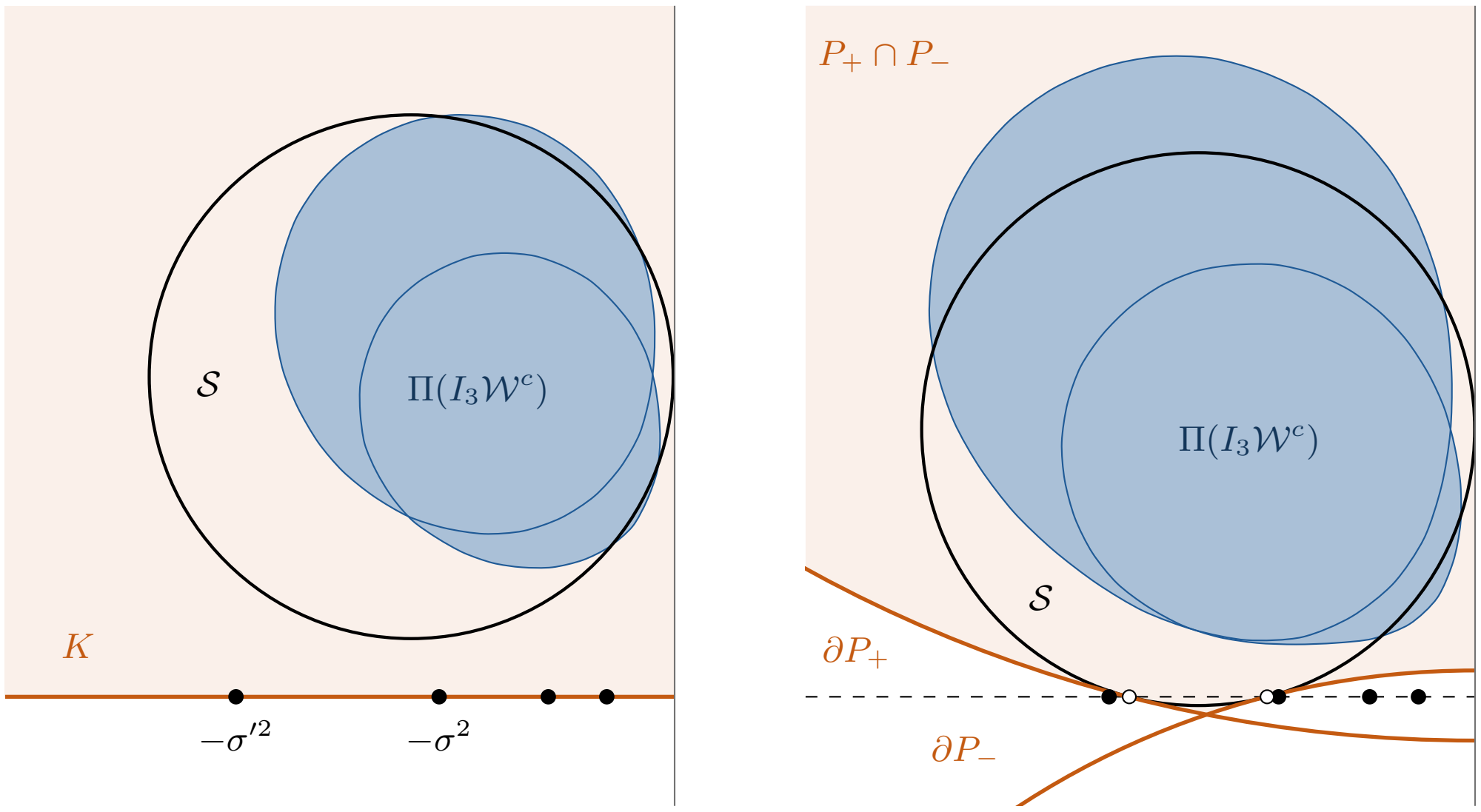
\begin{figure}[htbp]
\centering
\begin{tikzpicture}[scale=1.3,figtext]
  \begin{scope}
    \begin{scope}
      \clip (-4.6,-.75) rectangle (0,4.75);
      \fill[figorange!9] (-4.6,0) rectangle (0,4.75);
      \fill[figblue!38] plot[smooth cycle] coordinates {
      (-1.31,1.12) (-1.04,1.14) (-0.78,1.23) (-0.55,1.38) (-0.37,1.58) (-0.24,1.81)
      (-0.17,2.07) (-0.14,2.34) (-0.14,2.61) (-0.18,2.88) (-0.26,3.14) (-0.38,3.38)
      (-0.54,3.60) (-0.75,3.78) (-0.98,3.91) (-1.24,3.98) (-1.51,4.00) (-1.78,3.96)
      (-2.03,3.86) (-2.26,3.71) (-2.45,3.52) (-2.60,3.29) (-2.69,3.04) (-2.74,2.78)
      (-2.74,2.50) (-2.69,2.24) (-2.59,1.99) (-2.45,1.75) (-2.28,1.55) (-2.07,1.38)
      (-1.83,1.24) (-1.58,1.16)};
      \fill[figblue!38] plot[smooth cycle] coordinates {
      (-1.05,0.89) (-1.25,0.92) (-1.45,0.99) (-1.63,1.09) (-1.80,1.21) (-1.94,1.37)
      (-2.05,1.55) (-2.13,1.74) (-2.16,1.95) (-2.16,2.15) (-2.11,2.36) (-2.03,2.55)
      (-1.91,2.72) (-1.75,2.86) (-1.57,2.96) (-1.38,3.03) (-1.17,3.05) (-0.96,3.03)
      (-0.76,2.96) (-0.58,2.86) (-0.43,2.72) (-0.30,2.56) (-0.20,2.37) (-0.14,2.17)
      (-0.11,1.97) (-0.10,1.76) (-0.12,1.55) (-0.19,1.35) (-0.29,1.17) (-0.45,1.03)
      (-0.63,0.94) (-0.84,0.89)};
      \draw[figblue] plot[smooth cycle] coordinates {
      (-1.31,1.12) (-1.04,1.14) (-0.78,1.23) (-0.55,1.38) (-0.37,1.58) (-0.24,1.81)
      (-0.17,2.07) (-0.14,2.34) (-0.14,2.61) (-0.18,2.88) (-0.26,3.14) (-0.38,3.38)
      (-0.54,3.60) (-0.75,3.78) (-0.98,3.91) (-1.24,3.98) (-1.51,4.00) (-1.78,3.96)
      (-2.03,3.86) (-2.26,3.71) (-2.45,3.52) (-2.60,3.29) (-2.69,3.04) (-2.74,2.78)
      (-2.74,2.50) (-2.69,2.24) (-2.59,1.99) (-2.45,1.75) (-2.28,1.55) (-2.07,1.38)
      (-1.83,1.24) (-1.58,1.16)};
      \draw[figblue] plot[smooth cycle] coordinates {
      (-1.05,0.89) (-1.25,0.92) (-1.45,0.99) (-1.63,1.09) (-1.80,1.21) (-1.94,1.37)
      (-2.05,1.55) (-2.13,1.74) (-2.16,1.95) (-2.16,2.15) (-2.11,2.36) (-2.03,2.55)
      (-1.91,2.72) (-1.75,2.86) (-1.57,2.96) (-1.38,3.03) (-1.17,3.05) (-0.96,3.03)
      (-0.76,2.96) (-0.58,2.86) (-0.43,2.72) (-0.30,2.56) (-0.20,2.37) (-0.14,2.17)
      (-0.11,1.97) (-0.10,1.76) (-0.12,1.55) (-0.19,1.35) (-0.29,1.17) (-0.45,1.03)
      (-0.63,0.94) (-0.84,0.89)};
      \draw[line width=.8pt] (-1.81,2.2) circle[radius=1.8];
      \draw[wall] (-4.6,0) -- (0,0);
    \end{scope}
    \draw[black!55] (0,-.75) -- (0,4.75);
    \foreach \s in {.466,.868,1.618,3.014} \fill (-\s,0) circle[radius=1.5pt];
    \node at (-3.2,2.15) {$\cS$};
    \node[figblue!60!black] at (-1.35,2.1) {$\Pi(I_3\cW^c)$};
    \node[figorange] at (-4.1,.35) {$K$};
    \node[anchor=north] at (-3.014,-.06) {$-\sigma'^2$};
    \node[anchor=north] at (-1.618,-.06) {$-\sigma^2$};
    \node[anchor=north] at (-2.3,-.85) {(a) $t\ge2z$};
  \end{scope}
  \begin{scope}[shift={(5.5,0)}]
    \begin{scope}
      \clip (-4.6,-.75) rectangle (0,4.75);
      \begin{scope}
        \clip (0,9.2298) circle[radius=9.5307];
        \fill[figorange!9,even odd rule] (-4.6,-.75) rectangle (0,4.75)
          (0,-5.5498) circle[radius=5.7307];
      \end{scope}
      \fill[figblue!38] plot[smooth cycle] coordinates {
      (-1.57,0.39) (-1.19,0.41) (-0.85,0.55) (-0.56,0.78) (-0.35,1.09) (-0.23,1.45)
      (-0.17,1.82) (-0.16,2.19) (-0.19,2.56) (-0.27,2.93) (-0.40,3.28) (-0.58,3.61)
      (-0.82,3.89) (-1.12,4.13) (-1.45,4.29) (-1.81,4.39) (-2.19,4.40) (-2.55,4.33)
      (-2.90,4.18) (-3.20,3.96) (-3.44,3.68) (-3.62,3.35) (-3.72,2.99) (-3.75,2.62)
      (-3.70,2.25) (-3.58,1.89) (-3.40,1.57) (-3.17,1.27) (-2.90,1.01) (-2.60,0.78)
      (-2.28,0.59) (-1.93,0.46)};
      \fill[figblue!38] plot[smooth cycle] coordinates {
      (-1.23,0.36) (-1.50,0.37) (-1.76,0.41) (-2.01,0.49) (-2.25,0.62) (-2.46,0.78)
      (-2.63,0.99) (-2.75,1.23) (-2.82,1.49) (-2.84,1.75) (-2.80,2.02) (-2.71,2.27)
      (-2.56,2.49) (-2.37,2.68) (-2.15,2.83) (-1.90,2.93) (-1.64,2.97) (-1.37,2.97)
      (-1.11,2.91) (-0.87,2.80) (-0.65,2.64) (-0.47,2.45) (-0.32,2.22) (-0.21,1.98)
      (-0.14,1.72) (-0.10,1.46) (-0.10,1.19) (-0.15,0.93) (-0.26,0.68) (-0.45,0.50)
      (-0.70,0.40) (-0.96,0.37)};
      \draw[figblue] plot[smooth cycle] coordinates {
      (-1.57,0.39) (-1.19,0.41) (-0.85,0.55) (-0.56,0.78) (-0.35,1.09) (-0.23,1.45)
      (-0.17,1.82) (-0.16,2.19) (-0.19,2.56) (-0.27,2.93) (-0.40,3.28) (-0.58,3.61)
      (-0.82,3.89) (-1.12,4.13) (-1.45,4.29) (-1.81,4.39) (-2.19,4.40) (-2.55,4.33)
      (-2.90,4.18) (-3.20,3.96) (-3.44,3.68) (-3.62,3.35) (-3.72,2.99) (-3.75,2.62)
      (-3.70,2.25) (-3.58,1.89) (-3.40,1.57) (-3.17,1.27) (-2.90,1.01) (-2.60,0.78)
      (-2.28,0.59) (-1.93,0.46)};
      \draw[figblue] plot[smooth cycle] coordinates {
      (-1.23,0.36) (-1.50,0.37) (-1.76,0.41) (-2.01,0.49) (-2.25,0.62) (-2.46,0.78)
      (-2.63,0.99) (-2.75,1.23) (-2.82,1.49) (-2.84,1.75) (-2.80,2.02) (-2.71,2.27)
      (-2.56,2.49) (-2.37,2.68) (-2.15,2.83) (-1.90,2.93) (-1.64,2.97) (-1.37,2.97)
      (-1.11,2.91) (-0.87,2.80) (-0.65,2.64) (-0.47,2.45) (-0.32,2.22) (-0.21,1.98)
      (-0.14,1.72) (-0.10,1.46) (-0.10,1.19) (-0.15,0.93) (-0.26,0.68) (-0.45,0.50)
      (-0.70,0.40) (-0.96,0.37)};
      \draw[line width=.8pt] (-1.9025,1.84) circle[radius=1.9];
      \draw[dashed] (-4.6,0) -- (0,0);
      \draw[wall] (0,9.2298) circle[radius=9.5307];
      \draw[wall] (0,-5.5498) circle[radius=5.7307];
    \end{scope}
    \draw[black!55] (0,-.75) -- (0,4.75);
    \foreach \s in {.389,.724,1.350,2.515} \fill (-\s,0) circle[radius=1.5pt];
    \foreach \s in {1.429,2.376} \filldraw[fill=white] (-\s,0) circle[radius=1.3pt];
    \node at (-2.98,.68) {$\cS$};
    \node[figblue!60!black] at (-1.55,1.75) {$\Pi(I_3\cW^c)$};
    \node[figorange] at (-4.25,.3) {$\partial P_+$};
    \node[figorange] at (-3.5,-.38) {$\partial P_-$};
    \node[figorange] at (-4.05,4.4) {$P_+\cap P_-$};
    \node[anchor=north] at (-2.3,-.85) {(b) $t<2z$};
  \end{scope}
\end{tikzpicture}
\caption{Condition \textup{(C)} in the complex axis $L_0$, the half-plane $\Re w<0$. As $K$ is the preimage of a
subset of~$\bar L_0$, \textup{(C)} says that the set $\Pi(I_3\cW^c)$ (blue) lies in this subset (light orange).
The blue set is the union of the projections of $I_3\{N\ge0\}$ and $I_3\{N\circ g_D\le0\}$, which the involution $\iota$ interchanges.
The circle bounds the shadow~$\cS$, and the black points are the centres $-\sigma^2$ of the half-turns $I(\sigma)$, for one possible choice of the lattice; $r_3^2$, $z$ and $t$ determine only the ratio of consecutive~$\sigma^2$.
(a)~The separated case; the wall is the axis of~$D$. Here $r_3^2=1.1$, $z=0.9$, $t=2.2$. (b)~The crossing case;
the two geodesics $\partial P_\pm$ are tangent to $\cS$ at the white points $-x_\pm$. Here $r_3^2=1.1$, $z=0.95$, $t=1.84$. This triple satisfies neither~\eqref{shortest} nor~\eqref{admshort}, so Proposition~\ref{prop:Cr} does not apply to it, but (C) still holds.
The sets are computed numerically, for illustration only.}
\label{fig:projection}
\end{figure}

By Lemmas~\ref{lem:K} and~\ref{lem:Psi} the wall in the separated case is $K=\{\Psi_0<0\}$, and in the crossing case it is
$K=\{\Psi_b<0\}\cap\{\Psi_{-b}<0\}$ with $b=\sqrt{4z^2-t^2}$. Since $\cW^c=\{N\ge0\}\cup\iota\{N\ge0\}$ and
$\iota$ commutes with $I_3$, condition (C) follows from
\begin{equation}\label{C}
N(I_3y)\ge0\ \Longrightarrow\ \Psi_b(y)<0\qquad\text{for all non-zero null vectors }y,
\end{equation}
for $b=0$ in the separated case, and for both $b=\pm\sqrt{4z^2-t^2}$ in the crossing case. As $K$ is the preimage of a subset of $\bar L_0$, condition (C) can be seen in $L_0$ (Figure~\ref{fig:projection}).

\subsection{A scalar criterion}
\begin{lemma}\label{lem:rank}
Let $Q$ be a Hermitian form on $\C^3$ of signature $(2,1)$, and let $Q^{-1}$ be the dual form on functionals; for $v,w\in\C^3$ write $Q^{-1}(v,w)$ for its value on the functionals
$\langle\cdot,v\rangle$ and $\langle\cdot,w\rangle$. Let $\rho>0$. If
\[
1+\rho^2Q^{-1}(v,v)<0\quad\text{and}\quad\bigl(1+\rho^2Q^{-1}(v,v)\bigr)\bigl(1-\rho^{-2}Q^{-1}(w,w)\bigr)+|Q^{-1}(v,w)|^2<0,
\]
then $Q+\rho^2|\langle\cdot,v\rangle|^2-\rho^{-2}|\langle\cdot,w\rangle|^2$ is positive definite.
\end{lemma}

\begin{proof}
The form $Q_1=Q+\rho^2|\langle\cdot,v\rangle|^2$ has at most one negative eigenvalue, and its determinant is $\det Q\,(1+\rho^2Q^{-1}(v,v))>0$. So $Q_1\succ0$. Subtracting
$\rho^{-2}|\langle\cdot,w\rangle|^2$ leaves it positive definite if and only if $\rho^{-2}Q_1^{-1}(w,w)<1$, and
$Q_1^{-1}(w,w)=Q^{-1}(w,w)-\rho^2|Q^{-1}(v,w)|^2/(1+\rho^2Q^{-1}(v,v))$.
\end{proof}

Let $\rho>1$. As $v_\pm$ are eigenvectors of $g=g_DI_3$ for eigenvalues of modulus $\rho^{\pm1}$, $I_3v_\pm$ is a multiple of $g_D^{-1}v_\pm$, with a factor of modulus $\rho^{\pm1}$. So with $u=g_Dy$
\[
N(I_3y)=\kappa_0\bigl(\rho^{-2}|\langle u,v_-\rangle|^2-\rho^2|\langle u,v_+\rangle|^2\bigr).
\]
Put $\tilde\Psi(u)=\Psi_b(g_D^{-1}u)$, let $d_0,\omega_0>0$, and let $Q=d_0(J-\omega_0\tilde\Psi)$. If
\begin{equation}\label{Qpos}
Q+\rho^2|\langle\cdot,v_+\rangle|^2-\rho^{-2}|\langle\cdot,v_-\rangle|^2\succ0 ,
\end{equation}
then for a non-zero null vector $y$ with $N(I_3y)\ge0$ we get $Q(u)>0$, and hence $\Psi_b(y)<0$. So~\eqref{Qpos} implies~\eqref{C}.

\emph{The form $Q$.} From now on let $b=0$, or $b^2=4z^2-t^2$. As $g_D^{-1}=\operatorname{diag}(\ell,1,\ell^{-1})$,
\[
\tilde\Psi(u)=-2tT(u)+A_1|u_1|^2+A_3|u_3|^2,\quad A_1=\frac{\ell^2b(1+z^2-b)}{|a|^2},\quad A_3=-\frac{b(1+z^2+b)}{\ell^2},
\]
and $A_1A_3=-b^2$ in both cases. So $Q/d_0$ is the orthogonal sum of $|u_2|^2$ and a form in $(u_1,u_3)$ with the matrix
\[
\begin{pmatrix}-\omega_0A_1&1-i\omega_0t\\1+i\omega_0t&-\omega_0A_3\end{pmatrix}\qquad(\text{entry }1-i\omega_0t\text{ at }u_1\bar u_3)
\]
of determinant $-\Theta$, where $\Theta=1+\omega_0^2(t^2+b^2)$. Hence $Q$ has signature $(2,1)$, and inverting the matrix one finds
\begin{equation}\label{Qinv}
Q^{-1}(v,w)=\frac{\langle v,w\rangle+\omega_0\tilde\Psi(v,w)+\omega_0^2(t^2+b^2)\,v_2\bar w_2}{d_0\,\Theta},
\end{equation}
where $\tilde\Psi(v,w)=it(v_1\bar w_3-v_3\bar w_1)+A_1v_1\bar w_1+A_3v_3\bar w_3$ is the sesquilinear form of $\tilde\Psi$. As $\langle v_\pm,v_\pm\rangle=0$, we can write
\[
Q^{-1}(v_\pm,v_\pm)=-\frac{a_\pm}{\rho\,d_0\Theta},\qquad|Q^{-1}(v_+,v_-)|=\frac{\gamma_0}{\rho\,d_0\Theta}
\]
with $a_\pm\in\R$ and $\gamma_0\ge0$ independent of $d_0$. Put $d_1=\rho d_0\Theta$. The two conditions of Lemma~\ref{lem:rank} for $v=v_+$, $w=v_-$ are $\rho^2a_+>d_1$ and
$(\rho^2a_+-d_1)(d_1+\rho^{-2}a_-)>\gamma_0^2$. We choose $d_1=\frac12(\rho^2a_+-\rho^{-2}a_-)$; then both factors are equal to
\begin{equation}\label{Adef}
A:=\tfrac12\bigl(\rho^2a_++\rho^{-2}a_-\bigr).
\end{equation}
So~\eqref{Qpos} holds for this choice if
\begin{equation}\label{Ccrit}
A>\gamma_0\quad\text{and}\quad d_1>0 .
\end{equation}

\subsection{The criterion in terms of the parameters}
The point of the notation below is to exhibit the factorisation
\[
 4e^2(A^2-\gamma_0^2)
 =\varsigma^2\mu^2\bigl(\Phi_1\Phi_2-S^2(\bfV')^2\bigr).
\]
We shall obtain it in Step~4 of the proof of Proposition~\ref{prop:Phi}.
Positivity of $\Phi_1$ and $\Phi_2$ also gives the sign of $A$,
so that the estimate for the last factor yields $A>\gamma_0$.
It remains to impose $d_1>0$, the second condition in~\eqref{Ccrit}.

Let $k<1$, so that $S,t>0$. We choose
\[
\omega_0=\frac{ysS}{ckt},\qquad0<y<1,
\]
and put $Y=P+2k$, $\theta=1+b^2/t^2$, $\mu=2e/(g_*^2P)$ and
\begin{gather*}
\bfa=\frac{g_*^2P}{c^2k}\,S^2(y-\theta y^2),\qquad\bfr=\frac{yeS^2(P-2hk)}{c^2k}+p+2e(1-2k^2),\\
\bfV=(1-y)P^2-(4e+1)p+2e(1-2k^2)-\frac{ye}{c^2k}\bigl(P(h-(2h+1)k^2)+2hkS^2\bigr),\\
\bfJ=\frac{yS^2Y(\theta-1)}{2c^2k},\qquad\bfX=h\bfJ-\frac{yS}k(2e+p)\frac bt .
\end{gather*}

\begin{prop}\label{prop:Phi}
Let $\rho>1$ and $k<1$, let $b=0$ or $b^2=4z^2-t^2$, and let
\begin{align*}
\Phi_1&=\bfa-\bfr+2P\chi\bfJ-2(p-e)\bfX,\\
\Phi_2&=\bfa+2P(h\chi-k)\bfX+\varsigma^2\bigl(\bfa+\bfr+2P(\chi\bfJ-k\bfX)-2e\bfX\bigr),\qquad\bfV'=\bfV-2e\bfX .
\end{align*}
Suppose that for some $y\in(0,1)$
\begin{equation}\label{Phicrit}
\begin{gathered}
\Phi_1>0,\qquad\Phi_2>0,\qquad\Phi_1\Phi_2>S^2\bfV'^2,\\
\chi\bfa+P\bigl((h-2k\chi)\bfX+(2\chi^2-1)\bfJ\bigr)>0 .
\end{gathered}
\end{equation}
Then~\eqref{C} holds.
\end{prop}

\begin{proof}
We compute $a_\pm$, $\gamma_0$, $A$ and $d_1$. Put
\[
n_1=\frac{|\nu+\ell|^2}{\rho\ell}=\frac\rho\ell+\frac\ell\rho-2k,\qquad n_2=\frac{\ell|\nu+1/\ell|^2}\rho=\rho\ell+\frac1{\rho\ell}-2k,
\]
so that $n_1n_2=4g_*^2$ by Lemma~\ref{lem:ids}.

\emph{Step 1: the numbers $a_\pm$.} By~\eqref{vpm} and Lemma~\ref{lem:ids},
\begin{gather}
v_{+,1}\bar v_{+,3}=v_{-,1}\bar v_{-,3}=\frac a{(\nu+1/\ell)(\bar\nu+\ell)}=\frac{-ck+isS}{4ec\rho},\qquad|v_{\pm,2}|^2=\frac{2z^2}{|1+\nu|^2}=\frac k{2e\rho},\label{v13}\\
|v_{+,1}|^2=\frac{|a|^2}{\rho\ell n_2},\quad|v_{+,3}|^2=\frac\ell{\rho n_1},\quad|v_{-,1}|^2=\frac{|a|^2}{\rho\ell n_1},\quad|v_{-,3}|^2=\frac\ell{\rho n_2}.\notag
\end{gather}
Inserting this in~\eqref{Qinv} gives
\[
a_+=\omega_0\Bigl[\frac{tS}{2sc}-\frac{\omega_0(t^2+b^2)k}{2e}+b^2\Bigl(\frac\ell{n_2}+\frac1{\ell n_1}\Bigr)-b(1+z^2)\Bigl(\frac\ell{n_2}-\frac1{\ell n_1}\Bigr)\Bigr],
\]
and $a_-$ is obtained by interchanging $n_1$ and $n_2$. By the choice of $\omega_0$, the first two terms, multiplied by $\omega_0$, are $\frac{S^2}{2c^2k}(y-\theta y^2)=\frac{\bfa}{2g_*^2P}$. By~\eqref{par}, $t=SY/(2sc)$, and therefore
\begin{equation}\label{JX}
\omega_0b^2=\bfJ,\qquad2sc\,\omega_0b(1+z^2)=\frac{yS}k(2e+p)\frac bt=h\bfJ-\bfX .
\end{equation}

\emph{Step 2: the numbers $A$ and $d_1$.} As $\frac12(\rho^2+\rho^{-2})=1+2\varsigma^2=2\chi^2-1$ and $\frac12(\rho^2-\rho^{-2})=2\chi\varsigma$, and since $n_1n_2=4g_*^2$, direct computation gives
\begin{equation}\label{fourn}
\begin{aligned}
\tfrac12\Bigl[\rho^2\Bigl(\frac\ell{n_2}\pm\frac1{\ell n_1}\Bigr)+\rho^{-2}\Bigl(\frac\ell{n_1}\pm\frac1{\ell n_2}\Bigr)\Bigr]
&=\frac1{g_*^2}\begin{cases}h(h\chi-k)+2\varsigma^2(\chi-kh),\\2sc\,(h\chi-k-2k\varsigma^2),\end{cases}\\
\tfrac12\Bigl[\rho^2\Bigl(\frac\ell{n_2}\pm\frac1{\ell n_1}\Bigr)-\rho^{-2}\Bigl(\frac\ell{n_1}\pm\frac1{\ell n_2}\Bigr)\Bigr]
&=\frac\varsigma{g_*^2}\begin{cases}h(h-2k\chi)+2\chi^2-1,\\2sc\,(h-2k\chi).\end{cases}
\end{aligned}
\end{equation}
Here the upper lines belong to the sign $+$ and the lower ones to $-$. Together with~\eqref{JX} we obtain
\begin{align}
2eA&=\mu\Bigl[\tfrac12(1+2\varsigma^2)\bfa+P(h\chi-k)\bfX+2\varsigma^2P(\chi\bfJ-k\bfX)\Bigr],\label{A2}\\
2e\,d_1&=\varsigma\mu\Bigl[\chi\bfa+P\bigl((h-2k\chi)\bfX+(2\chi^2-1)\bfJ\bigr)\Bigr].\label{d2}
\end{align}

\emph{Step 3: the number $\gamma_0$.} Put
\[
\varpi=\frac{e(1+\nu)^2}P,\qquad|\varpi|=2e\rho,\qquad\Omega=\nu+\nu^{-1}+2h=\frac{(\nu+\ell)(\nu+1/\ell)}\nu .
\]
Since $\nu+\nu^{-1}=-2(k\chi+i\varsigma S)$, we have $\Omega=2(h-k\chi-i\varsigma S)$ and $|\Omega|^2=4g_*^2$, and as $(1+\nu)^2/\nu=\Omega-4e$,
\begin{equation}\label{Om}
\frac{(1+\nu)^2}{\nu\,\Omega}=1-\frac{4e}\Omega=1-\frac{2e(h-k\chi+i\varsigma S)}{g_*^2}
=\frac{P(h\chi-k)-2e\varsigma^2-2ie\varsigma S}{g_*^2};
\end{equation}
the last step uses the identity $g_*^2-2e(h-k\chi)=P(h\chi-k)-2e\varsigma^2$. By~\eqref{vpm},
\begin{gather*}
v_{+,2}\bar v_{-,2}=\frac{2z^2}{(1+\nu)^2},\qquad v_{+,1}\bar v_{-,1}=\frac{|a|^2}{\ell\,\nu\Omega},\qquad v_{+,3}\bar v_{-,3}=\frac\ell{\nu\Omega},\\
v_{+,1}\bar v_{-,3}=\frac{a\,(\nu/\ell+\ell/\nu+2)}{\nu\,\Omega^2},\qquad v_{+,3}\bar v_{-,1}=\frac{\bar a\,(\nu\ell+1/(\nu\ell)+2)}{\nu\,\Omega^2}.
\end{gather*}
So $\varpi v_{+,2}\bar v_{-,2}=2ez^2/P=k$. For the terms with $a$ we insert~\eqref{aform} and~\eqref{Om}, and get
\begin{align}
\varpi\langle v_+,v_-\rangle&=-\varsigma^2\mu\,(p+2e-4ek^2)-i\varsigma\mu S\bigl(P^2-(4e+1)p+2e-4ek^2\bigr),\label{D0}\\
\varpi\,(v_{+,1}\bar v_{-,3}-v_{+,3}\bar v_{-,1})&=\frac{isS}c\bigl(1+\varsigma^2\mu(P-2hk)\bigr)+\frac{\varsigma\mu}{sc}\,E,\label{B0}
\end{align}
where $E=c^2kP^2+eP(h-(2h+1)k^2)+2ekhS^2$. Finally, by~\eqref{JX} and~\eqref{Om},
\begin{align*}
\omega_0\varpi\,(A_1v_{+,1}\bar v_{-,1}+A_3v_{+,3}\bar v_{-,3})
&=\frac{e(1+\nu)^2}{P\,\nu\Omega}\,\omega_0\bigl(4sc\,b(1+z^2)-2hb^2\bigr)\\
&=-\mu\bfX\bigl(P(h\chi-k)-2e\varsigma^2-2ie\varsigma S\bigr).
\end{align*}
We multiply~\eqref{Qinv} for $v=v_+$, $w=v_-$ by $\varpi d_0\Theta$ and collect the terms, using
$\omega_0t=ysS/(ck)$ and $\omega_0^2(t^2+b^2)k-\omega_0t\frac{sS}c=-\frac{eS^2}{c^2k}(y-\theta y^2)=-\frac\mu2\bfa$. The result is
\[
\varpi d_0\Theta\,Q^{-1}(v_+,v_-)=-A'-i\varsigma\mu S\,\bfV',\qquad
A'=\mu\Bigl[\tfrac12\bfa+P(h\chi-k)\bfX+\varsigma^2\bfr-2e\varsigma^2\bfX\Bigr].
\]
As $|\varpi|=2e\rho$, the left side has modulus $2e\gamma_0$.

\emph{Step 4: conclusion.} Comparing with~\eqref{A2} one finds
\[
2eA-A'=\varsigma^2\mu\,\Phi_1,\qquad2eA+A'=\mu\,\Phi_2 .
\]
So $4e^2(A^2-\gamma_0^2)=\varsigma^2\mu^2(\Phi_1\Phi_2-S^2\bfV'^2)>0$ and $4eA=\varsigma^2\mu\Phi_1+\mu\Phi_2>0$, whence $A>\gamma_0$. The last inequality in~\eqref{Phicrit} is $d_1>0$ by~\eqref{d2}. So~\eqref{Ccrit} holds.
\end{proof}

All identities in this proof are elementary; as a safeguard against misprints we have compared them, and the other identities of the paper that carry the proofs,
with the definitions at random parameters to $80$ digits (supplementary file \texttt{identities.py}). In the inequality $\Phi_1\Phi_2>S^2\bfV'^2$ the factor $\varsigma^2$, which tends to zero at the
parabolic locus, has been divided out.

\subsection{The separated case}\label{ss:separated}
In the estimates of this subsection, terminating
decimals denote exact rational numbers. Whenever a bound is rounded,
we round lower bounds down and upper bounds up.

\begin{prop}\label{prop:Cw}
If $t\ge2z$ and $\chi>1$, then~\eqref{C} holds for $b=0$.
\end{prop}

\begin{proof}
For $b=0$ we have $\theta=1$ and $\bfJ=\bfX=0$. So $\Phi_1=\bfa-\bfr$, $\Phi_2=\bfa+\varsigma^2(\bfa+\bfr)$ and $\bfV'=\bfV$. We take $y=2/5$ and show that
\[
\bfr>0\quad\text{and}\quad\bfa>\bfr+|\bfV| .
\]
Then $\Phi_1>|\bfV|$ and $\Phi_2\ge\bfa>|\bfV|$, so~\eqref{Phicrit} holds, since $S\le1$, and Proposition~\ref{prop:Phi} applies. By Lemma~\ref{lem:x}(i), $k<1$ and $x\ge1+\sqrt5>3.2$.

\emph{Preparation.} We have $g_*^2/c^2=4e-4p-4k^2+Y^2/c^2$ and $S^2Y^2=W\ge8c^2p$. As $y-y^2=\frac6{25}$,
\begin{equation}\label{alow}
\bfa=\tfrac6{25}\,x\,\frac{S^2g_*^2}{c^2}\ge\tfrac{24}{25}\,x\bigl[eS^2+p(1+k^2)-k^2S^2\bigr].
\end{equation}
Moreover $W\ge8(1+e)p$ gives
\begin{equation}\label{eup}
e\le\frac{S^2(x+2)^2}{8x}-1\le\tfrac18\bigl(x+4+4/x\bigr)-1 .
\end{equation}

\emph{$\bfa>\bfr-\bfV$.} We have $\bfr-\bfV=-\frac35P^2+2ph+\frac45ex(1-2k^2)$. We divide by $x$ and use $P^2=xp$, $p=k^2x$ and~\eqref{alow}: the difference $(\bfa-\bfr+\bfV)/x$ is at least
\[
k^2\bigl[x(1.56+0.96k^2)-0.96S^2-2\bigr]+e\,(0.16-3.36k^2).
\]
By~\eqref{eup}, $-3.36e\ge3.36-0.42(x+4+4/x)$. So the expression is at least $k^2\,[1.14x-1.28-1.68/x]$, which is positive for $x\ge2$.

\emph{$\bfa>\bfr+\bfV$.} Let $\beta=1/c^2\in(0,1]$. Then
\[
\bfr+\bfV=\tfrac35P^2-4ep+4e(1-2k^2)-\tfrac45ex(1-\beta)+\tfrac45e(2-\beta)(p-2S^2).
\]
By~\eqref{alow} and $P^2=k^2x^2$ the difference $\bfa-\bfr-\bfV$ is at least
\[
P^2(0.36+0.96k^2)-0.96\,pS^2+e\,B(\beta),
\]
where $B$ is affine in $\beta$ and
\[
B(0)=x(1.76+1.44k^2)-0.8+4.8k^2>0,\qquad B(1)=x(0.96+2.24k^2)-2.4+6.4k^2>0,
\]
because $x>3.2$. Finally $0.36P^2=0.36xp>1.15p>0.96pS^2$.

\emph{$\bfr>0$.} We have $\bfr=k^2x+e\bigl[0.4S^2x\beta-0.8S^2(2-\beta)+2-4k^2\bigr]$. The bracket increases with $\beta$, so it is greater than its value $0.4-2.4k^2$ at $\beta=0$. By~\eqref{eup}, $2.4e\le0.3(x+4+4/x)-2.4<x$. So $\bfr>0$.
\end{proof}

\subsection{The crossing case with \texorpdfstring{$p\le2/9$}{p<=2/9}}\label{ss:crossing}
\begin{prop}\label{prop:Cr}
Let $\chi>1$, $t<2z$, $p\le2/9$, and suppose that~\eqref{admshort} holds. Then $k<1$, and~\eqref{C} holds for
$b=\pm\sqrt{4z^2-t^2}$.
\end{prop}

\begin{proof}
Write $e=\eps p$. By Lemma~\ref{lem:short}(ii), $0<\eps<\frac16$. So $e<\frac1{27}$ and $c^2=1+e<\frac{28}{27}$. By~\eqref{admshort}, $W\ge8p-(p-2e)^2\ge8p-p^2>0$, so $k<1$. We use Proposition~\ref{prop:Phi} with
\[
y=\tfrac23 ,
\]
and put $\xi=\dfrac1x=\dfrac kP$ and $\kappa=k^2=p\,\xi$. As $\chi=P+k$ and $Y=P+2k$, we have
\[
\frac p{P^2}=\xi,\qquad\frac e{P^2}=\frac{e\,k}{p\,P}=\eps\xi,\qquad\frac e{kP}=\eps,\qquad kY=p(1+2\xi),\qquad\frac\chi P=1+\xi .
\]

\emph{Ranges.} By Lemma~\ref{lem:short}(ii), \eqref{admp} holds. So $x\ge3$ by Lemma~\ref{lem:x}(ii), $\kappa\le\frac2{27}$ and $S^2\ge\frac{25}{27}$. From $S^2k^2(x+2)^2=W<8c^2p=8c^2k^2x$ we get
\[
\frac{(x+2)^2}x<8\cdot\frac{28}{27}\cdot\frac{27}{25}=\frac{224}{25}<9 .
\]
The left side increases for $x\ge2$ and is $9$ at $x=4$, so $x<4$. Finally $1\le\chi=P(1+\xi)\le\frac43P$. So
\begin{equation}\label{ranges}
\tfrac14<\xi\le\tfrac13,\qquad P\ge\tfrac34,\qquad0<\eps<\tfrac16,\qquad p\le\tfrac29 .
\end{equation}

\emph{The variable $\eta$.} Let $\eta=\sqrt{8c^2p-W}>0$ and $\bar q=p+2e$. By~\eqref{admshort},
\[
\eta\ \le\ p-2e\ <\ \bar q\ \le\ \tfrac43p .
\]
As $4z^2/t^2=8c^2p/W$ by~\eqref{par}, we have $\theta=1/(1-\zeta)$ with $\zeta=\eta^2/(8c^2p)\le\frac p8\le\frac1{36}$. Since $W=S^2Y^2$, also $S|b|/t=\eta/Y$. So, with the upper sign for $b>0$ and the lower one for $b<0$,
\begin{equation}\label{eta}
\bfJ=\frac{y}{p(1+2\xi)}\cdot\frac{\eta^2}{2c^2},\qquad
\bfX=\frac y{p(1+2\xi)}\Bigl(\frac h{2c^2}\,\eta^2\mp\bar q\,\eta\Bigr),\qquad
\frac y{p(1+2\xi)}\le\frac4{9p} .
\end{equation}
As $h=2c^2-1$ and $1\le c^2<\frac{28}{27}$, we have
\begin{equation}\label{hc}
\tfrac12\le\frac h{2c^2}=1-\frac1{2c^2}<\tfrac35,\qquad1\le\frac h{c^2}=2-\frac1{c^2}\le c^2<\tfrac{28}{27},\qquad h<\tfrac{29}{27} .
\end{equation}

\emph{Bounds for $\bfX$.} Let $b>0$. Then $\bfX\le0$, because $\frac h{2c^2}\eta\le\eta\le\bar q$. The function $\bar q\eta-\frac12\eta^2$ increases for $\eta\le\bar q$, so it is at most its value at $\eta=p-2e$, which is
\[
\tfrac12(p-2e)(p+6e)=\tfrac12p^2(1+4\eps-12\eps^2)\le\tfrac23p^2 ,
\]
since $1+4\eps-12\eps^2=\frac43-12\bigl(\eps-\frac16\bigr)^2\le\frac43$. If $b<0$, then, as $\eta\le p-2e\le p$ and $\bar q\le\frac43p$, we get $0\le\bfX\le\frac4{9p}\bigl(\frac35+\frac43\bigr)p^2=\frac{116}{135}p$. As $p\le\frac29$, we get
\begin{equation}\label{Xbd}
-\tfrac1{15}<-\tfrac8{27}\,p\le\bfX\le0\quad(b>0),\qquad\qquad0\le\bfX<\tfrac15\quad(b<0).
\end{equation}

\emph{The number $\bfa$.} From $g_*^2=Y^2-4c^2(p+k^2-e)$ and $S^2Y^2=8c^2p(1-\zeta)$ we get, as $k^2=p\xi$,
\[
\Gamma:=\frac{g_*^2}{Y^2}=1-\frac{S^2}2\cdot\frac{1+\xi-\eps}{1-\zeta}\ \ge\ 1-\tfrac{18}{35}(1+\xi-\eps)=\frac{17-18\xi+18\eps}{35} .
\]
With $kP=p$ and $y-\theta y^2=y(1-\zeta-y)/(1-\zeta)$ it follows that
\[
\frac{\bfa}{P^2}=\frac{g_*^2S^2(y-\theta y^2)}{c^2kP}=8\,\Gamma\,y\,(1-\zeta-y)=\tfrac{16}9\,\Gamma\,(1-3\zeta)\ \ge\ \tfrac{16}9\cdot\tfrac{11}{12}\,\Gamma=\tfrac{44}{27}\,\Gamma .
\]
Since $\frac{44}{27\cdot35}>\frac1{22}$ and $\xi\le\frac13$,
\begin{equation}\label{abd}
\frac{\bfa}{P^2}\ \ge\ \frac{17-18\xi+18\eps}{22}\ \ge\ \frac12 .
\end{equation}

\emph{The number $\bfr$.} By definition
\[
\frac{\bfr}{P^2}=\xi+2\eps\xi(1-2\kappa)+\tfrac23\,\eps\,\frac{S^2}{c^2}\,(1-2h\xi),
\]
where $0<1-2h\xi\le1-2\xi$ because $1\le h<\frac{29}{27}$. So
\[
0<\frac{\bfr}{P^2}\le\xi+2\eps\xi+\tfrac23\eps(1-2\xi)=\xi+\tfrac23\eps(1+\xi),
\]
and with~\eqref{abd}
\[
\frac{\bfa-\bfr}{P^2}\ \ge\ \frac{17-18\xi+18\eps}{22}-\xi-\tfrac23\eps(1+\xi).
\]
The right side decreases in $\xi$, and at $\xi=\frac13$ it is $\frac16-\frac7{99}\eps>\frac16-\frac1{80}$.

\smallskip
Write $\varphi_i=\Phi_i/P^2$ and $v=\bfV'/P^2$. We shall show
\begin{equation}\label{three}
\varphi_1>\tfrac18,\qquad\varphi_2\ge\tfrac13,\qquad|v|<\tfrac15 .
\end{equation}
Then $\varphi_1\varphi_2>\frac1{24}>\frac1{25}>S^2v^2$, which is the third inequality of~\eqref{Phicrit}.

\smallskip\emph{Step 1: $\varphi_1$.} We have
\[
\varphi_1=\frac{\bfa-\bfr}{P^2}+2(1+\xi)\bfJ-2(1-\eps)\xi\,\bfX .
\]
If $b>0$, the last two terms are not negative. Let $b<0$. By~\eqref{eta} their sum is
\[
\frac y{p(1+2\xi)}\Bigl[\Bigl(\frac{1+\xi}{c^2}-(1-\eps)\xi\,\frac h{c^2}\Bigr)\eta^2-2(1-\eps)\xi\,\bar q\,\eta\Bigr].
\]
The coefficient of $\eta^2$ is at least $\frac{1+\xi-\xi h}{c^2}=\frac{1-2e\xi}{1+e}\ge1-e-2e\xi\ge1-\frac53e>\frac89$. Moreover
\[
2(1-\eps)\xi\,\bar q\le\tfrac23(1-\eps)(1+2\eps)\,p\le\tfrac23(1+\eps)\,p\le\tfrac79\,p .
\]
As $\frac89\eta^2-\frac79p\,\eta\ge-\frac{49}{288}p^2>-\frac15p^2$, and the positive factor $\frac y{p(1+2\xi)}$ is at most $\frac4{9p}$ by~\eqref{eta}, the sum of the two terms is at least $-\frac4{9p}\cdot\frac{p^2}5=-\frac4{45}p\ge-\frac8{405}>-\frac1{50}$. So for both signs of $b$
\[
\varphi_1>\tfrac16-\tfrac1{80}-\tfrac1{50}=\tfrac{161}{1200}>\tfrac18 .
\]

\smallskip\emph{Step 2: $v$.} We insert $e/(kP)=\eps$, $k/P=\xi$ and $h+1=2c^2$ in the definition of $\bfV$. Its last term, divided by $P^2$, is
\[
-\frac{y\eps}{c^2}\bigl(h-(2h+1)\kappa+2h\xi(1-\kappa)\bigr)=-\tfrac23\eps\,E_1,\qquad
E_1=\frac h{c^2}(1+2\xi)(1-\kappa)-2\kappa ,
\]
and therefore
\begin{equation}\label{VP}
v=\bigl(\tfrac13-\xi\bigr)+\eps\bigl[2\xi-4\kappa(1+\xi)-\tfrac23E_1\bigr]-2\eps\xi\,\bfX .
\end{equation}

\emph{Upper bound.} As $h\ge c^2$, the square bracket is at most
\[
2\xi-4\kappa(1+\xi)-\tfrac23(1+2\xi)(1-\kappa)+\tfrac43\kappa=-\tfrac23(1-\xi)-\kappa\bigl(2+\tfrac83\xi\bigr)<-\tfrac49 ,
\]
and $-2\xi\bfX<\frac23\cdot\frac1{15}<\frac49$ by~\eqref{Xbd}. So $v<\frac13-\xi<\frac1{12}$.

\emph{Lower bound.} As $\kappa=p\xi\le\frac29\xi$, we have $2\xi-4\kappa(1+\xi)\ge2\xi\bigl(1-\frac49\cdot\frac43\bigr)=\frac{22}{27}\xi$, and by~\eqref{hc} $\frac23E_1\le\frac{56}{81}(1+2\xi)$. So the square bracket is at least $-\frac{56+46\xi}{81}>-\frac89$. By~\eqref{Xbd}, $-2\eps\xi\bfX\ge-\frac2{15}\eps$. As $\xi\le\frac13$ and $\eps<\frac16$, we get
\[
v>-\tfrac16\bigl(\tfrac89+\tfrac2{15}\bigr)=-\tfrac{23}{135}>-\tfrac15 .
\]

\smallskip\emph{Step 3: $\varphi_2$.} As $kP=p$,
\[
\varphi_2=\frac{\bfa}{P^2}+2m_2\bfX+\varsigma^2\Bigl(\frac{\bfa+\bfr}{P^2}+2(1+\xi)\bfJ-2(1+\eps)\xi\,\bfX\Bigr),\qquad
m_2=\frac{h\chi-k}P=1+2e(1+\xi).
\]
The factor of $\varsigma^2$ is positive. This is clear if $\bfX\le0$; otherwise it follows from~\eqref{abd} and $2(1+\eps)\xi\bfX<2\cdot\frac76\cdot\frac13\cdot\frac15<\frac12$. If $b<0$, then $\bfX\ge0$ and $\varphi_2\ge\frac12$. If $b>0$, then $m_2\le1+\frac2{27}\cdot\frac43<\frac{10}9$, and $\varphi_2\ge\frac12-\frac{20}9\cdot\frac1{15}=\frac{19}{54}>\frac13$. This proves~\eqref{three}.

\smallskip\emph{Step 4: the last inequality of~\eqref{Phicrit}.} We have $\bfa,\bfJ>0$ and $h-2k\chi=1+2e-2p-2\kappa$, which lies in $(0,1]$ since $2p+2\kappa\le\frac{16}{27}$ and $e\le p$. So only the case $\bfX<0$ matters, and then, as $0<h-2k\chi\le1$ and $\bfX>-\frac1{15}$ by~\eqref{Xbd},
\[
\chi\bfa+P(h-2k\chi)\bfX\ \ge\ \tfrac12P^2-\tfrac1{15}P\ >\ 0,
\]
because $\chi\ge1$ and $P\ge\frac34$.
\end{proof}

\begin{remark}
The choice of $y$ can be explained as follows. For $e=0$ we have $v=1-y-\xi$ by the computation in Step~2, and $\xi$ lies in the short interval $(\frac14,\frac13]$. So $y=\frac23$ makes the off-diagonal term $\bfV'$ almost zero, and the condition $\Phi_1\Phi_2>S^2\bfV'^2$ is not delicate. This is where we use that $r_3$ belongs to the shortest side: for $\eps$ near $1$ the terms with $\eps$ and the range of $\xi$ are too large for such a choice.
\end{remark}

\section{The crossing case with \texorpdfstring{$p>2/9$}{p>2/9}: a ball around \texorpdfstring{$I_3L_0$}{I3 L0}}\label{sec:tube}

\begin{prop}\label{prop:tube}
Let $t<2z$, $e\le p$ and $p>2/9$, and suppose that no lattice word is elliptic. Then the group is a discrete embedding.
\end{prop}

\begin{proof}
Let
\[
B=\{\,|\langle u,I_3e_2\rangle|<|\langle u,e_2\rangle|\,\}\subset\bCH .
\]
The vectors $e_2$ and $I_3e_2$ are polar to $L_0$ and $I_3L_0$, so $B$ is bounded by a hypersurface equidistant from $L_0$ and $I_3L_0$. It plays the role of the Ford ball in the case of a cusp.
Clearly $I_3B$ is the complement of the closed set $\hat B=\{|\langle u,I_3e_2\rangle|\le|\langle u,e_2\rangle|\}$. By~\eqref{wall2}, $B=\{H<H\circ I_3\}$, and by~\eqref{wall1}, since $z\ge1/\sqrt2$, $B\subset\{H<0\}=\Pi^{-1}(\cS)$.

\emph{The reflections.} Let $\sigma\in\Sig$. As $-\sigma^2\notin\cS$ and $\cS$ is convex, $\cS$ is disjoint from its image under the half-turn about $-\sigma^2$, because $-\sigma^2$ is the midpoint of a point and its image. The image is open, so it is also disjoint from the closure of $\cS$.
Hence for $y\in I(\sigma) B$ we have $H(y)>0$ and, by Lemma~\ref{lem:walls}, $H(I_3y)\le-H(y)<H(y)$. So $I_3y\in B$, that is, $I_3I(\sigma) B\subset B$.

\emph{The powers of $D$: reduction to a scalar condition.} We show that for $n\ge1$ the inequalities
\begin{equation}\label{two}
|\langle u,v\rangle|\le|u_2|\quad\text{and}\quad|\langle u,g_D^nv\rangle|\le|u_2|,\qquad v=I_3e_2,
\end{equation}
have no common non-zero null solution. As $\langle g_D^{-n}u,v\rangle=\langle u,g_D^nv\rangle$ and $(g_D^{-n}u)_2=u_2$, this means $D^n\hat B\cap\hat B=\varnothing$ for $n\ge1$, and hence for all $n\ne0$. Then
$I_3D^nB\subset B$ for $n\ne0$, and $U=B$ satisfies the hypotheses of Theorem~\ref{thm:disc}.

We have $v=(\sqrt2za,\,q_0,\,\sqrt2z)$ with $q_0=2z^2-1$. It suffices to find $d$ with
\[
M_n=|\langle\cdot,v\rangle|^2+|\langle\cdot,g_D^nv\rangle|^2-2|u_2|^2+dJ\succ0 .
\]
Take $d=2+j$ with $j>0$. The form $Q=dJ-2|u_2|^2=j|u_2|^2+2d\Re(u_1\bar u_3)$ has signature $(2,1)$ and is invariant under~$g_D$, and
\[
Q^{-1}(v,w)=\frac{v_2\bar w_2}j+\frac{v_1\bar w_3+v_3\bar w_1}d .
\]
Put $q_1=q_0^2-1=4z^2(z^2-1)$ and $h_n=\cosh nm_3$. As $\Re a=1-z^2$, we get
\begin{gather*}
Q^{-1}(v,v)=Q^{-1}(g_D^nv,g_D^nv)=\frac{q_0^2}j-\frac{q_1}d=:A_0,\\
|Q^{-1}(v,g_D^nv)|^2=\Bigl(\frac{q_0^2}j-\frac{h_nq_1}d\Bigr)^2+\frac{16z^4t^2(h_n^2-1)}{d^2}.
\end{gather*}
The determinant of $M_n$ is $\det Q\cdot\bigl((1+A_0)^2-|Q^{-1}(v,g_D^nv)|^2\bigr)$, and $M_n$ has at most one negative
eigenvalue. So $M_n\succ0$ if
\[
\mathsf F(h_n):=d^2\bigl((1+A_0)^2-|Q^{-1}(v,g_D^nv)|^2\bigr)
=(d-q_1+h_nq_1)\Bigl(d+\frac{2q_0^2d}j-q_1-h_nq_1\Bigr)-16z^4t^2(h_n^2-1)
\]
is negative. As a function of $h_n$ this is a concave quadratic polynomial with
$\mathsf F(1)=d\bigl(d+\frac{2q_0^2d}j-2q_1\bigr)=d\bigl(d+2+\frac{4q_0^2}j\bigr)>0$. So if $\mathsf F(h_1)<0$, then $\mathsf F(h_n)<0$ for all $n\ge1$: \emph{it is enough to consider $n=1$}.

\emph{The case $n=1$.} Now $h_1=h=1+2e$. We insert $4z^2=2p/e$ and $16z^4t^2(h^2-1)=4p^2W/e^2$, and put $j=2p\beta/e$ with $\beta>0$, and $\eps=e/p\le1$. Then $q_0=(p-e)/e$, $q_1=p(p-2e)/e^2$, and $\mathsf F(h_1)<0$ becomes
\[
\bigl(\beta+\eps+p'\bigr)\Bigl(\beta+2\eps-p'+\frac{(1-\eps)^2}\beta\Bigr)<W,\qquad p'=p(1-2\eps).
\]
By~\eqref{admp}, $W\ge8(1+e)p-(p+2e)^2=8p-p'^2$. The terms $p'^2$ cancel, and it is enough that
\[
\beta^2+3\eps\beta+1-2\eps+3\eps^2+\frac{\eps(1-\eps)^2}\beta+p(1-2\eps)\Bigl(\eps+\frac{(1-\eps)^2}\beta\Bigr)<8p .
\]
If $\eps<1$, take $\beta=(1-\eps)/2$. Then the condition reads
\[
\tfrac54+\eps-\tfrac14\eps^2<p\,(6+5\eps-2\eps^2),
\]
which is true for $p>2/9$, since
$2(6+5\eps-2\eps^2)-9(\tfrac54+\eps-\tfrac14\eps^2)=(1-\eps)(\tfrac34+\tfrac74\eps)\ge0$. If $\eps=1$, the condition is
$\beta^2+3\beta+2<9p$, which holds for $0<\beta<\frac12\bigl(\sqrt{1+36p}-3\bigr)$; this interval is not empty, as $p>2/9$.
\end{proof}

\begin{remark}\label{rem:fpos}
The proof does not look at $w_B$. In this range $w_B$ is automatically loxodromic, as it must be by Lemma~\ref{lem:trace}. Indeed, \eqref{adm} gives $4(1+e)\delta-4q^2\le(e+\delta)^2$, as in the proof of Theorem~\ref{thm:circle}, so $4q^2\ge4\delta-(e-\delta)^2\ge4\delta-\delta^2$, since $0<e\le p=2\delta$. With $u=\tau^2=4\delta=2p>\frac49>\frac38$ and $V=v^2=64q^2$ this says $V\ge16u-u^2$, and the proof of Lemma~\ref{lem:fmono} gives $f\ge4u^2(8u-3)>0$.
\end{remark}

\section{Proofs of Theorem~\ref{thm:main} and Corollaries~\ref{cor:iso} and~\ref{cor:zero}}\label{sec:proofs}

The words $w_B$ and $w_\sigma$, and $w_A^{(n)}$ for $m_3=0$, have infinite order in $\Delta$, so they are non-elliptic if the group is a discrete embedding. We prove the converse in three steps: for $m_3>0$ if $r_3$ belongs to the shortest side or this is not needed (Section~\ref{ss:positive}), then for $m_3=0$ (Section~\ref{ss:proofzero}), and finally for $m_3>0$ in general (Section~\ref{ss:general}).

\subsection{The case \texorpdfstring{$m_3>0$}{m3>0}, shortest side}\label{ss:positive}
\begin{prop}\label{prop:positive}
Let $m_3>0$, let~\eqref{hyp} hold, let $f\ge0$, and suppose that no lattice word is elliptic. If $t<2z$ and $p\le2/9$, suppose also that~\eqref{shortest} holds. Then the group is a discrete embedding.
\end{prop}

\begin{proof}
As $f\ge0$, the parameters $k$ and $\chi\ge1$ of Section~\ref{sec:par} exist.
By~\eqref{hyp} and Section~\ref{ss:scale}, $t\ge2z$, or $t<2z$ and $z\ge1/\sqrt2$, that is, $e\le p$; in the second case~\eqref{adm}, and hence~\eqref{admp}, holds. If $t<2z$ and $p\le2/9$, then~\eqref{admshort} holds by Lemma~\ref{lem:short}(i).

\emph{The crossing case with $p>2/9$.} This is Proposition~\ref{prop:tube}.

\emph{The other cases, $w_B$ loxodromic.} Let $\chi>1$. If $t\ge2z$, then $k<1$ and $x>2$ by Lemma~\ref{lem:x}(i). So (A) and (B) hold by Propositions~\ref{prop:A} and~\ref{prop:B}, (C) by
Proposition~\ref{prop:Cw} and~\eqref{C}, and (K1) and (K2) by Lemma~\ref{lem:K}(i). If $t<2z$ and $p\le2/9$, then $k<1$ by Proposition~\ref{prop:Cr} and $x\ge3$ by Lemma~\ref{lem:x}(ii). So (A), (B) and (C) hold by
Propositions~\ref{prop:A}, \ref{prop:B} and~\ref{prop:Cr}, and (K1) and (K2) by Lemma~\ref{lem:K}(ii). In both cases the group is a discrete embedding by Proposition~\ref{prop:red}.

\emph{The other cases, $\chi=1$.} We keep $z$, $e$ and the lattice fixed and replace $t$ by $t'>t$ close to~$t$. The number
$|a+\sigma^2|^2/(4\sigma^2)$, which is $\cosh^2$ of half the distance between $C_\sigma$ and $C_3$ if it is greater than $1$, increases with $t$. So for the new configuration no lattice word is elliptic, and it comes from a triangle with non-intersecting mirrors, with the same $r_3$. If $t\ge2z$, then $t'\ge2z$; if $t<2z$, then also $t'<2z$ for $t'$ close to $t$, and $z$ and $p$ have not changed. If~\eqref{shortest} holds, it still holds for~$t'$. We claim that the new $w_B$ is loxodromic. By~\eqref{par}, $p$ is fixed, and $W=4e(1+e)t^2$ increases with $t$; let $W'>W$ be its new value. Put $\mathcal W(\kappa)=(1-\kappa^2)(2\kappa+p/\kappa)^2$ for $0<\kappa<1$, so that $W=\mathcal W(k)$. We have $k<1$ and $p/k^2=x\ge2$, by Lemma~\ref{lem:x}(i) if $t\ge2z$, and by Proposition~\ref{prop:Cr} (the argument for $k<1$ there does not use $\chi>1$) and Lemma~\ref{lem:x}(ii) if $t<2z$. So near $k$ both $\mathcal W$ and $\kappa\mapsto\kappa+p/\kappa$ are strictly decreasing, and $\mathcal W'(k)<0$. For $t'$ close to $t$ the implicit function theorem gives $k'<k$ close to $k$ with $\mathcal W(k')=W'$. Put $\chi'=k'+p/k'$, so that $\chi'>k+p/k=\chi=1$, and let $\nu'=\rho'e^{i\psi'}$ with $\cosh\log\rho'=\chi'$, $\cos\psi'=-k'$ and $\sin\psi'=-\sqrt{1-k'^2}$. Then
\[
\nu'+1/\bar\nu'+\bar\nu'/\nu'=2\chi'e^{i\psi'}+e^{-2i\psi'}=-1-2p-2i\sqrt{W'},
\]
which by Lemma~\ref{lem:trace} and~\eqref{par} is the trace of the new $g$. An element of $\mathrm{SU}(2,1)$ with trace $\theta$ has the characteristic polynomial $x^3-\theta x^2+\bar\theta x-1$, so the eigenvalues of the new $g$ are $\nu'$, $1/\bar\nu'$, $\bar\nu'/\nu'$, with $|\nu'|=\rho'>1$. So the new $w_B$ is loxodromic, with the parameters $k'$ and $\chi'>1$. This proves the claim. By the case $\chi>1$ the new groups are discrete embeddings. They converge to the given group for $t'\to t$, which is therefore a discrete embedding by Lemma~\ref{lem:limit}.
\end{proof}

\subsection{Theorem~\ref{thm:main} for \texorpdfstring{$m_3=0$}{m3=0}}\label{ss:proofzero}
We use the normalised polar vectors $c_1,c_2,c_3$ of Section~\ref{sec:setting} and write $r_3=\cosh\vartheta$ with $\vartheta=m_3/2\ge0$. For $n\in\Z$ let
\[
A_n=\frac{\sinh((n+1)\vartheta)}{\sinh\vartheta},\qquad B_n=\frac{\sinh(n\vartheta)}{\sinh\vartheta},\qquad\text{and }A_n=n+1,\ B_n=n\ \text{ if }\vartheta=0 .
\]

\begin{lemma}\label{lem:lattice}
The reflection $I_1(I_2I_1)^n$ has the polar vector $\hat c_n=A_nc_1-B_nc_2$ with $\langle\hat c_n,\hat c_n\rangle=1$. So the lattice word $w_A^{(n)}$ is elliptic if and only if $R_n<1$, parabolic if and only if $R_n=1$, and loxodromic if and only if $R_n>1$, where
\[
R_n=|\langle\hat c_n,c_3\rangle|^2=|A_nr_2e^{-i\alpha}-B_nr_1|^2 .
\]
For $m_3=0$ we have $R_n=D_n$. If $r_1=r_2=r$, then
\begin{equation}\label{isoR}
R_n=r^2\bigl(1+2A_nB_n(r_3-\cos\alpha)\bigr)\ge r^2 ,
\end{equation}
with strict inequality for $n\ne0,-1$ if $r_3>\cos\alpha$.
\end{lemma}

\begin{proof}
We have $\hat c_0=c_1$ and $\hat c_{-1}=c_2$. From $\langle c_1,c_2\rangle=\cosh\vartheta$ and the addition theorem we get $\langle\hat c_n,\hat c_n\rangle=1$ and \[\hat c_n+\hat c_{-n}=2\cosh(n\vartheta)\,c_1=2\langle\hat c_n,c_1\rangle c_1,\] so $I_1\hat c_n=\hat c_{-n}$. In the same way $I_2\hat c_n=\hat c_{-n-2}$, and hence $I_1I_2\hat c_n=\hat c_{n+2}$. As $I_1(I_2I_1)^{n}$ is the conjugate of $I_1$ by $(I_1I_2)^{n/2}$ if $n$ is even, and the conjugate of $I_2$ by $(I_1I_2)^{(n+1)/2}$ if $n$ is odd, its polar vector is $\hat c_n$. The rest follows from Section~\ref{sec:setting}, because $\langle c_1,c_3\rangle=r_2e^{-i\alpha}$ and $\langle c_2,c_3\rangle=r_1$, and because $\hat c_n$ and $c_3$ have different mirrors, as $c_1,c_2,c_3$ are linearly independent. For~\eqref{isoR} insert $A_n^2+B_n^2=\langle\hat c_n,\hat c_n\rangle+2A_nB_nr_3=1+2A_nB_nr_3$; we have $A_nB_n\ge0$, with equality only for $n=0,-1$.
\end{proof}

\begin{lemma}\label{lem:unif}
Let $r_1,r_2\ge1$ and $\alpha\in[0,\pi]$ with $\delta_0=r_1^2+r_2^2-2r_1r_2\cos\alpha>0$. There are an integer $n_0\ge1$ and $\vartheta_0>0$ such that $R_n\ge2$ for all $|n|\ge n_0$ and $0\le\vartheta\le\vartheta_0$.
\end{lemma}

\begin{proof}
Let first $n\ge1$. Put $\kappa_n=(A_n-B_n)/B_n$. Then $R_n=B_n^2\,|d+\kappa_n r_2e^{-i\alpha}|^2$ with $d=r_2e^{-i\alpha}-r_1$, $|d|^2=\delta_0$. For $\vartheta>0$
\[
\kappa_n=\frac{2\sinh\frac\vartheta2\cosh((n+\frac12)\vartheta)}{\sinh(n\vartheta)}=\sinh\vartheta\coth(n\vartheta)+2\sinh^2\tfrac\vartheta2\le\Bigl(1+\frac1{n\vartheta}\Bigr)\sinh\vartheta+2\sinh^2\tfrac\vartheta2,
\]
and $\kappa_n=1/n$ for $\vartheta=0$. So $0<\kappa_n r_2\le\frac12\sqrt{\delta_0}$ if $n$ is large and $\vartheta$ is small, and then $R_n\ge\frac14B_n^2\delta_0\ge\frac14n^2\delta_0$, which is at least $2$ for large~$n$. For $n\le-2$ we have $A_n=-B_{-n-1}$ and $B_n=-A_{-n-1}$. So $R_n$ is obtained from $R_{-n-1}$ by exchanging $r_1$ and $r_2$, and the same argument applies.
\end{proof}

\begin{lemma}\label{lem:fmono}
Let $\tau>0$ and $0\le v<v'$ with $v^2+\tau^4\ge16\tau^2$. If $f(\tau,v)\ge0$, then $f(\tau,v')>0$.
\end{lemma}

\begin{proof}
As a function of $V=v^2$, $f$ is a quadratic polynomial with leading coefficient one and vertex
$V_m=2+10\tau^2-\tau^4$. Put $V_0=16\tau^2-\tau^4$, so that $V\ge V_0$. For $V=V_0$ we have $f=4\tau^4(8\tau^2-3)$. If $\tau^2\ge3/8$, then
$V_0-V_m=6\tau^2-2>0$, so $f$ is strictly increasing for $V\ge V_0$. If $\tau^2<3/8$, then $f<0$ at $V_0$, so $V_0$
lies between the two roots of~$f$; as $V\ge V_0$ and $f\ge0$, $V$ is at least the larger root, and $f$ is strictly increasing beyond it.
\end{proof}

\begin{proof}[Proof of Theorem~\ref{thm:main} for $m_3=0$]
The words $w_B$ and $w_A^{(n)}$ have infinite order in $\Delta$, so they are non-elliptic if the group is a discrete embedding. The trace of $w_B$ is a polynomial in the entries of the Gram matrix, so by continuity it is $-1-4\delta-8iq$, up to a cube root of unity, for $m_3=0$ too. Thus non-ellipticity of these words implies $f\ge0$ and, by
Lemma~\ref{lem:lattice}, $D_n\ge1$ for all $n$. Conversely, suppose
that these inequalities hold.

\emph{Convergence.} If Gram matrices $G_k$ of signature $(2,1)$ converge to a Gram matrix $G$ of signature $(2,1)$, then we can choose triples of vectors with the Gram matrices $G_k$ that converge to a triple with the Gram matrix $G$, because the map that sends a basis of $\C^3$ to its Gram matrix is a submersion onto an open set of Hermitian matrices. So the corresponding representations of $\Delta$ converge as well.

\emph{Step 1: $f>0$ and $D_n>1$ for all $n$.} We keep $r_1,r_2,\alpha$ and replace $r_3=1$ by $\cosh\vartheta$ with a small $\vartheta>0$. Then $\delta$ and $q$ depend continuously on $\vartheta$, so that $\delta>0$, $f>0$ and $\cosh^2\vartheta\le1+2\delta$ if $\vartheta$ is small. If $\vartheta$ is small, then also $R_n\ge\cosh^2\vartheta=r_3^2$ for all $n$: for $|n|\ge n_0$ this follows from $R_n\ge2$ (Lemma~\ref{lem:unif}), and for the finitely many other $n$ from $R_n\to D_n>1$. As the $R_n$ are the values of the lattice words, this is~\eqref{shortest}, and no lattice word is elliptic. By Proposition~\ref{prop:positive} the new group is a discrete embedding. For $\vartheta\to0$ the representations converge to the given one, which is therefore a discrete embedding by Lemma~\ref{lem:limit}.

\emph{Step 2: the general case.} Let $p_n=(n+1)r_2e^{-i\alpha}-nr_1$, so that $|p_n|^2=D_n$. These points lie on a line in $\C$, with constant differences $p_n-p_{n-1}=d$, $|d|=\sqrt\delta$. After a rotation, and a complex conjugation if necessary, which do not change the numbers $D_n$, we have $p_n=x_0+n\sqrt\delta+iy_0$ with $x_0\in\R$ and $y_0\ge0$. The area of the parallelogram spanned by $p_0$ and $p_{-1}$ is $q=r_1r_2\sin\alpha=y_0\sqrt\delta$. With $\tau=2\sqrt\delta$ and $v=8q$ we get $v=4\tau y_0$. Some $p_n$ has a real part of modulus at most $\tau/4$, so $1\le D_n\le\tau^2/16+y_0^2$, that is, $v^2+\tau^4\ge16\tau^2$.

For $\eps>0$ let $p_n^\eps=p_n+i\eps$. Then $|p_n^\eps|^2=D_n+2y_0\eps+\eps^2>1$ for all $n$. In particular $r_2^\eps=|p_0^\eps|$ and $r_1^\eps=|p_{-1}^\eps|$ are greater than~$1$. Let $\alpha^\eps\in[0,\pi]$ be the angle between $p_0^\eps$ and $p_{-1}^\eps$. The $[m_1^\eps,m_2^\eps,0]$ triangle with these data has the same $\delta=|p_0^\eps-p_{-1}^\eps|^2$, its $D_n$ are the numbers $|p_n^\eps|^2>1$, and its $v$ is $4\tau(y_0+\eps)>v$. So its $f$ is positive by Lemma~\ref{lem:fmono}. By Step~1 it gives a discrete embedding. For $\eps\to0$ we have $r_j^\eps\to r_j$ and $\alpha^\eps\to\alpha$, so the given group is a discrete embedding by Lemma~\ref{lem:limit}.

Finally, let $r_3^2=1\le q^2/\delta=y_0^2$. Then $D_n\ge y_0^2\ge1$ for all $n$, so no lattice word is elliptic.
\end{proof}

\subsection{Theorem~\ref{thm:main} for \texorpdfstring{$m_3>0$}{m3>0}}\label{ss:general}
\begin{proof}[Proof of Theorem~\ref{thm:main} for $m_3>0$]
If the group is a discrete embedding, then $w_B$ and all lattice words are non-elliptic. If $w_B$ is not elliptic, then $f\ge0$ by Lemma~\ref{lem:trace}. Conversely, assume only that $f\ge0$ and that no lattice word is elliptic. If $t\ge2z$, or $p>2/9$, or~\eqref{shortest} holds, then Proposition~\ref{prop:positive} applies.

Otherwise $t<2z$, so $r_3^2\le1+2\delta$ by~\eqref{hyp}, and $R(\sigma)<r_3^2$ for some $\sigma\in\Sig$. We change the side by Lemma~\ref{lem:side}. By Lemma~\ref{lem:move} the new triple generates the same group and freely generates $\Delta$, so it suffices to show that it gives a discrete embedding. It has the same $\delta$ and $q$, and hence the same $f\ge0$ and $p=2\delta$. Its other two sides have the values $r_3^2>1$ and $\mathsf B=R(\sigma_1)\ge\mathsf A\ge1$, in the notation of the proof of Lemma~\ref{lem:side}, so it is again a triangle as in Section~\ref{sec:setting}, with $\delta>0$; after a complex conjugation, if necessary, its angular invariant lies in $[0,\pi]$ (see the remark after Lemma~\ref{lem:move}). Its third side has the value $\mathsf A$ with $1\le\mathsf A<r_3^2\le1+2\delta$, so it satisfies~\eqref{hyp}. The values of its lattice words are at least $\mathsf A\ge1$, so none of them is elliptic. If $\mathsf A=1$, the third distance is zero. Then $D_n\ge1$ for all $n$, and the claim is what we proved in Section~\ref{ss:proofzero}. If $\mathsf A>1$, then~\eqref{shortest} holds for the new triple, and Proposition~\ref{prop:positive} applies.

Finally, $r_3^2\le q^2/\delta$ means $t\ge2z$, and then no lattice word is elliptic by~\eqref{ell}.
\end{proof}

\subsection{The corollaries}
\begin{proof}[Proof of Corollary~\ref{cor:iso}]
(b) The assumption implies $2r_1^2+2r_2^2\ge4r_1r_2r_3\cos\alpha$, and hence~\eqref{hypa}, since $r_3\ge1$.

(c) It suffices to consider~\eqref{hypa} for $\cos\alpha=1$, and $2(r_1-r_2)^2\ge4r_1r_2(r_3-1)$ implies it.

(a) By~\eqref{isoR} no lattice word is elliptic. We prove~\eqref{hyp}, using Proposition~\ref{prop:descent} below, which depends only on Lemma~\ref{lem:move}. If~\eqref{hyp} fails, then $r_1^2=r_2^2\ge r_3^2>M=\max(1+2\delta,q^2/\delta)$, and the two largest of the three numbers are equal. But by Proposition~\ref{prop:descent} the middle one lies strictly below the largest one, a contradiction.

So the group is a discrete embedding if and only if $w_B$ is not elliptic. If $f<0$, then $w_B$ is elliptic. If $f\ge0$, then the proof of Theorem~\ref{thm:main} used only this and that no lattice word is elliptic; so the group is a discrete embedding, and $w_B$ is not elliptic.
\end{proof}

\begin{proof}[Proof of Corollary~\ref{cor:zero}]
(a) If the group is a discrete embedding, then $w_B$ and the lattice words are not elliptic, so $f\ge0$ and $D_n\ge1$. Conversely, the proof of Theorem~\ref{thm:main} for $m_3=0$ uses only that $f\ge0$ and $D_n\ge1$ for all~$n$.

(b) and (c). For $r_1=r_2=r$ we have $D_n\ge r^2\ge1$, so the group is a discrete embedding if and only if $f\ge0$. With $\mathsf b=r^2$ and $u=\tau^2=4\delta=16\mathsf b\sin^2(\alpha/2)$ we have $v^2=64\mathsf b^2\sin^2\alpha=16\mathsf b u-u^2$, and inserting this in~\eqref{eq:f},
\[
\frac fu=32u^2+(256\mathsf b^2-320\mathsf b+52)\,u-64(\mathsf b-1).
\]
If $\mathsf b>1$, this polynomial is negative at $u=0$, so it has exactly one positive root, and $f\ge0$ if and only if $u$ is at least this root. Since
$(64\mathsf b^2-80\mathsf b+13)^2+512(\mathsf b-1)=(8\mathsf b-7)^3(8\mathsf b+1)$, the root is $16\mathsf b\sin^2(\alpha_B/2)$ with $\alpha_B$ as in~\eqref{eq:alphaB}; see also~\cite[Section~12]{Pra}. If $\mathsf b=1$, then $f/u=4u(8u-3)$, and $f\ge0$ if and only if $u\ge3/8$.
\end{proof}

\section{The statement (\ref{eq:naive}) fails for some \texorpdfstring{$m_3>0$}{m3>0}}\label{sec:fail}

In this section we also show that the bound $1+2\delta$ in~\eqref{hyp} cannot be replaced by a larger bound of the form $c_0+c_1\delta$ with constants $c_0\ge1$, $c_1\ge2$, if the alternative $q^2/\delta$ is kept. We use the groups in which two neighbours of the lattice are asymptotic to~$C_3$.

\begin{prop}\label{prop:sharp}
Let $m_1=m_2=0$, $m_3>0$ and $\delta>0$. Then no lattice word is elliptic. If $r_3^2>1+2\delta$, then $I_3I_1I_3I_2$ is elliptic, and the group is not a discrete embedding.
\end{prop}

\begin{proof}
The first statement is~\eqref{isoR} for $r=1$. By~\eqref{vieta} the triple $(I_3I_1I_3,I_2,I_3)$ has
\begin{equation}\label{sharp}
r_3'^2-1=1+2\delta-r_3^2 .
\end{equation}
So if $r_3^2>1+2\delta$, then $r_3'<1$. The mirrors of $I_3I_1I_3$ and $I_2$ intersect, and the product of these reflections, which has infinite order in $\Delta$, is elliptic or the identity.
\end{proof}

For example, let $\alpha=0$. Then $\delta=(r_3-1)^2$ and $r_3^2-1-2\delta=(r_3-1)(3-r_3)$, so $I_3I_1I_3I_2$ is elliptic for all $1<r_3<3$, although $f=4\delta(4\delta+4)^3>0$ and $w_B$ is loxodromic. For $r_3\to3$ the difference $r_3^2-(1+2\delta)$ tends to $0$ from above, while $\delta\to4$ and $q=0$. So Theorem~\ref{thm:main} becomes false if $1+2\delta$ in~\eqref{hyp} is replaced by $c_0+c_1\delta$ with constants $c_0\ge1$, $c_1\ge2$ and $(c_0,c_1)\ne(1,2)$.

\begin{remark}
In the notation of Section~\ref{ss:scale}, \eqref{sharp} says $r_3'^2-1=-(1-2z^2)\sinh^2(m_3/2)$, with the same factor $1-2z^2$ as in~\eqref{wall1}. But for some angles the word $w_B$ is already elliptic in the situation of Proposition~\ref{prop:sharp}, and then the proposition says nothing about Theorem~\ref{thm:main}. For
$z^2=\frac12$, for example, $e=p$, and~\eqref{admp} is an equality, because in the situation of Proposition~\ref{prop:sharp} the two neighbours $C_1$ and $C_2$ of the lattice are asymptotic to $C_3$. For $\chi=1$ this equality reduces to $(4k-1)(1-k)=0$. So $w_B$ is parabolic for $k=\frac14$, that is, for $t^2=\frac{125}{76}$, which is less than $4z^2=2$.
\end{remark}

\begin{example}\label{ex:fail}
Let $r_1^2=r_2^2=\frac54$, $r_3=2$ and $\alpha=0$. Then $\delta=\frac12$ and $q=0$. So $f=\hat\tau^2(\hat\tau^2+4)^3>0$ with $\hat\tau^2=4\delta=2$, and $w_B$ is loxodromic. By~\eqref{isoR} all lattice words are loxodromic. But for the triple $(I_3I_1I_3,I_2,I_3)$ we have, by~\eqref{vieta},
\[
r_3'^2=1+1+\bigl(\tfrac32\bigr)^2-4=\tfrac14 ,
\]
so $\tr(I_3I_1I_3I_2)=-1+4\cdot\frac14=0$. Hence $I_3I_1I_3I_2$ is regular elliptic of order three.

At $\alpha=0$ the three mirrors are the complexifications of geodesics of a real hyperbolic plane; see Figure~\ref{fig:shadow}(b). In the notation of Section~\ref{ss:scale}, $z^2=\frac16$ and $t=0$. They are the geodesics $|\zeta|=\sigma_0$, $|\zeta|=\sigma_1$ and $|\zeta-z|=1$, where
\[
\sigma_j^2=\tfrac56\,(2+\sqrt3)^{2j-1},\qquad j\in\Z ,
\]
describes the whole lattice. The geodesic $C_3$ separates $C_{\sigma_0}$ from $C_{\sigma_1}$. For the lattice words the numbers $R_j=\cosh^2(\frac12d(C_{\sigma_j},C_3))$ are $\frac54$ for $j=0,1$, and by~\eqref{vieta}, applied to three consecutive elements of the lattice, they satisfy $R_{j-1}+R_{j+1}=2+7(2R_j-1)$. This gives $\frac{45}4$ for $j=2$ and $\frac{605}4$ for $j=3$. If we choose $C_1=C_{\sigma_2}$ and
$C_2=C_{\sigma_3}$ as the first two mirrors, we get the triangle with
\[
r_1^2=\tfrac{605}4,\qquad r_2^2=\tfrac{45}4,\qquad r_3^2=4,\qquad\alpha=0,
\]
with $(m_1,m_2,m_3)\approx(6.40,3.76,2.63)$, whose smallest distance is $m_3$.
\end{example}

\begin{proof}[Proof of Theorem~\ref{thm:fail}]
Consider triangles near the last one of Example~\ref{ex:fail}. That $w_B$ is loxodromic and that a given word is regular elliptic are open conditions. As $j\to\pm\infty$ the numbers
$|a+\sigma_j^2|^2/(4\sigma_j^2)=\cosh^2(\frac12d(C_{\sigma_j},C_3))$ tend to infinity, locally uniformly in the parameters; so all lattice words remain loxodromic for nearby parameters. Hence the example persists on an open set of parameters $(m_1,m_2,m_3,\alpha)$ with $\alpha\ge0$, which contains points with $\alpha>0$. By Section~\ref{sec:setting} the group is not a discrete embedding.
\end{proof}

\begin{remark}
For $\alpha=0$ the example is a statement about the reflections in three pairwise disjoint geodesics of a real hyperbolic plane.
The words of even length form a subgroup of index two, generated by the hyperbolic elements $I_3I_1$ and $I_3I_2$, whose axes are both orthogonal to $C_3$ and hence disjoint.
The discreteness algorithm of Gilman and Maskit~\cite{GiM} applies to such pairs of
generators.
So for $\alpha=0$ the failure of~\eqref{eq:naive} belongs to the classical theory of two-generator Fuchsian groups.
\end{remark}

\section{Descent and classification}\label{sec:descent}

Let $\mathsf A\le\mathsf B\le\mathsf C$ be the numbers $r_1^2,r_2^2,r_3^2$ of a triple in increasing order. By~\eqref{eq:dq}, $2\mathcal T=\mathsf A+\mathsf B+\mathsf C-1-\delta$ and $\mathcal T^2+q^2=\mathsf A\mathsf B\mathsf C$. So $\mathsf C$ is a root of the quadratic polynomial
\begin{equation}\label{quad}
\mathcal Q(X)=(X+\mathsf A+\mathsf B-1-\delta)^2+4q^2-4\mathsf A\mathsf BX .
\end{equation}
The move that changes the largest side does not change $\mathsf A$, $\mathsf B$, $\delta$ and $q$. So it replaces $\mathsf C$ by the other root, which we denote by~$\mathsf C'$.

\begin{prop}\label{prop:descent}
Let $\delta>0$ and $M=\max(1+2\delta,q^2/\delta)$, and suppose that $M\le\mathsf A\le\mathsf B\le\mathsf C$. Then
\[
\mathsf C'<\mathsf B<\mathsf C\qquad\text{and}\qquad\mathsf C-\mathsf C'\ge8\delta(1+2\delta).
\]
\end{prop}

\begin{proof}
The sum of the roots of $\mathcal Q$ is $4\mathsf A\mathsf B-2(\mathsf A+\mathsf B-1-\delta)$, which agrees with~\eqref{vieta}; so $\mathsf C'$ is indeed the value after the move. Put $\omega=\mathsf A-1\ge2\delta$. By assumption $q^2\le\mathsf A\delta=(1+\omega)\delta$. Hence
\begin{align*}
\mathcal Q(\mathsf B)&\le(2\mathsf B+\omega-\delta)^2+4(1+\omega)\delta-4(1+\omega)\mathsf B^2\\
&=-4\omega\mathsf B^2+4(\omega-\delta)\mathsf B+(\omega-\delta)^2+4(1+\omega)\delta .
\end{align*}
The right side decreases in $\mathsf B$ for $\mathsf B\ge1+\omega$, and at $\mathsf B=1+\omega$ it is $-4\omega^2(1+\omega)+(\omega-\delta)^2<0$. So $\mathcal Q(\mathsf B)<0$, and $\mathsf B$ lies strictly between the two roots of $\mathcal Q$. As $\mathsf C\ge\mathsf B$, this gives $\mathsf C'<\mathsf B<\mathsf C$.

From the discriminant of $\mathcal Q$ we get
\[
\tfrac1{16}(\mathsf C-\mathsf C')^2=\mathsf A^2\mathsf B^2-\mathsf A\mathsf B(\mathsf A+\mathsf B-1-\delta)-q^2\ge\mathsf A(\mathsf B-1)(\omega\mathsf B+\delta)\ge\omega^2\mathsf A^2,
\]
and $\omega\mathsf A\ge2\delta(1+2\delta)$.
\end{proof}

\begin{proof}[Proof of Theorem~\ref{thm:class}]
By Lemma~\ref{lem:move}, $\delta$, $q$ and $M$ are the same for all triples that occur, and $M>1$. As long as all $r_j^2>M$, Proposition~\ref{prop:descent} says that the
prescribed move strictly decreases the side that it changes. The two moves that change this side give the same new side, by Lemma~\ref{lem:farey}(c). It decreases $r_1^2+r_2^2+r_3^2$ by at least $8\delta(1+2\delta)$. As this sum stays positive, the number of moves is at most its initial value divided by $8\delta(1+2\delta)$, and the algorithm ends.

At the end some $r_j^2\le M$. If one of the three numbers $r_i$ is less than $1$, then the two corresponding mirrors intersect, and the product of the two reflections, which has infinite order in $\Delta$, is elliptic. So the group is not a discrete embedding. Otherwise $r_i\ge1$ for all three indices, and we may take the side with $r_j^2\le M$ as the third one, since all statements are symmetric in the three sides (by Lemma~\ref{lem:move} and because the conjugacy class of $w_B$ up to inversion does not depend on the order of the generators). After a complex conjugation, if necessary, the angular invariant lies in $[0,\pi]$ (see the remark after Lemma~\ref{lem:move}), and Theorem~\ref{thm:main} applies.

It remains to prove the first statement. The products $xy$ and $w_B$ have infinite order in $\Delta$, so they are non-elliptic for a discrete embedding. Conversely, suppose they are all non-elliptic. Then the algorithm ends with a triple in which all $r_i\ge1$. The lattice words for a side of this triple are products of two members of triples obtained by further moves, namely by conjugating the first two generators alternately by each other. So they are non-elliptic, and the group is a discrete embedding by Theorem~\ref{thm:main}.
\end{proof}

\begin{lemma}[Sides and the Farey tessellation]\label{lem:farey}
Let $\Delta^+\subset\Delta$ be the subgroup of words of even length. It is free with basis $x_1x_2,x_2x_3$, and we identify $H_1(\Delta^+;\Z)$ with $\Z^2$ by this basis.
\begin{enumerate}[label=\textup{(\alph*)}]
\item For every triple $(x,y,z)$ obtained from $(x_1,x_2,x_3)$ by moves, $xy,yz$ is a basis of $\Delta^+$. The sides of the triple are conjugacy classes, up to inversion, of primitive elements of $\Delta^+$, and their homology classes, up to sign, are $u,v,u+v$, where $u,v$ are the classes of $xy,yz$. They are the vertices of a triangle of the Farey tessellation.
\item A side is determined by its homology class up to sign. So the set of sides of a triple determines its Farey triangle, and conversely.
\item Let $a,b$ be two members of a triple and $c$ the third. The moves $a\mapsto cac$ and $b\mapsto cbc$ both keep the sides of $ac$ and $bc$ and replace the side of $ab$ by the side of $(cac)b$, which is also that of $a(cbc)$. If $\alpha,\beta$ are the classes of $ac,bc$, the old side has the class $\alpha-\beta$ and the new side the class $\alpha+\beta$, up to sign. So on sets of sides the moves act as the steps between adjacent triangles of the Farey tessellation.
\item Every primitive homology class, up to sign, is the class of a side of a triple obtained by moves. Moreover, for every triple $\tau$ obtained by moves there is a sequence of moves from $(x_1,x_2,x_3)$ to a triple with the same sides as $\tau$ in which no move replaces the side created by the preceding move.
\end{enumerate}
\end{lemma}

\begin{proof}
(a) Each move is induced by an automorphism of $\Delta$ that preserves the parity of words, for example $x\mapsto yxy$, $y\mapsto y$, $z\mapsto z$. So $(x,y,z)$ freely generates $\Delta$, and the even words in $x,y,z$ form the subgroup $\Delta^+$, which is free with basis $xy,yz$. As $xz=(xy)(yz)$, the three sides have the classes $u,v,u+v$, and $\det(u,v)=\pm1$.

(b) Conjugation by $x_2$ inverts $x_1x_2$ and $x_2x_3$, so conjugation by an element of odd length acts on $H_1(\Delta^+;\Z)$ as $-1$, and conjugation by an element of $\Delta^+$ acts trivially. So the homology class, up to sign, of an element of $\Delta^+$ depends only on its side. By Nielsen's theorem, two primitive elements of a free group of rank two with the same homology class are conjugate; see~\cite{OZ}. The three sides of a triple have the three different classes $\pm u,\pm v,\pm(u+v)$.

(c) As $c^2=1$, we have $c\,(acbc)\,c=cacb$, so $(cac)b$ and $a(cbc)$ are conjugate. The new triple $(cac,b,c)$ has the products $(cac)c=ca=(ac)^{-1}$ and $bc$, and the third product $(cac)b=(ca)(cb)=(ac)^{-1}(bc)^{-1}$. The old side is $ab=(ac)(bc)^{-1}$. The two Farey triangles that contain the edge $\{\alpha,\beta\}$ have the third vertices $\alpha-\beta$ and $\alpha+\beta$.

(d) The dual graph of the Farey tessellation is a tree, and every primitive homology class is a vertex of some triangle. By~(b) and~(c), from every triple a move leads to each of the three adjacent triangles. Follow the shortest path in the tree from the triangle of $(x_1,x_2,x_3)$ to that of $\tau$, realising each step by a move. A move that replaces the side created by the preceding move returns, by~(c), to the preceding triangle, which does not happen on a shortest path in a tree.
\end{proof}

\begin{remark}[The one-holed torus]\label{rem:torus}
Identify $\Delta^+$ with the fundamental group of a one-holed torus, taking the basis curves $x_1x_2,x_2x_3$ to intersect once. Conjugation by $x_2$ inverts both generators and induces the elliptic involution, so $\Delta$ is the orbifold fundamental group of the quotient by this involution. Unoriented essential simple closed curves other than the boundary correspond to primitive homology classes up to sign, so by Lemma~\ref{lem:farey} the sides are exactly these simple closed curves. The boundary curve is represented by $(I_1I_2I_3)^2=w_B^2$. As $w_B^2$ is elliptic or the identity if $w_B$ is elliptic, and $w_B$ is elliptic if $w_B^2$ is, the first statement of Theorem~\ref{thm:class} is equivalent to its formulation in terms of the one-holed torus given after it in the introduction. The numbers $\delta$ and $q$ determine the trace of $w_B$, so the descent takes place on a relative character variety. For the side $r_3$ the lattice words correspond to the curves that intersect the curve of $D$ once.
\end{remark}

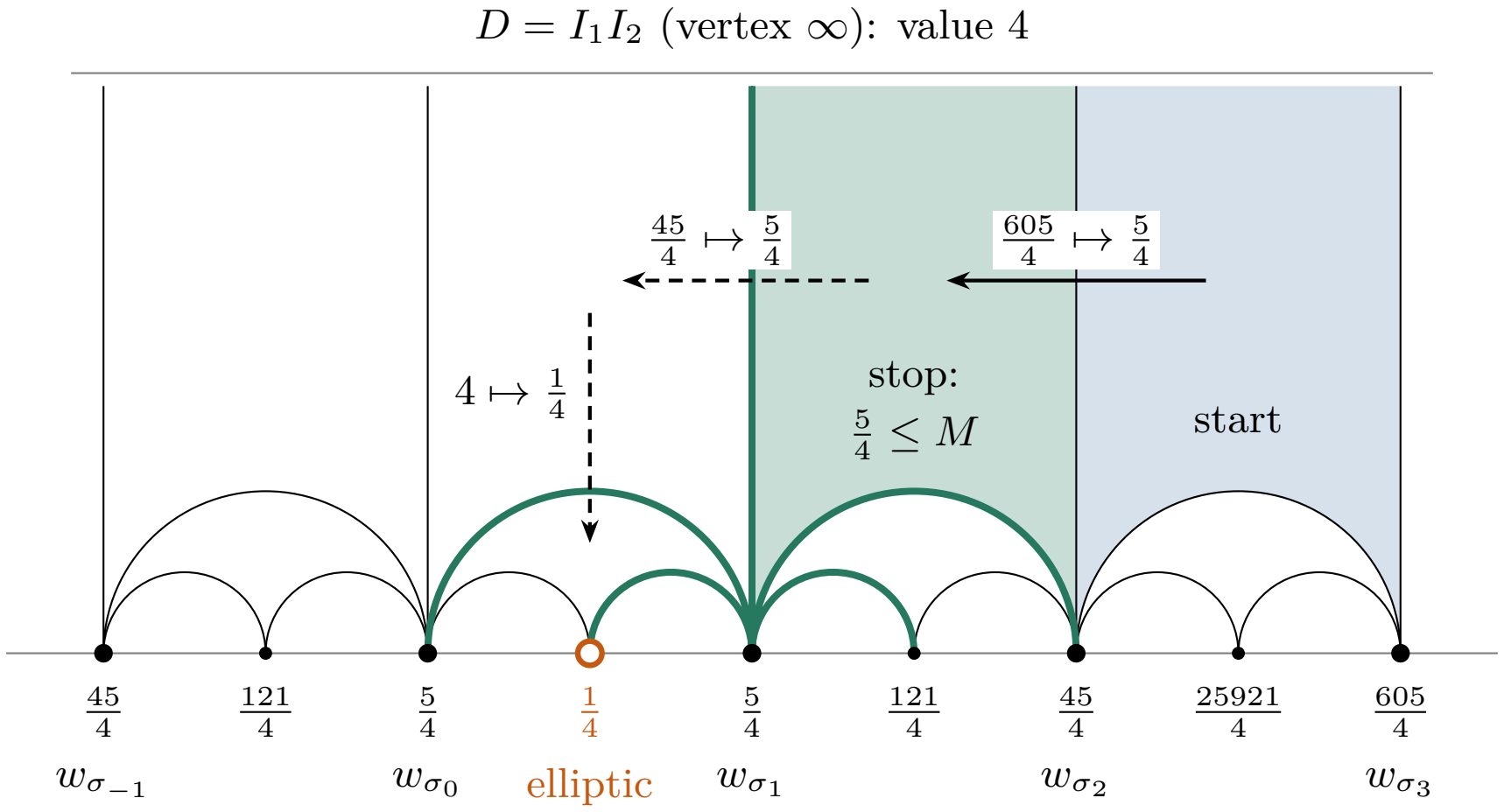
\begin{figure}[htbp]
\centering
\begin{tikzpicture}[x=2.45cm,y=2.45cm,figtext]
  \fill[figblue!18] (2,0) arc[start angle=180,end angle=0,radius=.5] -- (3,1.75) -- (2,1.75) -- cycle;
  \fill[figgreen!25] (1,0) arc[start angle=180,end angle=0,radius=.5] -- (2,1.75) -- (1,1.75) -- cycle;
  \foreach \n in {-1,2,3} \draw (\n,0) -- (\n,1.75);
  \foreach \n in {0,1} \draw (\n,0) -- (\n,1.75);
  \foreach \n in {-1,0,1,2} {
    \draw (\n,0) arc[start angle=180,end angle=0,radius=.5];
    \draw (\n,0) arc[start angle=180,end angle=0,radius=.25];
    \draw (\n+.5,0) arc[start angle=180,end angle=0,radius=.25];}
  \draw[figgreen,line width=1.5pt] (1,0) -- (1,1.75)
    (0,0) arc[start angle=180,end angle=0,radius=.5]
    (1,0) arc[start angle=180,end angle=0,radius=.5]
    (.5,0) arc[start angle=180,end angle=0,radius=.25]
    (1,0) arc[start angle=180,end angle=0,radius=.25];
  \draw[black!50] (-1.3,0) -- (3.3,0);
  \node at (1,1.93) {$D=I_1I_2$ (vertex $\infty$): value $4$};
  \draw[black!50] (-1.1,1.79) -- (3.1,1.79);
  \draw[move] (2.4,1.15) -- node[above,pos=.5,fill=white,inner sep=1pt,yshift=2pt]
    {$\frac{605}4\mapsto\frac54$} (1.6,1.15);
  \node[align=center] at (2.5,.72) {start};
  \node[align=center] at (1.5,.75) {stop:\\$\frac54\le M$};
  \draw[move,densely dashed] (1.36,1.15) -- node[above,pos=.62,fill=white,inner sep=1pt,yshift=2pt]
    {$\frac{45}4\mapsto\frac54$} (.6,1.15);
  \draw[move,densely dashed] (.5,1.05) -- node[left,pos=.35] {$4\mapsto\frac14$} (.5,.34);
  \foreach \n/\v in {-1/\frac{45}4,0/\frac54,1/\frac54,2/\frac{45}4,3/\frac{605}4} {
    \fill (\n,0) circle[radius=2pt];
    \node[anchor=north] at (\n,-.05) {$\v$};
    \node[anchor=north] at (\n,-.3) {$w_{\sigma_{\n}}$};}
  \filldraw[fill=white,draw=figorange,line width=1.2pt] (.5,0) circle[radius=2.6pt];
  \node[figorange,anchor=north] at (.5,-.05) {$\frac14$};
  \node[figorange,anchor=north] at (.5,-.3) {elliptic};
  \foreach \x in {-.5,1.5} {\fill (\x,0) circle[radius=1.4pt];
    \node[anchor=north] at (\x,-.05) {$\frac{121}4$};}
  \fill (2.5,0) circle[radius=1.4pt];
  \node[anchor=north] at (2.5,-.05) {$\frac{25921}4$};
\end{tikzpicture}
\caption{The descent for the last triangle of Example~\ref{ex:fail}, on the Farey tessellation in the upper
half-plane. The vertices are the sides, marked with their values. A triangle is the set of sides of a triple, and a
move crosses an edge. The lattice words $w_{\sigma_n}$ are the neighbours of the vertex~$\infty$. All of them are
loxodromic. The elliptic side $I_3I(\sigma_0)I_3I(\sigma_1)$, with the value $\frac14<1$, is not among
them, because it lies behind the edge from $0$ to~$1$. The algorithm starts at the
triangle with the values $4,\frac{45}4,\frac{605}4$ and stops after one move (solid arrow). The elliptic side is a
neighbour of the vertex $1$, which has the value $\frac54\le M=2$ (thick edges), so Theorem~\ref{thm:main}, applied to this vertex, detects it.
The dashed arrows are two further moves that reach it.}
\label{fig:farey}
\end{figure}

\begin{remark}\label{rem:worked}
For the last triangle of Example~\ref{ex:fail} we have $\delta=\frac12$, $q=0$ and $M=2$, and the algorithm stops after one move, at the triple $(I(\sigma_2),I(\sigma_1),I_3)$, because $C_{\sigma_1}$ and $C_3$ have $r_j^2=\frac54\le M$. As $I(\sigma_0)=I(\sigma_1)I(\sigma_2)I(\sigma_1)$, the word $I_3I(\sigma_0)I_3I(\sigma_1)$ is conjugate to $(I(\sigma_1)I_3)^2I(\sigma_1)\cdot I(\sigma_2)$, a lattice word for the dihedral group $\langle I(\sigma_1),I_3\rangle$. So Theorem~\ref{thm:main}, applied to this side, detects it. Figure~\ref{fig:farey} shows this in the Farey tessellation.
\end{remark}

\section{Convex cocompactness}\label{sec:cc}

\subsection{Ping-pong with disjoint closures}
We use the convergence property: every sequence of distinct elements of a discrete subgroup of $\PU$ has a subsequence $(g_j)$ and points $x_+,x_-\in\bCH$ with
$g_j\to x_+$ locally uniformly on $(\CH\cup\bCH)\setminus\{x_-\}$ and $g_j^{-1}\to x_-$ locally uniformly on $(\CH\cup\bCH)\setminus\{x_+\}$. We call $x_+$ the attracting and $x_-$ the repelling point.

\begin{prop}\label{prop:cc}
Let $U\subset\bCH$ be a non-empty open set with $U\cap I_3U=\varnothing$, and put $\Uh=\bCH\setminus I_3U$. If
\begin{equation}\label{goal}
\Uh\cap h\Uh=\varnothing\qquad\text{for all }h\in\Gz\setminus\{1\},
\end{equation}
then the triangle group $\Gamma$ is a convex cocompact discrete embedding.
\end{prop}

\begin{proof}
The set $\Uh$ is closed and contains $U$, and $I_3(\bCH\setminus U)=\Uh$. For $h\in\Gz\setminus\{1\}$, \eqref{goal} gives $hU\subset\bCH\setminus\Uh=I_3U$ and $h\Uh\subset\bCH\setminus U$. So $I_3hU\subset U$, and $\Gamma$ is a discrete embedding by Theorem~\ref{thm:disc}.
The limit set of $\Gz$ is $\Lambda_0=\{o,\infty\}$. As $D$ fixes these points, \eqref{goal} for $h=D$ shows that they are not in $\Uh$. Let $\Lambda$ be the limit set of $\Gamma$, and put
\[
\Xi=\Uh\setminus U,\qquad Y_0=\bigcup_{h\in\Gz\setminus\{1\}}h\Uh .
\]
The group $\Gz$ acts properly discontinuously on $\bCH\setminus\Lambda_0$, and $\Uh$ is a compact subset of it. So $\overline{Y_0}\subset Y_0\cup\Lambda_0$, and $\overline{Y_0}\cap\Uh=\varnothing$.
The disjoint non-empty open sets $U$ and $I_3U$ have the complement $\Xi$ in $\bCH\cong S^3$. So $\Xi$ is infinite, since the complement of a finite set in $S^3$ is connected. Moreover $I_3\Xi=\Xi$, and no point of $\Xi$ lies in a set $hU$, $h\in\Gz$.

\emph{Step 0: words.} Let $y\in\bCH$ lie in no set $hU$, $h\in\Gz$, and let $g=h_1I_3h_2I_3\cdots h_kI_3h_{k+1}$ with $k\ge1$, $h_i\in\Gz$, and $h_i\ne1$ for $2\le i\le k$. Then $g(y)\in h_1\Uh$. Indeed, $h_{k+1}(y)\notin U$, so $I_3h_{k+1}(y)\in\Uh$. If $k\ge2$, then $h_kI_3h_{k+1}(y)\in h_k\Uh\subset\bCH\setminus U$, so its image under $I_3$ is in $\Uh$, and so on.

\emph{Step 1: $\Lambda\subset\Uh\cup Y_0\cup\Lambda_0$ and $\Lambda\cap\Xi=\varnothing$.} Let $x\in\Lambda$. There are distinct $g_j\in\Gamma$ with $g_j(p_0)\to x$ for a point $p_0\in\CH$. We may assume that $(g_j)$ has an attracting point, which is $x$, and a repelling point $x_-$. If infinitely many $g_j$ are in $\Gz$, then $x\in\Lambda_0$, and $x\notin\Xi$. Otherwise we may assume that all $g_j$ are words as in Step~0, with first letters $h_{1,j}$. Choose $y\in\Xi$ with $y\ne x_-$. Then $g_j(y)\in h_{1,j}\Uh$ and $g_j(y)\to x$, so $x\in\Uh\cup\overline{Y_0}$, which proves the first claim.
Suppose that $x\in\Xi$. As $x\notin\overline{Y_0}$, we have $h_{1,j}=1$ for large $j$. Then $g_j=I_3g_j'$, where $g_j'$ begins with a letter $h\ne1$ of $\Gz$, except for at most one~$j$ with $g_j'=1$. By Step~0, or because $g_j'\in\Gz\setminus\{1\}$ and $y\in\Uh$, we have $g_j'(y)\in Y_0$. So $I_3x=\lim g_j'(y)\in\overline{Y_0}$, in contradiction to $I_3x\in\Xi\subset\Uh$.

\emph{Step 2: coding.} The points of $\Gamma\Lambda_0$ are fixed points of loxodromic elements and hence conical limit points. Let $x\in\Lambda\setminus\Gamma\Lambda_0$. By Step~1 and the invariance of $\Lambda$, a point of $\Lambda\setminus\Gamma\Lambda_0$ that is not in $U$ lies in $hU$ for some $h\in\Gz\setminus\{1\}$. If $x\in U$, we replace $x$ by $I_3x\in I_3U=\bCH\setminus\Uh$. So we may assume $x\in h_1U$ with $h_1\ne1$. Then $I_3h_1^{-1}x\in I_3U$ is not in $U$, so it lies in $h_2U$ with $h_2\ne1$, and so on. We obtain $h_1,h_2,\ldots\in\Gz\setminus\{1\}$ with
\[
\varphi_k^{-1}(x)\in U,\qquad\varphi_k=h_1I_3h_2I_3\cdots I_3h_k,\qquad k\ge1 .
\]

\emph{Step 3: conical points.}
The $\varphi_k$ are reduced words of different lengths, hence distinct.
Pass to a subsequence with an attracting point $x_+$ and a repelling point $x_-$, and choose $y\in\Xi$ with $y\ne x_+$.
For $k\ge2$, Step~0 gives $\varphi_k^{-1}(y)\in h_k^{-1}\Uh\subset Y_0$.
As $\varphi_k^{-1}(y)\to x_-$, we get $x_-\in\overline{Y_0}$, and so $x_-\notin\Uh$. Hence $\varphi_k\to x_+$ uniformly on the compact set $\Uh$, and $x\in\varphi_k(\Uh)$ gives $x=x_+$.
Now $\varphi_k^{-1}(x)\in\Uh$ and $\varphi_k^{-1}(y)\in\overline{Y_0}$ for $k\ge2$.
The geodesics with one end point in $\Uh$ and the other in the disjoint compact set $\overline{Y_0}$ all pass within a bounded distance $C$ of a fixed point $p_0\in\CH$.
So the geodesic from $y$ to $x$ passes within $C$ of all points $\varphi_k(p_0)$, and these converge to $x$.
This means that $x$ is a conical limit point.

So all limit points of $\Gamma$ are conical, and $\Gamma$ is geometrically finite by Bowditch~\cite{Bow-gf}.
The fixed point of a parabolic element is not a conical limit point, so $\Gamma$ contains no parabolic elements.
A geometrically finite group without parabolic elements is convex cocompact.
\end{proof}

\subsection{Proof of Theorem~\ref{thm:ccmain}(a)}
A convex cocompact group contains no parabolic elements, and in a discrete embedding no element of infinite order in $\Delta$ is elliptic. As $w_B$ and the $w_\sigma$ have infinite order in $\Delta$, the condition is necessary.

Now let~\eqref{hyp} hold, and let $w_B$ and all $w_\sigma$ be loxodromic. Then $\chi>1$ in the notation of Section~\ref{sec:par}. If $t<2z$, $p\le2/9$ and~\eqref{shortest} does not hold, we change the side by Lemma~\ref{lem:side}. This changes neither the group nor $\delta$ and $q$, and $w_B$ only up to conjugation and inversion. All old $R(\sigma)$ are greater than $1$, so the new third side has a value $\mathsf A>1$. It is less than $r_3^2\le1+2\delta$, so~\eqref{hyp} still holds. The new lattice words have values at least $\mathsf A>1$, so they are loxodromic. Hence we may assume that~\eqref{shortest} holds if $t<2z$ and $p\le2/9$. Then~\eqref{admshort} holds by Lemma~\ref{lem:short}(i).

Let $\bar\cS=\{|w-w_0|\le2z\}$ be the closed shadow. For $w=-\sigma^2$ we have $|w-w_0|^2-4z^2=|a+\sigma^2|^2-4\sigma^2$, and $|a+\sigma^2|/(2\sigma)$ is $\cosh$ of half the distance of $C_\sigma$ and $C_3$ if it is at least~$1$. So
\begin{equation}\label{lat}
-\sigma^2\notin\bar\cS\qquad(\sigma\in\Sig).
\end{equation}
We construct a set $U$ that satisfies the conditions of Proposition~\ref{prop:cc}. By Section~\ref{ss:scale}, \eqref{hyp} means $z\ge1/\sqrt2$ or $t\ge2z$, and we distinguish the same cases as in the proof of Theorem~\ref{thm:main}.

\smallskip
\emph{Case 1: $t<2z$, $z\ge1/\sqrt2$ and $p>2/9$.} We take $U=B=\{|\langle u,I_3e_2\rangle|<|\langle u,e_2\rangle|\}$ from Section~\ref{sec:tube}. Then $\Uh=\{|\langle u,I_3e_2\rangle|\le|\langle u,e_2\rangle|\}$, and the proof of Proposition~\ref{prop:tube} shows $D^n\Uh\cap\Uh=\varnothing$ for $n\ne0$. (By Remark~\ref{rem:fpos}, $w_B$ is loxodromic in this range anyway.) By~\eqref{wall2}, $H\le H\circ I_3$ on $\Uh$, and $H+H\circ I_3\le0$ by Lemma~\ref{lem:walls}. So
\begin{equation}\label{inshadow}
\{H\le H\circ I_3\}\subset\{H\le0\}=\Pi^{-1}(\bar\cS).
\end{equation}
The only possible ideal point of the closed disc $\bar\cS\subset\bar L_0$
is $w=it$, and it occurs exactly when $z=1$. Suppose that $w$ and $I(\sigma) w$ are both in $\bar\cS$. They are not ideal, since otherwise they would be two different ideal points. So $-\sigma^2$ is the midpoint of the segment between them, or equal to both, and lies in $\bar\cS$ because discs are convex. This contradicts~\eqref{lat}. So $I(\sigma)\bar\cS\cap\bar\cS=\varnothing$, and $I(\sigma)\Uh\cap\Uh=\varnothing$.

\smallskip
\emph{Case 2: $t\ge2z$, or $t<2z$, $z\ge1/\sqrt2$ and $p\le2/9$.} As $\chi>1$, conditions (A), (B) and (C) of Proposition~\ref{prop:red} hold by Propositions~\ref{prop:A}, \ref{prop:B}, \ref{prop:Cw} and~\ref{prop:Cr}, and $a\ne0$, as explained in Section~\ref{sec:proofs}; let $F$ and $K$ be as in Lemma~\ref{lem:K}. The wedge $\cW$ has a wall in common with its image under~$D$, so~\eqref{goal} may fail for the region of Proposition~\ref{prop:red}. We therefore make the wedge slightly narrower.

\emph{The narrower wedge.} Let $\|u\|^2=|u_1|^2+|u_2|^2+|u_3|^2$. For $\eps\ge0$ let
\[
\cW_\eps=\{N<-\eps\|\cdot\|^2,\ N\circ g_D>\eps\|\cdot\|^2\},\qquad\widehat\cW_\eps=\{N\le-\eps\|\cdot\|^2,\ N\circ g_D\ge\eps\|\cdot\|^2\},
\]
subsets of $\bCH$ that are open and closed, respectively. Thus $\cW_0=\cW$. Put $\mathcal O_\eps=\bCH\setminus\widehat\cW_\eps$ and $Z_\eps=I_3(\bCH\setminus\cW_\eps)$. So $\mathcal O_\eps$ is open, $Z_\eps$ is compact and $I_3\mathcal O_\eps\subset Z_\eps$.

\emph{Claim: $Z_\eps\subset\cW_\eps\cap K$ for all sufficiently small $\eps>0$.} First let $\eps=0$. By (C), $Z_0=I_3\cW^c\subset K$. We show $Z_0\subset\cW$. Let $N(x)\ge0$. By (B), $N(I_3x)<-N(x)\le0$. By Step~1 of the proof of Proposition~\ref{prop:red},
\[
N(g_DI_3x)\ge\rho^{-2}N(x)+\kappa_0(\rho^2-\rho^{-2})|\langle x,v_-\rangle|^2\ge0 .
\]
If this is an equality, then $\langle x,v_-\rangle=0$ and $N(x)=0$, so also $\langle x,v_+\rangle=0$. But the orthogonal complement of the two different null vectors $v_+,v_-$ is positive, and $x$ is null. So $N(g_DI_3x)>0$, and $I_3x\in\cW$. As $\cW^c=\{N\ge0\}\cup\iota\{N\ge0\}$, and $\iota$ commutes with $I_3$ and preserves $\cW$, we get $Z_0\subset\cW$.

Now let $\eps$ decrease to $0$. The compact sets $Z_\eps$ decrease, with intersection $Z_0$, and the open sets $\cW_\eps\cap K$ increase, with union $\cW\cap K\supset Z_0$. So there is $\eps_0>0$ with $Z_0\subset\cW_{\eps_0}\cap K$, and then $\eps_1\in(0,\eps_0]$ with $Z_\eps\subset\cW_{\eps_0}\cap K\subset\cW_\eps\cap K$ for $\eps\le\eps_1$. This proves the claim. We fix such an $\eps>0$.

\emph{The region.} Let $B=\{F<F\circ I_3\}$ and
\[
U=(B\cap\cW_\eps)\cup I_3\mathcal O_\eps .
\]
This set is open and non-empty. ($\mathcal O_\eps\ne\varnothing$, because otherwise $N\le-\eps\|\cdot\|^2$ and $N\circ g_D\ge\eps\|\cdot\|^2$ on $\bCH$, which is impossible at a point $g_Du$ or~$u$.) We have $I_3U=(I_3B\cap I_3\cW_\eps)\cup\mathcal O_\eps$. The sets $B$ and $I_3B$ are disjoint; $\cW_\eps\cap\mathcal O_\eps=\varnothing$, and hence also $I_3\cW_\eps\cap I_3\mathcal O_\eps=\varnothing$; and $I_3\mathcal O_\eps\subset\cW_\eps$ is disjoint from $\mathcal O_\eps$. So $U\cap I_3U=\varnothing$. Moreover, a point is in $\Uh=\bCH\setminus I_3U$ if and only if it is not in $\mathcal O_\eps$ and is not in both $I_3B$ and $I_3\cW_\eps$. Hence
\begin{equation}\label{Uhat}
\Uh=\widehat\cW_\eps\cap(\{F\le F\circ I_3\}\cup Z_\eps).
\end{equation}

\emph{\eqref{goal} for $h=D^n$.} It is enough to consider $n\ge1$. Let $y\in\widehat\cW_\eps$. By (A), $N$ increases along the orbits of $g_D$, so $N(g_D^ny)\ge N(g_Dy)\ge\eps\|y\|^2>0$, whereas $N<0$ on $\widehat\cW_\eps$. So $D^n\widehat\cW_\eps\cap\widehat\cW_\eps=\varnothing$.

\emph{\eqref{goal} for $h=I(\sigma)$, separated case.} Let $t\ge2z$, so that $F=-T$ and $K=\{T>0\}$. By Lemma~\ref{lem:walls}, $T+T\circ I_3\ge0$, and $T\ge T\circ I_3$ on $\{F\le F\circ I_3\}$; so $T\ge0$ on this set. Let $u$ be a point of it with $T(u)=0$. Then $T(I_3u)\le T(u)=0$ and $T(I_3u)\ge-T(u)=0$, so $T(I_3u)=0$, and $u$ is a null vector on which the form $M=T+T\circ I_3+\frac t2J$ vanishes. By the proof of Lemma~\ref{lem:walls}, $M$ is positive semidefinite; it is $3t>0$ at $c_3$, and on $c_3^\perp$ it is
\[
\frac t{4z^2}|L|^2+2\Im(L\bar u_3)+t|u_3|^2,\qquad L=u_1-w_0u_3 .
\]
If $t>2z$, this is positive definite, and there is no such~$u$. If $t=2z$, it is equal to $\frac1{2z}|L+2izu_3|^2$. So $u\in c_3^\perp$ and $L=-2izu_3$, which determines one point $u=p_0$, with $u_1/u_3=w_0-2iz=-(1+z^2)$. Therefore
\[
\Uh\subset K\ \ (t>2z),\qquad\Uh\subset K\cup\{p_0\}\ \ (t=2z).
\]
As $T\circ I(\sigma)=-T$, we get $I(\sigma)\Uh\cap\Uh=\varnothing$ if $t>2z$. If $t=2z$, then $I(\sigma)\Uh\cap\Uh$ is contained in $\{T=0\}$ and hence in $\{I(\sigma) p_0\}\cap\{p_0\}$. If $I(\sigma) p_0=p_0$, then the half-turn $I(\sigma)$ of $L_0$ fixes $\Pi(p_0)=-(1+z^2)$, so $\sigma^2=1+z^2$. But $-(1+z^2)$ has distance $t=2z$ from $w_0$ and lies in $\bar\cS$, in contradiction to~\eqref{lat}.

\emph{\eqref{goal} for $h=I(\sigma)$, crossing case.} Let $t<2z$, $z\ge1/\sqrt2$, so that $F=H$ and $K=\Pi^{-1}(P_+\cap P_-)$. By~\eqref{inshadow}, $\{F\le F\circ I_3\}\subset\Pi^{-1}(\bar\cS)$, and $\bar\cS$ is contained in the closures $\bar P_\pm$ of $P_\pm$ in $\bar L_0$, which include the ideal end points. So $\Uh\subset\Pi^{-1}(\bar P_+\cap\bar P_-)$. By~\eqref{lat} and~\eqref{xpm}, $\sigma^2>x_+$ or $\sigma^2<x_-$. Let $\sigma^2>x_+$; the other case is the same with $P_-$. The geodesic $\partial P_+$ meets the axis of $D$ only at $-x_+$, and $P_+$ meets it in $(-x_+,0)$. So $-\sigma^2\notin\bar P_+$. The geodesic through $-\sigma^2$ that is orthogonal to the perpendicular from $-\sigma^2$ to $\partial P_+$ is ultra-parallel to $\partial P_+$. So it bounds an open half-plane $P\supset\bar P_+$ of $\bar L_0$. The half-turn $I(\sigma)$ maps $P$ onto the opposite open half-plane. Hence $I(\sigma)\bar P_+\cap\bar P_+=\varnothing$, and $I(\sigma)\Uh\cap\Uh=\varnothing$.

This proves~\eqref{goal}, and Proposition~\ref{prop:cc} completes the proof.\qed

\subsection{Proof of Theorem~\ref{thm:ccmain}(b) and (c)}
(b) By the proof of Corollary~\ref{cor:iso}(a), \eqref{hyp} holds. By~\eqref{isoR}, $R_n\ge r_1^2\ge r_3^2>1$ for all~$n$. So all lattice words are loxodromic, and (b) follows from~(a).

(c) The condition is necessary, as in~(a). Suppose that it holds. The algorithm of Theorem~\ref{thm:class} ends with a triple for which some $r_j^2\le M$. The moves change neither $\delta$ nor $q$, nor the group, nor the conjugacy class of $w_B$ up to inversion. All three products of two members of this triple are loxodromic, so all $r_i>1$. We take the side with $r_j^2\le M$ as the third one. As in the proof of Theorem~\ref{thm:class}, the lattice words of this side are products of two members of triples obtained by further moves. So they are loxodromic, and (a) applies.\qed

\begin{remark}
The boundary curve of the one-holed torus is represented by $w_B^2$ (Remark~\ref{rem:torus}), which is loxodromic if and only if $w_B$ is. We do not consider here the discrete embeddings for which $w_B$ or a simple closed curve is parabolic.
\end{remark}

\section{The trace of \texorpdfstring{$w_B$}{wB} and the critical angle}\label{sec:crit}
Recall that we identify sides up to conjugation in $\Delta$ and inversion.
For a pair of normalised polar vectors $c,c'$ the value of the side is
$|\langle c,c'\rangle|^2$. So a side is elliptic, parabolic or loxodromic according as its value is $<1$, $=1$ or $>1$. In terms of the one-holed torus the sides are the simple closed curves (Remark~\ref{rem:torus}).

\subsection{A circle that the trace does not enter}
\begin{thm}\label{thm:circle}
Let $m_1,m_2,m_3\ge0$ and $\delta>0$, and suppose that no side is elliptic. Then
\begin{equation}\label{circle}
4q^2+\delta^2\ge4\delta ,
\end{equation}
that is, $|\tr w_B+9|\ge8$ for the lift with $\tr w_B=-1-4\delta-8iq$. For all ideal triangle groups there is equality.
\end{thm}

\begin{proof}
We have $|\tr w_B+9|^2-64=(8-4\delta)^2+64q^2-64=16\,(4q^2+\delta^2-4\delta)$, so the two inequalities are equivalent. For $r_1=r_2=r_3=1$ we have $\delta=2-2\cos\alpha$ and $q=\sin\alpha$, so $4q^2=4-(2-\delta)^2=4\delta-\delta^2$.

By Theorem~\ref{thm:class} there is a triple in which some $r_j^2\le M=\max(1+2\delta,q^2/\delta)$. It has the same $\delta$ and $q$, and all its sides have values at least $1$. We may assume that it is the given triple and that $r_3^2\le M$.

If $r_3^2\le q^2/\delta$, then $q^2\ge\delta$, and~\eqref{circle} holds. Let $r_3^2\le1+2\delta$ and put $e=r_3^2-1$, so $0\le e\le2\delta$. The lattice words are sides, so they are not elliptic.

If $e>0$, then~\eqref{adm} holds; in the separated case its left side is not positive. We insert~\eqref{zt}, that is, $z^2=\delta/e$ and $t^2=4q^2/(e(1+e))$, and multiply by $e(1+e)$. This gives $4(1+e)\delta-4q^2\le(e+\delta)^2$, and hence
\[
4q^2\ge4\delta-(e-\delta)^2\ge4\delta-\delta^2 .
\]
If $e=0$, then $m_3=0$, and Step~2 of the proof of Theorem~\ref{thm:main} for $m_3=0$ gives $v^2+\tau^4\ge16\tau^2$ with $\tau^2=4\delta$ and $v=8q$, which is~\eqref{circle}.
\end{proof}

\begin{figure}[htbp]
\centering
\begin{tikzpicture}[figtext]
  \begin{scope}[scale=.4]
    \begin{scope}
      \clip (-18.2,-9.4) rectangle (4,3.4);
      \fill[black!10] (-9,0) circle[radius=8];
      \fill[pattern=north east lines,pattern color=black!50]
        plot[domain=0:360,samples=181,variable=\p] ({2*cos(\p)+cos(2*\p)},{2*sin(\p)-sin(2*\p)}) -- cycle;
      \draw[line width=.7pt]
        plot[domain=0:360,samples=181,variable=\p] ({2*cos(\p)+cos(2*\p)},{2*sin(\p)-sin(2*\p)}) -- cycle;
      \draw[black!45,dashed] (-9,0) ++(180:8) arc[start angle=180,end angle=0,radius=8];
      \draw[figblue,line width=1.1pt] (-1,0) arc[start angle=0,end angle=-180,radius=8];
      \draw[figgreen,line width=1.1pt,dash pattern=on 5pt off 2pt]
        (-12.8909,0) ++(-9.094:12.0423) arc[start angle=-9.094,end angle=-60,radius=12.0423];
      \draw[figorange,line width=1.1pt,dash pattern=on 1.5pt off 1.5pt]
        (-19.2553,0) ++(-10.488:18.5654) arc[start angle=-10.488,end angle=-60,radius=18.5654];
      \draw[black!50] (-18.2,0) -- (4,0);
    \end{scope}
    \draw[black!60] (-18.2,-9.4) rectangle (4,3.4);
    \foreach \x in {-17,-9,-1,3} \draw (\x,-9.4) -- ++(0,-.2) node[below] {$\x$};
    \foreach \y in {-8,-4,0} \draw (-18.2,\y) -- ++(-.2,0) node[left] {$\y$};
    \node at (-9,-3.2) {$|\tr w_B+9|<8$};
    \draw[move,figblue] (-9,0) ++(-105:7.4) arc[start angle=-105,end angle=-125,radius=7.4];
    \node[figblue] at (-9.9,-5.4) {$\alpha$ increases};
    \draw[thin] (1,.35) -- (1.2,2.35) node[above,inner sep=1pt] {$f<0$};
    \draw[black!60] (-2.4,-3.6) rectangle (-.8,-1.6);
    \node at (-7.1,-11.5) {(a)};
  \end{scope}
  \begin{scope}[shift={(6.95,6.99)},scale=2.56]
    \begin{scope}[shift={(.8,-.6)}]
    \begin{scope}
      \clip (-2.4,-3.6) rectangle (-.8,-1.6);
      \fill[black!10] (-9,0) circle[radius=8];
      \fill[pattern=north east lines,pattern color=black!50]
        plot[domain=180:300,samples=241,variable=\p] ({2*cos(\p)+cos(2*\p)},{2*sin(\p)-sin(2*\p)}) -- cycle;
      \draw[line width=.7pt]
        plot[domain=180:300,samples=241,variable=\p] ({2*cos(\p)+cos(2*\p)},{2*sin(\p)-sin(2*\p)});
      \draw[figblue,line width=1.1pt] (-9,0) ++(-10:8) arc[start angle=-10,end angle=-30,radius=8];
      \draw[figgreen,line width=1.1pt,dash pattern=on 5pt off 2pt]
        (-12.8909,0) ++(-9.094:12.0423) arc[start angle=-9.094,end angle=-20,radius=12.0423];
      \draw[figorange,line width=1.1pt,dash pattern=on 1.5pt off 1.5pt]
        (-19.2553,0) ++(-10.488:18.5654) arc[start angle=-10.488,end angle=-14,radius=18.5654];
      \draw[black!50] (-1,-3.6) -- (-1,-1.6);
    \end{scope}
    \draw[black!60] (-2.4,-3.6) rectangle (-.8,-1.6);
    \foreach \x in {-2,-1.5,-1} \draw (\x,-3.6) -- ++(0,-.03) node[below] {$\x$};
    \foreach \y in {-3.5,-3,-2.5,-2} \draw (-2.4,\y) -- ++(-.03,0) node[left] {$\y$};
    \fill[figblue] (-1.375,-2.4206) circle[radius=.028];
    \fill[figgreen] (-1.0190,-2.0194) circle[radius=.028];
    \draw[thin] (-1.40,-2.43) -- (-1.62,-2.5) node[left,align=center,inner sep=1pt] {Goldman--\\Parker};
    \node at (-1.6,-3.93) {(b)};
    \end{scope}
  \end{scope}
\end{tikzpicture}
\caption{The trace of $w_B$. Hatched: Goldman's deltoid $f<0$, where $w_B$ is regular elliptic.
Grey: the disc of Theorem~\ref{thm:circle}. By~\eqref{trcircle}, for fixed distances the trace moves on a
semicircle. Each curve is drawn where $\delta>0$, the green and the orange one only for $\alpha\le\pi/3$. Solid blue: the ideal triangle groups. Dashed green: $r_1=r_2=1.2$, $m_3=0.6$. Dotted orange: $r_1=r_2=1.5$, $m_3=0.5$.
(b)~enlarges the rectangle in~(a). The triangles exist to the left of the line $\Re\tr w_B=-1$, that is, for
$\delta>0$. The blue and the green curve leave the deltoid at the marked points, which give the critical angles; for the blue curve this is the
Goldman--Parker angle $\sin^2(\alpha/2)=3/128$. The orange curve does not meet the deltoid, so $\mathcal A$ is the set of all $\alpha$ with $\delta>0$.}
\label{fig:trace}
\end{figure}
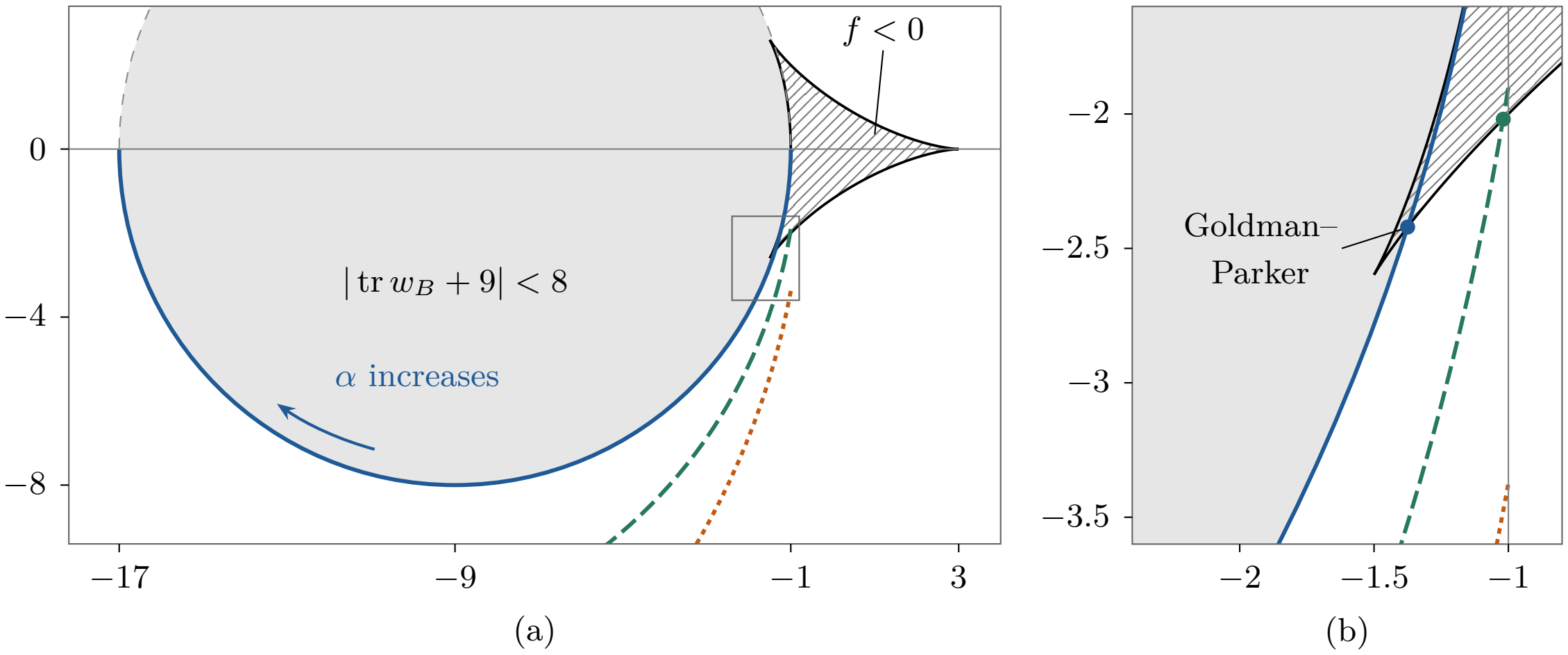

So the ideal triangle groups are extremal among all these groups. This also explains the condition $v^2+\tau^4\ge16\tau^2$ in Lemma~\ref{lem:fmono}, which is~\eqref{circle}, and the number $\frac38$ in its proof: the circle meets the curve $f=0$ at $\tau^2=\frac38$, at the Goldman--Parker angle.
By~\eqref{eq:dq} the trace of the lift in Theorem~\ref{thm:circle} is
\begin{equation}\label{trcircle}
\tr w_B=3-4(r_1^2+r_2^2+r_3^2)+8r_1r_2r_3e^{-i\alpha} .
\end{equation}
So for fixed distances it moves on an arc when $\alpha$ runs from $0$ to $\pi$ (Figure~\ref{fig:trace}).

\subsection{Monotonicity}
\begin{lemma}\label{lem:mono}
Let $r_1,r_2,r_3\ge1$ be fixed. Suppose that $\delta>0$ and that no side is elliptic at $\alpha$, and let $\alpha<\alpha'\le\pi$. Then the value of every side at $\alpha'$ is at least its value at $\alpha$, and it is greater for all sides except the three given ones. So at $\alpha'$ no side is elliptic, and all sides except possibly the given ones are loxodromic.
\end{lemma}

\begin{proof}
The value of a side depends only on the side. By Lemma~\ref{lem:farey}(d) every side belongs to a triple reached by a sequence of moves in which each move replaces one side and no move replaces the side created by the preceding move. Along such a sequence no side of the initial triple is created again: the triangles that contain a given vertex of the Farey tessellation form a line in the dual tree, and a shortest path that leaves this line does not return to it. For a function of the angle let $\nabla$ denote its value at $\alpha'$ minus its value at $\alpha$. By~\eqref{eq:dq}, $\nabla\delta>0$.

We claim the following for a triple reached after at least one move. \emph{Let $Z$ be the value of the side that was changed last, and $X,Y$ the values of the other two sides. Then $\nabla Z>0$, and $\nabla Z\ge\nabla X\ge0$, $\nabla Z\ge\nabla Y\ge0$.} After the first move $\nabla X=\nabla Y=0$, and $\nabla Z=2\nabla\delta>0$ by~\eqref{vieta}. The next move changes one of the other two sides, say $X$, and by~\eqref{vieta} the new value is
\[
X'=1+2\delta+(2Y-1)(2Z-1)-X .
\]
At $\alpha$ we have $Y,Z\ge1$, and $\nabla Y,\nabla Z\ge0$. So $\nabla\bigl((2Y-1)(2Z-1)\bigr)\ge2\nabla Y+2\nabla Z$, and
\[
\nabla X'\ge2\nabla\delta+2\nabla Y+2\nabla Z-\nabla X\ge2\nabla\delta+2\nabla Y+\nabla Z .
\]
This is positive and at least $\nabla Y$ and $\nabla Z$. So the claim holds for the new triple.
\end{proof}

\subsection{Proof of Theorem~\ref{thm:crit}}
\emph{Angles near $\pi$.} Let $\alpha\ge\pi/2$. Then~\eqref{hyp} holds by Corollary~\ref{cor:iso}(b). In Lemma~\ref{lem:lattice} we have $A_nB_n\ge0$ for all $n$, and $A_n\ge1$ for $n\ge0$, $B_n\le-1$ for $n\le-1$. So $R_n\ge A_n^2r_2^2+B_n^2r_1^2\ge1$, and no lattice word is elliptic. At $\alpha=\pi$ we have $q=0$ and $f=4\delta(4\delta+4)^3>0$, so $f>0$ for all $\alpha$ near $\pi$. By Theorem~\ref{thm:main} these angles belong to~$\mathcal A$.

\emph{Larger angles.} Let $\alpha\in\mathcal A$ and $\alpha<\alpha'\le\pi$. No side is elliptic at $\alpha$, so by Lemma~\ref{lem:mono} no side is elliptic at $\alpha'$. By Theorem~\ref{thm:class} it remains to show that $w_B$ is not elliptic at $\alpha'$, and we shall show that $f>0$ there.

Put $u=\tau^2=4\delta$, $V=v^2=64q^2$ and $a_0=8(r_1^2+r_2^2+r_3^2-1)\ge16$, and denote the values at $\alpha'$ by $u'$ and $V'$. As $2\mathcal T=\frac{a_0}8-\delta$ and $\mathcal T^2+q^2=r_1^2r_2^2r_3^2$, we have
\[
V=-u^2+a_0u-K
\]
with a constant $K$ that does not depend on the angle, and $u<u'$. By Theorem~\ref{thm:circle}, $V\ge16u-u^2$ and $V'\ge16u'-u'^2$.

Let first $u'>\frac38$. By the proof of Lemma~\ref{lem:fmono}, $f$ is increasing in $V$ for $V\ge16u'-u'^2$, and so $f\ge4u'^2(8u'-3)>0$ at $\alpha'$. Now let $u'\le\frac38$, so that $u<\frac38$. By the same proof, $f\ge0$ at $\alpha$ means $V\ge V_+(u)$, where
\[
V_+(u)=2+10u-u^2+2(1-2u)^{3/2}
\]
is the larger root of $f$ as a polynomial in~$V$. The function $-u^2+a_0u-K-V_+(u)$ has the derivative $a_0-10+6\sqrt{1-2u}>0$ for $0\le u\le\frac38$. So $V'>V_+(u')$, and $f>0$ at~$\alpha'$. Hence $\alpha'\in\mathcal A$.

\emph{The form of $\mathcal A$.} By Lemma~\ref{lem:limit} and the convergence of representations explained in Section~\ref{ss:proofzero}, $\mathcal A$ is closed in the set $\{\delta>0\}$, which is an interval that ends at $\pi$. So $\mathcal A$ is either a closed interval $[\alpha_c,\pi]$ or the whole set $\{\delta>0\}$. As $\mathcal A$ contains all angles near $\pi$, we have $\alpha_c<\pi$.

\emph{Convex cocompactness.} Let $m_1,m_2,m_3>0$, $\alpha\in\mathcal A$ and $\alpha<\alpha'\le\pi$. The three given sides are loxodromic, the other sides are loxodromic at $\alpha'$ by Lemma~\ref{lem:mono}, and $w_B$ is loxodromic because $f>0$. So Theorem~\ref{thm:ccmain}(c) applies at $\alpha'$.\qed

\begin{example}
For $r_1=r_2=1.2$ and $m_3=0.6$ the triangle exists for $\alpha>9.094^\circ$, and $f=0$ at $\alpha\approx9.653^\circ$. So $\mathcal A=[\alpha_c,\pi]$, where $\alpha_c$ is the second value. For $r_1=r_2=1.5$ and $m_3=0.5$ we have $f>0$ for all $\alpha$ for which the triangle exists, that is, for $\alpha>10.488^\circ$, and all groups are discrete embeddings.
\end{example}

For $m_3=0$ the first alternative of Theorem~\ref{thm:crit} always holds. If $r_1\ne r_2$, then $\delta>0$ for all $\alpha\in[0,\pi]$, and $\mathcal A$ is closed. If $r_1=r_2$, use Corollary~\ref{cor:zero}(b) and~(c).

\section*{AI use declaration}
The development of this paper benefited substantially from the assistance
of the LLM tool Claude (Anthropic), particularly in the computations and
refinement of several arguments and proofs. Further, the authors used
Claude to help edit and proofread the text, check calculations, prepare
the figures, and write the verification programs.

All AI-assisted output was independently reviewed and verified by the
authors, who take full responsibility for the content of the manuscript.

\section*{Acknowledgments}
KG acknowledges support from the ANRF project ANRF/ARGM/2025/000122/MTR.
AP is supported by a grant from XTX Markets.

\end{document}